\documentclass[11pt,a4paper]{article}
\usepackage[a4paper,margin=20mm]{geometry}
\usepackage[T1]{fontenc}
\usepackage[numbers, sort&compress]{natbib}
\usepackage{mathpazo, courier, microtype}
\usepackage{amsmath,amssymb,amsthm,mathtools,mathrsfs}
\usepackage{enumitem,xcolor,hyperref}
\usepackage{array,tabularx,booktabs,float,etoolbox}
\allowdisplaybreaks[2]
\hypersetup{
	hypertexnames=false,
	colorlinks,
	citecolor=blue,
	filecolor=blue,
	linkcolor=blue,
	urlcolor=black
}

\numberwithin{equation}{section}
\newtheorem{thm}{Theorem}[section]
\newtheorem{prop}{Proposition}[section]
\newtheorem{cor}{Corollary}[section]
\newtheorem{rem}{Remark}[section]
\newtheorem{lem}{Lemma}[section]
\newtheorem*{LEC}{Lane--Emden Conjecture}
\newtheorem*{HLEC}{Hartree Lane--Emden Conjecture in \cite{DLY2025}}

\renewcommand{\d}{\mathrm{d}}
\newcommand{\dd}{\,\d}
\newcommand{\G}{\mathcal G}

\newcommand{\lam}{\lambda}
\newcommand{\Lam}{\Lambda}
\newcommand{\N}{\mathbb{N}}
\newcommand{\R}{\mathbb{R}}

\newcommand{\ga}{\gamma}
\newcommand{\Ga}{\Gamma}
\newcommand{\kap}{\kappa}
\newcommand{\var}{\varepsilon}   
\renewcommand{\d}{\mathrm{d}}

\newcommand{\si}{\sigma}
\newcommand{\al}{\alpha}
\newcommand{\pa}{\partial} 
 
\newcommand{\om}{\omega} 
\newcommand{\be}{\begin{equation}}     \newcommand{\ee}{\end{equation}}   
\title{\bfseries A proof of the Hartree Lane--Emden conjecture}
\author{
Yuxia Guo\thanks{\raggedright Department of Mathematical Sciences,
	Tsinghua University, Beijing 100084, China. E-mail: \href{mailto:yguo@tsinghua.edu.cn}{\texttt{yguo@tsinghua.edu.cn}}.},\quad
Miaomiao Niu\thanks{School of Mathematics, Statistics and Mechanics,
	Beijing University of Technology, Beijing 100124, China.
		E-mail: \href{mailto:niumiaomiao@bjut.edu.cn}{\texttt{niumiaomiao@bjut.edu.cn}}.},\quad
	Zhongwei Tang\thanks{School of Mathematical Sciences, Laboratory of Mathematics and
		Complex Systems, Ministry of Education, Beijing Normal University,
		Beijing 100875, China.
		E-mail: \href{mailto:tangzw@bnu.edu.cn}{\texttt{tangzw@bnu.edu.cn}}.},
	\quad
	Heming Wang\thanks{State Key Laboratory of Mathematical Sciences, Academy of
		Mathematics and Systems Science, Chinese Academy of Sciences,
		Beijing 100190, China.
E-mail: \href{mailto:hmwang@amss.ac.cn}{\texttt{hmwang@amss.ac.cn}}. }
}
\date{}

\begin{document}
\maketitle

\begin{abstract}
We  study the  following nonnegative classical solutions of  the subcritical Hartree
Lane--Emden system in $\R^N$:
\be\label{1}\tag{$*$}
 \left\{\begin{aligned}
 -\Delta u(x)&=\Big(\int_{\R^N}\frac{v(y)^p}{|x-y|^\mu}\dd y\Big)v(x)^{p-1}&&\text{ for }\, x\in \R^N,\\
 -\Delta v(x)&=\Big(\int_{\R^N}\frac{u(y)^q}{|x-y|^\mu}\dd y\Big)u(x)^{q-1}&&\text{ for }\, x\in \R^N,\\u,v&\geq 0&&\text{ in }\,  \R^N,
 \end{aligned}\right.
\ee 
where $N\ge3$, $\mu\in(0,N)$ and $p,q>1$ satisfy
\[
 \frac{1}{p}+\frac{1}{q}>\frac{2(N-2)}{2N-\mu}.
\]
We prove that  any nonnegative classical solution $(u,v)$ of \eqref{1} must be $(0,0)$.  No symmetry, decay or finite energy assumption is needed.  This proves  the Hartree Lane--Emden conjecture of Du, Li and Yang in \cite{DLY2025}.
\end{abstract}

\noindent\textbf{Keywords.}   Hartree Lane--Emden conjecture, Hartree system, 
Liouville theorem, uniqueness, subcritical.

\noindent\textbf{2020 Mathematics Subject Classification.}
Primary 35B53, Secondary 35J47, 35B33.

\tableofcontents

\section{Introduction}

Let $N\geq3$ and $p>0$. The existence of positive classical solutions (i.e., $C^2$) of the Lane--Emden equation
\be\label{LE}
-\Delta u=u^p,\quad u>0\quad\text{ in }\,\R^N,
\ee
has been widely studied. Nonexistence for $p\in(0,1]$ follows from
$-\Delta(u^{1-p})\ge1-p$ for $p\in(0,1)$, and from the first Dirichlet
eigenvalue on large balls for $p=1$. Gidas and Spruck \cite{GS1981b}
proved nonexistence for $p\in(1,\frac{N+2}{N-2})$
and derived a priori estimates in \cite{GS1981a}.
See also Chen and Li \cite{CL1991}.
At the critical exponent $p=\frac{N+2}{N-2}$,
Aubin \cite{A1976} and Talenti \cite{T1976} obtained the Sobolev extremals, and
Caffarelli, Gidas and Spruck \cite{CGS1989} classified all positive classical solutions of \eqref{LE} as
\[
 u(x)=[N(N-2)]^{\frac{N-2}{4}}
 \Big(\frac{\lam }{\lam ^2+|x-x_0|^2}\Big)^{\frac{N-2}{2}},
\]
for some $\lam >0$ and  $x_0\in\R^N$.
The method of moving spheres in  Li and Zhu   \cite{LZ1995} also leads to the classification.
Thus the Sobolev exponent $\frac{N+2}{N-2}$ is the threshold for
existence and nonexistence of positive classical solutions of \eqref{LE}.

A natural extension of \eqref{LE} is the Lane--Emden system
\be\label{LES}
 \left\{\begin{aligned}
 -\Delta u&=v^p&&\text{ in }\,\R^N,\\
 -\Delta v&=u^q&&\text{ in }\,\R^N,\\
 u,v&\geq0&&\text{ in }\,\R^N,
 \end{aligned}\right.
\ee
where $N\geq3$ and $p,q>0$. For \eqref{LES}, a critical hyperbola
plays the role of the scalar critical exponent in \eqref{LE}.
The Lane--Emden conjecture describes the range of nonexistence.
\begin{LEC}
If $p,q>0$ satisfy
\[
 \frac{1}{p+1}+\frac{1}{q+1}>\frac{N-2}{N},
\]
then \eqref{LES} has no positive classical solution.
\end{LEC}
\begin{rem}
    The critical hyperbola is sharp. Lions \cite{L1985} obtained a
positive ground state on the critical curve, while Serrin and
Zou \cite{SZ1998} constructed positive radial solutions on and
above the critical curve. A recent classification on the critical
hyperbola is proved by Guo, Hu, Peng and Yuan \cite{GHPY2026}.
\end{rem}

The conjecture has motivated extensive research over the past decades.
For early results, partial proofs in various ranges of exponents, and
related a priori estimates, see, e.g.,
\cite{PS1986,CDFM1992,M1993,FF1994,SZ1994,S1995,M1996,SZ1996,BM1998,L1998,RZ2000,BM2002,Z2002,FS2005,MC2006,PQS2007,CL2009,S2009,CH2019,LLW2025}.
Further progress on weighted systems, stable solutions, and higher-order or
fractional systems in $\R^N$ can be found in
\cite{BG2010,P2012,C2013,FG2014,MHH2017,LZ2019,MY2019,LZ2021,L2022,CLZ2022,LYZ2024}and references therein.
Recently, OpenAI \cite{O2026}
proved the full subcritical conjecture, including its H\'enon--Lane--Emden extension.
More recently, Mitidieri  \cite{M2026b} presented another proof of the  Lane--Emden conjecture. We also refer to the reader to \cite{MW2026,LLZ2026,L2026,HZ2026,XL2026,M2026a,LZ2026} for more recent progress of the related problem.

In this paper, we are interested in studying the nonexistence of positive classical solutions for the following Hartree Lane--Emden system:
\be \label{maineq}\tag{S}
 \left\{\begin{aligned}
 -\Delta u(x)&=\Big(\int_{\R^N}\frac{v(y)^p}{|x-y|^\mu}\dd y\Big)
                   v(x)^{p-1} &&\text{ for }\, x\in\R^N,\\
 -\Delta v(x)&=\Big(\int_{\R^N}\frac{u(y)^q}{|x-y|^\mu}\dd y\Big)
                   u(x)^{q-1} &&\text{ for }\, x\in\R^N,
 \end{aligned}\right.
\ee
where $N \geq 3$, $\mu\in(0,N)$ and $p, q>1$.  We also specify the notion of classical solutions used throughout the paper.

A pair $(u,v)$ is a nonnegative classical solution of \eqref{maineq}
if both equations hold pointwise and $(u,v)$ satisfies the following two conditions.
\begin{enumerate}[label=(\roman*),ref=(\roman*)]
    \item\label{item:H1} $u,v\in C^2(\R^N)$ and $u,v\geq0$ in $\R^N$.
    \item\label{item:H2} Both  Hartree potentials
    $K_{\mu,p}^v(x):=\int_{\R^N}\frac{v(y)^p}{|x-y|^\mu}\dd y$ and
    $K_{\mu,q}^u(x):=\int_{\R^N}\frac{u(y)^q}{|x-y|^\mu}\dd y$
    are finite for all $x\in\R^N$.
\end{enumerate}
A solution of \eqref{maineq} satisfying \ref{item:H1}--\ref{item:H2}
is positive if $u,v>0$ in $\R^N$. By the strong maximum principle and \eqref{maineq}, any
nonzero nonnegative solution has two positive components.


System \eqref{maineq} can be seen as a nonlocal version of \eqref{LES}. The Hartree potentials involve
integration over $\R^N$, which makes local estimates more delicate.

System \eqref{maineq} arose in the study of Hartree--Fock theory. The system also appears in
classical quantum mechanics and Bose--Einstein condensate theory, where it is used to study
collapse phenomena (see, e.g., \cite{ES2007,LY1987}). If we let $\mu\uparrow N$ in \eqref{maineq}, the normalized
Riesz kernel
\[
 \frac{\Ga (\frac{\mu}{2})}
 {\Ga (\frac{N-\mu}{2})\pi^{\frac{N}{2}}2^{N-\mu}|x|^\mu}
\]
converges to the Dirac mass in the sense of distributions.
Thus, with this normalization, \eqref{maineq} formally reduces to
the Lane--Emden system \eqref{LES} with powers $2p-1$ and $2q-1$.
Moreover, Le \cite{L2021} showed that if $(p, q)=(\frac{2 N-\mu}{N-2}, \frac{2 N-\mu}{N-2})$, then the unique family of the positive solutions 
$(u,v)$ of \eqref{maineq} must be of the form
\[
(u,v)=\Big(
C_1\Big(\frac{\lam }{\lam ^2+|x-x_0|^2}\Big)^{\frac{N-2}{2}},
C_2\Big(\frac{\lam }{\lam ^2+|x-x_0|^2}\Big)^{\frac{N-2}{2}}
\Big)
\]
for some positive constants $C_1,C_2,\lam $ and $x_0\in\R^N$.
Recently, Du, Li and Yang \cite{DLY2025} proposed the following conjecture
\begin{HLEC}
If $p,q>1$ satisfy
\be\label{eq:strict}
 \frac{1}{p}+\frac{1}{q}>\frac{2(N-2)}{2N-\mu},
\ee
then \eqref{maineq} has no positive classical solution.
\end{HLEC}

When $p=q$ and $u=v$ in \eqref{maineq},  then \eqref{maineq} reduces to 
\be\label{eq:scalar-hartree}
-\Delta u(x)=\Big(\int_{\R^N}\frac{u(y)^p}{|x-y|^\mu}\dd y\Big) u(x)^{p-1},
\quad x\in\R^N.
\ee
The subcritical condition \eqref{eq:strict} becomes
\[
p\in\Big(1,\frac{2N-\mu}{N-2}\Big).
\]
When $\mu=N-2$, Lei \cite{L2018} classified all positive
classical solutions of \eqref{eq:scalar-hartree} and showed
that no positive classical solutions exist if and only if
$p\in[1,\frac{N+2}{N-2})$.
For $\mu\in(0,N)\cap(0,4]$ and the critical exponent
\[
p=\frac{2N-\mu}{N-2},
\]
Du and Yang \cite{DY2019} showed that all positive weak solutions
$u\in D^{1,2}(\R^N)$ of \eqref{eq:scalar-hartree} have the form
\be\label{eq:critical-profile}
u(x)=C\Big(\frac{\lam }{\lam ^2+|x-x_0|^2}\Big)^{\frac{N-2}{2}},
\ee
for some $ C,\lam >0$, and  $x_0\in\R^N$.
Le \cite{L2020} subsequently extended these results to all
$\mu\in(0,N)$ by the method of moving planes.
In particular, he proved that \eqref{eq:scalar-hartree}
has no positive solutions if
$p\in(1,\frac{2N-\mu}{N-2})$, while all positive classical
solutions have the form \eqref{eq:critical-profile} if
$p=\frac{2N-\mu}{N-2}$.
Therefore, the Hartree Lane-Emden conjecture  is completely solved in the
case $u=v$ and $p=q$. For more recent studies related to Hartree type systems, see, e.g., \cite{CW2024,CD2019,CDH2026,DFQ2018,DQ2023,DGY2022,GP2023,MYZ2022,MV2017,NTWX2026,W2024,YRZ2022,Z2027,LY2026,P2022,DLQ2021,NTWX2027}.

Motivated by the work of de Figueiredo and Felmer \cite{FF1994},
Le \cite{L2021} proved that \eqref{maineq} has no positive
classical solutions if
\[
p,q\in\Big(1,\frac{2N-\mu}{N-2}\Big],
\quad 
(p,q)\ne
\Big(\frac{2N-\mu}{N-2},
     \frac{2N-\mu}{N-2}\Big).
\]
Moreover, when $\mu=N-2$, Li and Lei \cite{LL2023}
proved that \eqref{maineq} has no positive radial classical
solutions if $p,q>1$ satisfy \eqref{eq:strict}.
Combining this result with the radial symmetry obtained
by the method of moving planes, they extended the
nonexistence result to all positive classical solutions
with finite energy.

Du, Li and Yang \cite{DLY2025} proved the Hartree Lane--Emden
conjecture in the cases listed in Table~\ref{tab:DLY}.
\begin{table}[H]
    \centering
    \caption{Nonexistence of positive classical solutions to \eqref{maineq}.}
    \label{tab:DLY}
    \medskip
    \small
    \renewcommand{\arraystretch}{1.5}
    \begin{tabular*}{\linewidth}{@{\extracolsep{\fill}}lccc@{}}
        \toprule
        Result in~\cite{DLY2025} & $(p-1)(q-1)$ & Other parameter conditions
        & Extra assumptions on $(u,v)$ \\
        \midrule
        Theorem 1.3 & $(0,1)$
        & $\displaystyle p,q\in\Big(1,\frac{N-\mu+2}{N-2}\Big)$
        & None \\[4pt]
        Theorem 1.3 & $\{1\}$ & $N+\mu<6$ & None \\
        Theorem 1.5 & $[1,+\infty)$ & $\max\{s_u,s_v\}\geq N-2$ & None \\
        \midrule
        Theorem 1.7 & $[1,+\infty)$ & \eqref{eq:strict}
        & $\begin{gathered}
            \displaystyle\lim_{|x|\to+\infty}|x|^{s_u}u(x)<+\infty,\\
            \displaystyle\lim_{|x|\to+\infty}|x|^{s_v}v(x)<+\infty
        \end{gathered}$ \\[5pt]
        Corollary 1.8 & $[1,+\infty)$ & \eqref{eq:strict}
        & Both $u$ and $v$ are radial \\
        \bottomrule
    \end{tabular*}

    \medskip
    Here $\displaystyle s_u=\frac{(N-\mu+2)p}{2pq-p-q}$
    and $\displaystyle s_v=\frac{(N-\mu+2)q}{2pq-p-q}$.
\end{table}



Our main result solves the Hartree Lane--Emden conjecture
in the full subcritical range \eqref{eq:strict}, without
any additional assumptions on the solutions.
\begin{thm}\label{thm:main}
Let $N\ge3$, $\mu\in(0,N)$ and $p,q>1$ satisfy \eqref{eq:strict}.
Then \eqref{maineq} has no positive classical solutions.
\end{thm}

\begin{rem}
On the critical curve
\[
\frac{1}{p}+\frac{1}{q}=\frac{2(N-2)}{2N-\mu},
\]
system \eqref{maineq} admits positive classical solutions. In our forthcoming paper \cite{GNTW2026},  we prove that any positive classical solution of \eqref{maineq} is
radially symmetric about some point and is uniquely determined by a radial solution centered at the origin, up
to translations and dilations.
\end{rem}


We end the introduction by outlining the proof and the organization of this paper.

\textbf{Step 1. Rescaling.}

Suppose that \eqref{maineq} has a positive classical solution.
To study the energy on large balls, we first reduce the problem
to bounded solutions. By Proposition \ref{prop:lift-reduction}
in Section \ref{sec:2}, rescaling both components at the same
point leads to a bounded positive pair $U,V$ with
$U(0)=V(0)=1$. Since local convergence may not imply convergence
of the Hartree potentials, we add a nonnegative constant to each
potential in \eqref{eq:lift-system}. The two constants describe
the contributions from points far away.

\textbf{Step 2. Pohozaev identity on large balls.}

By \eqref{eq:local-mass}, the energy $E(R)$ is positive and
finite for any $R>0$. However, the total energy on $\R^N$
may be infinite. We therefore consider a dilation inside
$B_R$ which leaves all points outside $B_{2R}$ fixed.

Under this dilation, the change in volume leads to
$\mathcal W_R$, while the change in the distance between
two points leads to $\mathcal P_R$; see
\eqref{eq:pressure-terms}. Since the first two terms on
the right-hand side of \eqref{eq:bulk} may have opposite
signs, we first compare the two local energies and then
apply the strict inequality \eqref{eq:strict}.
By Proposition \ref{prop:lower}, we obtain
\[
    \mathcal W_R-\mathcal P_R\geq cE(R)
\]
for some $c>0$ and all sufficiently large radii in the
sequence \eqref{eq:double-radius}. To reach a contradiction,
it remains to prove an upper estimate for
$\mathcal W_R-\mathcal P_R$.

\textbf{Step 3. Gaussian representation of the kernels.}

Unlike the Lane--Emden system \eqref{LES}, the nonlinear
terms in \eqref{maineq} depend on the values of $u$ and $v$
over all of $\R^N$. To compare $\mathcal W_R$ with
$\mathcal P_R$, we first study the interaction between
two points $x$ and $y$.

Both the Newton kernel and the Hartree kernel have
the form $r^{-\ga }$ up to a positive constant, where
$r=|x-y|$ and $\ga =N-2$ or $\mu$.
Using the Gamma function, we write
\[
 r^{-\ga }
 =\frac{1}{2^{\frac{\ga }{2}}
          \Ga (\frac{\ga }{2})}
  \int_0^\infty
  \kap ^{\frac{\ga }{2}-1}
  e^{-\frac{\kap  r^2}{2}}\dd\kap .
\]
Thus both kernels can be written as positive integrals
of Gaussian functions. Since
$e^{-\kap |x-y|^2/2}$ is a product of one-dimensional
Gaussian functions, the problem can be reduced to
estimates on a line.

The main advantage of the Gaussian representation
comes from the identities
\[
 -r\frac{\d}{\d r}e^{-\frac{\kap  r^2}{2}}
 =\kap  r^2e^{-\frac{\kap  r^2}{2}},
 \quad
 -r\frac{\d}{\d r}r^{-\ga }
 =\ga  r^{-\ga }.
\]
By \eqref{eq:gamma-moments}, integration with respect
to $\kap $ changes the multiplier $\kap  r^2$
into exactly $\ga $. To obtain the correct multiplier
in $\mathcal P_R$, we need the sharp constant $1$
in the two-point inequality \eqref{eq:edge}.
The proof of \eqref{eq:edge} is one of the main steps
in Section \ref{sec:lift-convexity}.

\textbf{Step 4. Estimates with an additional variable.}

We first explain why an additional variable is useful
in the study of Gaussian functions.
Let $G(s)=e^{-\kap (s-b)^2/2}$ with $\kap >0$ and $b\in\R$.
For any $x,y\in\R$, a direct calculation shows that
\[
 \sqrt{G(x)G(y)}
 =G\Big(\frac{x+y}{2}\Big)
  e^{-\frac{\kap (x-y)^2}{8}}.
\]
Introducing a new variable $h\geq0$, we extend $G(s)$
to $e^{-\kap  h}G(s)$. At
\[
    s=\frac{x+y}{2},\quad h=\frac{(x-y)^2}{8},
\]
the extended function equals the geometric mean of
$G(x)$ and $G(y)$. Note that the choice of $h$ is
independent of $\kap $ and $b$.

We can therefore apply the same extension to the
Gaussian representations of both kernels.
By the Cauchy--Schwarz inequality, we obtain the midpoint
case of \eqref{eq:lift-holder}. Lemma \ref{lem:propagation}
shows that the joint average $P_t$ in \eqref{eq:joint-average} preserves
logarithmic convexity in the variables $(s,h+s^2/2)$.
In Lemma \ref{lem:exist-lift}, we use this fact to show that the
extended densities satisfy the hypotheses of Lemma \ref{lem:edge}
along every line.

Another advantage of introducing $h$ is that we can
study the Newton and Hartree terms separately.
By Lemma \ref{lem:exist-lift} in Section \ref{sec:fields},
we extend $U,V,A,B$ to $h\geq0$.
For any $\ell>0$, the exponential weight shows
\[
 \lim_{h\to\infty}e^{-\ell h}A(x,h)U(x,h)^q=0.
\]
Hence, by integration with respect to $h$, we have
\[
 A(x)U(x)^q
 =-\int_0^\infty
 \pa _h\Big(e^{-\ell h}A(x,h)U(x,h)^q\Big)\dd h.
\]
Differentiating $U$ and $A$ with respect to $h$
leads to the Newton and Hartree terms in \eqref{eq:row},
resp. Similarly, we obtain \eqref{eq:row2}
for $BV^p$.

Taking $\ell= \Lam /R^2$ with fixed $ \Lam >0$,
we show in Lemma \ref{lem:decay} that the term arising
from differentiating $e^{-\ell h}$ contributes only
$o(E(R))$ to $\mathcal W_R$ along a subsequence of
the radii in Step 2.

\textbf{Step 5. Upper estimate and contradiction.}

We now apply the two-point inequality \eqref{eq:edge}
to the Newton and Hartree terms. By averaging over
all directions in Lemma \ref{lem:comparison}, we obtain
the multiplier $N-2$ for the Newton term.
For each Hartree term, symmetry in $x$ and $y$
implies that the two terms in \eqref{eq:edge-average}
have the same integral. Combining this fact with
\eqref{eq:boundary-split}, we obtain the multipliers
$\mu/(2q)$ and $\mu/(2p)$ in $\mathcal P_R$.

Finally, Lemma \ref{lem:upper-estimate} in
Section \ref{sec:proof} shows that
\[
 \limsup_{R\to\infty}
 \frac{\mathcal W_R-\mathcal P_R}{E(R)}\leq0
\]
along the subsequence chosen in Step 4.
On the other hand, Step 2 shows that
\[
 \liminf_{R\to\infty}
 \frac{\mathcal W_R-\mathcal P_R}{E(R)}\geq c>0
\]
along the same subsequence. This contradiction
completes the proof of Theorem \ref{thm:main}.

The present paper is organized as follows.
In Section \ref{sec:2}, we derive a localized Pohozaev
identity and obtain local energy estimates.
Section \ref{sec:lift-convexity} establishes a sharp two-point
inequality for Gaussian kernels on the line.
In Section \ref{sec:fields}, we extend the integral system to positive
heights and estimate the error due to the exponential weight.
Finally, in Section \ref{sec:proof}, we apply the two-point inequality
to the Newton and Hartree terms and complete the proof of
Theorem \ref{thm:main}.

\medskip
\noindent\textbf{Notation.} We collect here some  main notation used throughout this paper.
\begin{itemize}[leftmargin=*,topsep=4pt,itemsep=3pt,parsep=0pt,beginpenalty=10000]
    \item We denote by $\N=\{1,2,\ldots\}$ the set of positive integers
    and set $\N_0=\N\cup\{0\}$. For a set $D$, we write
    $\mathbf{1}_D$ for its indicator function.

    \item For $r>0$ and $z\in\R^N$, we set
    $B_r(z)=\{x\in\R^N:|x-z|<r\}$ and $B_r=B_r(0)$.
    We write $\d S$ for the surface measure and
    $|\mathbb S^{N-1}|$ for the surface area of
    $\mathbb S^{N-1}=\pa  B_1$.

    \item For a unit vector $\mathbf e\in\R^N$, we write
    $\pa _{\mathbf e}=\mathbf e\cdot\nabla$ and
    $\mathbf e^\perp=\{x\in\R^N:x\cdot\mathbf e=0\}$.
    We write $\mathsf M\succeq0$ if a real symmetric matrix
    $\mathsf M$ is positive semidefinite.

    \item We set $n=N-2$ and $\al =N-\mu$ and denote
    the Newton and Hartree kernels by
    \[
       \G(x)=\frac{1}{n|\mathbb S^{N-1}|\,|x|^n},
       \quad \mathcal K(x)=\frac{1}{|x|^\mu},
       \quad x\in\R^N\setminus\{0\}.
    \]

    \item We denote by $(u,v)$ a solution of \eqref{maineq}
    and by $(U,V)$ the normalized limit in \eqref{eq:lift-system}.
    For the potentials $B$ and $A$ in \eqref{eq:lift-system},
    we set
    \[
       g=-\Delta U=BV^{p-1},\quad
       f=-\Delta V=AU^{q-1}.
    \]
    Throughout this paper, the subscripts $p$ and $q$
    correspond to the first and second equations, resp.,
    even if $p=q$.

    \item We set $m_q=Uf$ and $m_p=Vg$ in the definition
    of the local energy $E(R)$ in \eqref{eq:local-mass}.
    We use $\Pi$ for the Newton interaction measure and
    $\nu_q,\nu_p$ for the Hartree interaction measures
    in \eqref{eq:marginals}.
    The functions $W_R$ and $Q_R$ are the weights in
    $\mathcal W_R$ and $\mathcal P_R$ in
    \eqref{eq:pressure-terms}, resp.

    \item For fixed $x$, we write $F_x(h)=F(x,h)$ and
    $F_x'(h)=\pa _h F(x,h)$ whenever the derivative exists.
    At $h=0$, we simply write $F(x)=F(x,0)$.

    \item We denote probability and expectation by $\mathbb P$
    and $\mathbb E$, resp. In \eqref{eq:joint-average},
    $\mathbb E_{t,h}$ denotes expectation with respect to the joint
    law of $(Y,Z)$ for fixed $t>0$ and $h\geq0$. In \eqref{eq:gaussian-law},
    $\mathbb E_{\kap \mid x,y}^{L}$ denotes the average
    with respect to $\kap $ for fixed $x\neq y$.

    \item We use $c$ and $C$ to denote positive constants
    which may vary from line to line. A subscript indicates
    dependence on the corresponding parameters, for example,
    $C_\var$ and $C_{L,s}$.

    \item We write $a=O(b)$ if $|a|\leq C|b|$
    for some constant $C>0$, and $a=o(b)$ if $a/b\to0$
    in the indicated limit.
    For $a,b>0$, we write $a\asymp b$ if
    \[
        C^{-1}b\leq a\leq Cb
    \]
    for some constant $C\geq1$ independent of the variables
    in the estimate.
\end{itemize}

	\section{Pohozaev identity and local energy estimates}\label{sec:2}
	
	In this section, we first reduce the original problem
	to an integral system involving a pair of bounded
	positive functions. Since the solutions are not
	assumed to be integrable on $\R^N$, we derive a
	localized Pohozaev identity by introducing a smooth
	cut-off function, and then estimate the resulting
	boundary terms in terms of the local energy.

	\subsection{Rescaling and compactness}
	
	We first normalize $u$ and $v$ at the same point. We choose the
	rescaling so that the resulting functions $U_j,V_j$ have uniformly
	bounded ratios $(-\Delta U_j)/U_j$ and $(-\Delta V_j)/V_j$
	on balls with radii tending to infinity.
	By standard interior estimates, we can extract a
	subsequence of the rescaled pairs converging locally
	in $\R^N$.
	
	However, the local convergence of the rescaled functions
	does not necessarily imply the convergence of the
	corresponding Hartree potentials. Note that for any fixed
	$x\in\R^N$,
	\[
	\frac{|x-y|^{-\mu}}{|y|^{-\mu}}\to1
	\quad\text{ as }\, |y|\to+\infty.
	\]
	Consequently, the contributions from infinity, if nonzero
	in the limit, are independent of $x$. We denote the
	corresponding nonnegative constants in the two limiting
	potentials by $\beta_p$ and $\beta_q$, respectively.
	
	If $d_p=0$ or $d_q=0$, we omit the corresponding integral in 
	\eqref{eq:lift-system} and in the subsequent formulas, without 
	requiring this integral to be finite.

	We first describe the limiting pair $(U,V)$. 

	\begin{prop}\label{prop:lift-reduction}
		Assume that \eqref{maineq} admits a nonzero nonnegative classical
		solution under the assumptions of Theorem \ref{thm:main}.
		Then there exist bounded positive functions $U,V\in C^2(\R^N)$,
		positive finite potentials $A,B$ and nonnegative constants
		$d_p,d_q,\beta_p,\beta_q$ such that
	\be\label{eq:lift-system}
\begin{gathered}
    U(x)=\frac{1}{n|\mathbb S^{N-1}|}
    \int_{\R^N}\frac{g(y)}{|x-y|^n}\,\d y,
    \quad
    V(x)=\frac{1}{n|\mathbb S^{N-1}|}
    \int_{\R^N}\frac{f(y)}{|x-y|^n}\,\d y,\\
    g(x)=-\Delta U(x)=B(x)V(x)^{p-1},
    \quad
    f(x)=-\Delta V(x)=A(x)U(x)^{q-1},\\
    B(x)=\beta_p+d_p\int_{\R^N}
    \frac{V(y)^p}{|x-y|^\mu}\,\d y,
    \quad
    A(x)=\beta_q+d_q\int_{\R^N}
    \frac{U(y)^q}{|x-y|^\mu}\,\d y.
\end{gathered}
\ee
		for all $x\in\R^N$. Moreover, $U(0)=V(0)=1$ and
		\[
		\frac{g(x)}{U(x)},\,\frac{f(x)}{V(x)}\in(0,4],
		\quad \forall\,  x\in\R^N.
		\]
		Define
		\be\label{eq:reduced-powers}
		r_p=		\left\{\begin{aligned}
			&2p-1&& \text{ if }\, d_p>0,\\
			&p-1&& \text{ if }\, d_p=0,
		\end{aligned}\right.
		\quad
		r_q=\left\{\begin{aligned}
			&2q-1&& \text{ if }\, d_q>0,\\
			&q-1&& \text{ if }\, d_q=0.
		\end{aligned}\right.
		\ee
		Then $r_pr_q>1$.
	\end{prop}

	\begin{proof}
		Let $(u,v)$ be a nonzero nonnegative classical solution of
		\eqref{maineq}. By the strong minimum principle, each component
		is either positive or identically zero in $\R^N$. If one component
		is identically zero, then it follows from \eqref{maineq} that
		the other component is also identically zero, which contradicts
		the assumption that $(u,v)$ is nonzero. Therefore, we have
		$u,v>0$ in $\R^N$.
		
		\textbf{Step 1.} Rescaling and compactness. 

		To apply Harnack's inequality to both components on the same
		ball, we define
		\[
		M(x):=\sqrt{\frac{-\Delta u(x)}{u(x)}}+
		\sqrt{\frac{-\Delta v(x)}{v(x)}}.
		\]
		It follows from \eqref{maineq} that $M$ is positive and
		continuous in $\R^N$. By the doubling argument (see, e.g., 
		\cite{PQS2007}), for each
		$j\in\N$, there exists  $y_j\in\R^N$ such that
		\[
		M(y)\leq 2M(y_j),\quad
		\forall\, \, |y-y_j|\leq\frac{j+2}{M(y_j)}.
		\]
		Indeed, for any fixed $j\in\N$, if this were false,
		then starting from an arbitrary point $x_0\in\R^N$, we could
		inductively choose a sequence $\{x_k\}$ such that
		\[
		M(x_{k+1})>2M(x_k),\quad
		|x_{k+1}-x_k|\leq\frac{j+2}{M(x_k)}
		\leq\frac{j+2}{2^kM(x_0)}.
		\]
		Thus, we have
		\[
		\sum_{k=0}^{+\infty}|x_{k+1}-x_k|
		\leq\frac{j+2}{M(x_0)}\sum_{k=0}^{+\infty}\frac{1}{2^k}
		=\frac{2(j+2)}{M(x_0)}<+\infty.
		\]
		This implies that $\{x_k\}$ is a Cauchy sequence and hence
		converges to some point in $\R^N$. On the other hand,
		\[
		M(x_k)\geq 2^kM(x_0)\to+\infty
		\quad\text{ as }\, \, k\to+\infty,
		\]
		which contradicts the continuity of $M$. Therefore, for each
		$j\in\N$, there exists a point $y_j\in\R^N$ with the
		desired property.
		
		Let $l_j=1/M(y_j)$ and define
		\[
		U_j(x):=\frac{u(y_j+l_jx)}{u(y_j)},\quad
		V_j(x):=\frac{v(y_j+l_jx)}{v(y_j)}.
		\]
		Clearly, $U_j(0)=V_j(0)=1$. By the chain rule and the
		choice of $y_j$, we have
		\[
		\sqrt{\frac{-\Delta U_j(x)}{U_j(x)}}+
		\sqrt{\frac{-\Delta V_j(x)}{V_j(x)}}
		=l_jM(y_j+l_jx)\leq 2,\quad \forall\,  x\in B_{j+2}.
		\]
		Moreover, by the definition of $l_j$, the sum on the
		left-hand side is equal to $1$ at $x=0$. In particular,
		we have
		\[
		\frac{-\Delta U_j(x)}{U_j(x)}\in[0,4],\quad
		\frac{-\Delta V_j(x)}{V_j(x)}\in[0,4],
		\quad \forall\, x\in B_{j+2}.
		\]
		Thus, both $U_j$ and $V_j$ satisfy equations of the form
		$-\Delta W=c(x)W$ with $c(x)\in[0,4]$ in $B_{j+2}$.
		
		Fix any $L>1$. For $j$ sufficiently large such that
		$j+2\geq4L$, by Harnack's inequality and the fact that
		$U_j(0)=V_j(0)=1$, we obtain
		\[
		U_j(x),V_j(x)\in[C_L^{-1},C_L],\quad \forall\, x\in B_{2L},
		\]
		where $C_L>0$ is independent of $j$. Moreover, from the
		above estimates for $-\Delta U_j/U_j$ and $-\Delta V_j/V_j$,
		we have
		\[
		|\Delta U_j|+|\Delta V_j|\leq8C_L
		\quad\text{ in }\, B_{2L}.
		\]
		Then, by the interior elliptic estimates, for any fixed $s>N$,
		we derive that
		\[
		\|U_j\|_{W^{2,s}(B_L)}+\|V_j\|_{W^{2,s}(B_L)}
		\leq C_{L,s},
		\]
		where $C_{L,s}>0$ is independent of $j$.
		By the compact embedding of $W^{2,s}(B_L)$ into
		$C^1(\overline{B_L})$ and a diagonal argument, we may
		assume, after passing to a subsequence, that
		\[
		U_j\to U,\quad V_j\to V
		\quad\text{ in }\, C^1_{loc }(\R^N)
		\quad\text{ as }\, \, j\to+\infty.
		\]
		From the above estimates and the normalization
		$U_j(0)=V_j(0)=1$, we conclude that $U,V>0$ in $\R^N$
		and $U(0)=V(0)=1$.
		
		\textbf{Step 2.} Convergence of the potentials. 

		By the change of variables $y=y_j+l_jz$ and the definition
		of $V_j$, we have
		\[
		\int_{\R^N}\frac{v(y)^p}{|y_j+l_jx-y|^\mu}\,\d y
		=l_j^{N-\mu}v(y_j)^p
		\int_{\R^N}\frac{V_j(z)^p}{|x-z|^\mu}\,\d z.
		\]
		Similarly, applying the same change of variables to the
		second potential, we deduce from \eqref{maineq} that
		$(U_j,V_j)$ satisfies
		\be\label{eq:rescaled-system}
		-\Delta U_j(x)=\widehat{B}_j(x)V_j(x)^{p-1},\quad
		-\Delta V_j(x)=\widehat{A}_j(x)U_j(x)^{q-1},
		\ee
		where
	\[
			\widehat{B}_j(x)= d_{p,j}\int_{\R^N}
			\frac{V_j(y)^p}{|x-y|^\mu}\,\d y,\quad 
			\widehat{A}_j(x)= d_{q,j}\int_{\R^N}
			\frac{U_j(y)^q}{|x-y|^\mu}\,\d y,		
	\]
    with
    \[
    d_{p,j}=\frac{l_j^{2+\al }v(y_j)^{2p-1}}{u(y_j)},\quad d_{q,j}=\frac{l_j^{2+\al }u(y_j)^{2q-1}}{v(y_j)}.
    \]
		By the normalization in Step 1 and \eqref{eq:rescaled-system},
		we have
		\[
		\sqrt{\widehat{B}_j(0)}+\sqrt{\widehat{A}_j(0)}=1.
		\]
		In particular, $\widehat{B}_j(0),\widehat{A}_j(0)\in(0,1]$. Moreover, by the
		lower bounds for $U_j$ and $V_j$ obtained in Step 1, we have,
		for $j$ sufficiently large,
		\begin{align*}
			1\geq \widehat{B}_j(0)\geq&\,d_{p,j}
			\Big(\inf_{y\in B_1}V_j(y)\Big)^p
			\int_{B_1}|y|^{-\mu}\,\d y
			\geq c\,d_{p,j},\\
			1\geq \widehat{A}_j(0)\geq&\,d_{q,j}
			\Big(\inf_{y\in B_1}U_j(y)\Big)^q
			\int_{B_1}|y|^{-\mu}\,\d y
			\geq c\,d_{q,j},
		\end{align*}
		where $c>0$ is independent of $j$. Thus, both $d_{p,j}$
		and $d_{q,j}$ are uniformly bounded. Passing to a further
		subsequence if necessary, we may assume that
		\[
		d_{p,j}\to d_p,\quad d_{q,j}\to d_q
		\quad\text{ as }\, \,j\to+\infty,
		\]
		for some constants $d_p,d_q\geq0$, and that both $\widehat{B}_j(0)$
		and $\widehat{A}_j(0)$ converge.
		
		However, the local uniform convergence of $V_j$ does not directly
		imply that of $\widehat{B}_j$, since the integral defining $\widehat{B}_j$ is taken
		over the whole space $\R^N$. To overcome this difficulty, we first
		estimate the difference $\widehat{B}_j(x)-\widehat{B}_j(0)$. For any fixed $L>1$,
		let $R>2L$. By the mean value theorem, for any $|x|\leq L$
		and $|y|>R$, we have
		\[
		\Big|\frac{1}{|x-y|^\mu}-\frac{1}{|y|^\mu}\Big|
		\leq CL|y|^{-\mu-1}\leq\frac{CL}{R}|y|^{-\mu}.
		\]
		Thus, by the definition of $\widehat{B}_j$, we obtain
		\begin{align}
			&\,\Big|\widehat{B}_j(x)-\widehat{B}_j(0)-d_{p,j}\int_{B_R}
			\Big(\frac{1}{|x-y|^\mu}-\frac{1}{|y|^\mu}\Big)
			V_j(y)^p\,\d y\Big|\nonumber\\
			\leq&\,\frac{CL}{R}d_{p,j}\int_{\R^N\setminus B_R}
			\frac{V_j(y)^p}{|y|^\mu}\,\d y\nonumber\\
			\leq&\,\frac{CL}{R}\widehat{B}_j(0)\leq\frac{CL}{R},
			\quad\forall\,  x\in\overline{B_L}.
			\label{eq:potential-difference}
		\end{align}
		For any fixed $R>2L$, it follows from the convergence of
		$d_{p,j}$ and $V_j$ that
		\[
		d_{p,j}V_j^p\to d_pV^p
		\quad\text{ uniformly in }\,\overline{B_R}	
		\]
  as $j\to+\infty$.
		Moreover, noting that $\mu\in(0,N)$, we have
		\[
		\int_{B_R}\frac{1}{|x-y|^\mu}\,\d y
		\leq\int_{B_{R+L}}\frac{1}{|z|^\mu}\,\d z<+\infty,
		\quad\forall\,  x\in\overline{B_L}.
		\]
		Therefore,
\[
		d_{p,j}\int_{B_R}
			\Big(\frac{1}{|x-y|^\mu}-\frac{1}{|y|^\mu}\Big)
			V_j(y)^p\,\d y
			\to d_p\int_{B_R}
			\Big(\frac{1}{|x-y|^\mu}-\frac{1}{|y|^\mu}\Big)
			V(y)^p\,\d y
	\]
		uniformly in $\overline{B_L}$ as $j\to+\infty$.
		
		We first consider the case $d_p=0$. Letting $j\to+\infty$
		and then $R\to+\infty$ in \eqref{eq:potential-difference},
		we obtain
		\[
		\lim_{j\to+\infty}\sup_{x\in\overline{B_L}}
		|\widehat{B}_j(x)-\widehat{B}_j(0)|=0.
		\]
		Since $L>1$ is arbitrary and $\widehat{B}_j(0)$ converges, we conclude
		that $\widehat{B}_j$ converges locally uniformly in $\R^N$ to the
		constant
		\[
		\beta_p:=\lim_{j\to+\infty}\widehat{B}_j(0).
		\]
		
		We next consider the case $d_p>0$. By Fatou's lemma and
		the convergence of $d_{p,j}$ and $V_j$, we have
		\[
		d_p\int_{\R^N}\frac{V(y)^p}{|y|^\mu}\,\d y
		\leq\lim_{j\to+\infty}\widehat{B}_j(0)\leq1.
		\]
		Moreover, for any $|x|\leq L$ and $|y|>2L$, we have
		\[
		\frac{1}{|x-y|^\mu}\leq\frac{2^\mu}{|y|^\mu}.
		\]
		Thus, for any $R>2L$, we obtain
		\[
		\sup_{x\in\overline{B_L}}
		\int_{\R^N\setminus B_R}\frac{V(y)^p}{|x-y|^\mu}\,\d y
		\leq2^\mu\int_{\R^N\setminus B_R}
		\frac{V(y)^p}{|y|^\mu}\,\d y\to0
		\quad\text{ as }\, \,R\to+\infty.
		\]
		Therefore, letting $j\to+\infty$ and then $R\to+\infty$
		in \eqref{eq:potential-difference}, we deduce that
		$\widehat{B}_j(x)\to B(x)$ uniformly in $\overline{B_L}$, where
		\[
			B(x)=\beta_p+d_p\int_{\R^N}
			\frac{V(y)^p}{|x-y|^\mu}\,\d y,\quad 
			\beta_p:=\lim_{j\to+\infty}\widehat{B}_j(0)
			-d_p\int_{\R^N}\frac{V(y)^p}{|y|^\mu}\,\d y\geq0.
	\]
		Since $L>1$ is arbitrary, in both cases $d_p=0$ and $d_p>0$,
		we conclude that $\widehat{B}_j\to B$ locally uniformly in $\R^N$.
		
		Similarly, replacing $V_j,p,d_{p,j}$ by $U_j,q,d_{q,j}$,
		respectively, and arguing as above, we obtain that
		$\widehat{A}_j\to A$ locally uniformly in $\R^N$, where $A$ is given
		by \eqref{eq:lift-system} with $\beta_q\geq0$.
		
		\textbf{Step 3.} Passing to the limit and proving positivity. 

		By the local uniform convergence of $U_j,V_j,\widehat{A}_j$ and $\widehat{B}_j$
		obtained in Steps 1 and 2, both right-hand sides of
		\eqref{eq:rescaled-system} converge locally uniformly in $\R^N$.
		Multiplying both equations in \eqref{eq:rescaled-system} by
		any test function $\varphi\in C_c^\infty(\R^N)$, integrating
		by parts and then letting $j\to+\infty$, we obtain
		\[
		-\Delta U=BV^{p-1}=g,\quad -\Delta V=AU^{q-1}=f
		\quad\text{in the distributional sense in }\,\R^N.
		\]
		Moreover, from the estimates and the normalization in Steps 1
		and 2, we deduce that
		\be\label{eq:normalized-limit}
		\frac{g(x)}{U(x)},\,\frac{f(x)}{V(x)}\in[0,4]\quad (x\in\R^N),\quad 
		\sqrt{A(0)}+\sqrt{B(0)}=1.
		\ee
		
		We next study the regularity of $B$ and $A$.
		If $d_p=0$, then $B\equiv\beta_p$ in $\R^N$.
		Hence, we only need to consider the case $d_p>0$.
		To deal with the singularity of the kernel $\mathcal K$ at
		the origin, for any fixed $L>1$, we choose a cut-off function
		$\chi\in C_c^\infty(\R^N)$ such that $\chi(x)\in[0,1]$ for all $x$
		and $\chi\equiv1$ on $B_{2L}$. Then, by the change of variables
		$z=x-y$, we have
\[
			\int_{\R^N}\frac{V(y)^p}{|x-y|^\mu}\,\d y
			=\int_{\R^N}
			\frac{\chi(x-z)V(x-z)^p}{|z|^\mu}\,\d z+\int_{\R^N}
			\frac{(1-\chi(y))V(y)^p}{|x-y|^\mu}\,\d y,
			\quad\forall\,  x\in B_L.
\]
		For any $x\in B_L$, since $\chi V^p\in C_c^1(\R^N)$
		and $|z|^{-\mu}$ is locally integrable in $\R^N$,
		we can differentiate under the first integral.
		For the second integral, noting that $|y|\geq2L$ whenever
		$1-\chi(y)\neq0$, we have
		\[
		|\nabla_x\mathcal K(x-y)|
		\leq C|x-y|^{-\mu-1}
		\leq C_L|y|^{-\mu}.
		\]
		Recall from Step 2 that
		\[
		\int_{\R^N}\frac{V(y)^p}{|y|^\mu}\,\d y<+\infty.
		\]
		Hence, by the dominated convergence theorem, we can also
		differentiate under the second integral. This implies that
		$B\in C^1(B_L)$. Since $L>1$ is arbitrary, we have
		$B\in C^1_{loc }(\R^N)$. Similarly, we can show that
		$A\in C^1_{loc }(\R^N)$.
		
		Moreover, since $U,V\in C^1_{loc }(\R^N)$ and
		$U,V>0$ in $\R^N$, we have
		\[
		BV^{p-1},\,AU^{q-1}\in C^1_{loc }(\R^N).
		\]
		Therefore, by the interior Schauder estimates, we deduce
		that $U,V\in C^2(\R^N)$ and
		\[
		-\Delta U(x)=B(x)V(x)^{p-1},\quad
		-\Delta V(x)=A(x)U(x)^{q-1},
		\quad\forall\,  x\in\R^N.
		\]
		
		We first observe that there is no positive function
		$W\in C^2(\R^N)$ satisfying $-\Delta W\geq c$ in $\R^N$
		for some constant $c>0$. Indeed, if such a function exists, then
		\[
		-\Delta\Big(W(x)+\frac{c}{2N}|x|^2\Big)\geq0
		\quad\text{ in }\,\R^N.
		\]
		Thus, by the mean value inequality for superharmonic functions,
		we have
		\be\label{eq:mean-obstruction}
		\frac{1}{|\pa  B_t|}\int_{\pa  B_t}W(x)\,\d S_x
		\leq W(0)-\frac{ct^2}{2N},\quad\forall\,  t>0,
		\ee
		which contradicts the positivity of $W$ in $\R^N$ for
		$t$ sufficiently large.
		
		We now prove that $A,B>0$ in $\R^N$. Indeed, if there
		exists some point $x_0\in\R^N$ such that $B(x_0)=0$, then,
		since
		\[
		B(x)=\beta_p+d_p\int_{\R^N}
		\frac{V(y)^p}{|x-y|^\mu}\,\d y
		\]
		with $d_p,\beta_p\geq0$ and $V>0$ in $\R^N$, we must have
		$d_p=\beta_p=0$. Hence $B\equiv0$ in $\R^N$, and thus
		\[
		-\Delta U=0\quad\text{ in }\,\R^N.
		\]
		By Liouville's theorem for positive harmonic functions
		and the fact that $U(0)=1$, we obtain $U\equiv1$ in $\R^N$.
		If $d_q>0$, then, by the definition of $A$, we have
		\[
		A(0)=\beta_q+d_q\int_{\R^N}\frac{1}{|y|^\mu}\,\d y
		=+\infty,
		\]
		which contradicts the finiteness of $A(0)$. Therefore,
		we must have $d_q=0$. Moreover, noting that $B(0)=0$,
		we deduce from \eqref{eq:normalized-limit} that
		$A\equiv\beta_q=A(0)=1$ in $\R^N$. Consequently,
		\[
		-\Delta V=AU^{q-1}=1\quad\text{ in }\,\R^N,
		\]
		which contradicts \eqref{eq:mean-obstruction} and the
		positivity of $V$. Therefore, we must have $B>0$ in $\R^N$.
		Similarly, interchanging the roles of the two equations
		and arguing as above, we conclude that $A>0$ in $\R^N$.
		
		\textbf{Step 4.} Boundedness and the Newton formulas. 

		Motivated by the work of Li \cite{L2004} and Chen, Li and Ou \cite{CLO2006},
		we first prove that $U$ and $V$ are bounded in $\R^N$
		and then derive their integral representation formulas.
		
		For any $x\in\R^N$, we have
		\[
		-\Delta V=\frac{f}{V}V\quad\text{ in }\,B_2(x),
		\]
		where $f(y)/V(y)\in(0,4]$ for $y\in B_2(x)$ by \eqref{eq:normalized-limit} and
		the positivity of $f$. Thus, by Harnack's inequality,
		we obtain
		\[
		\inf_{y\in B_1(x)}V(y)\geq cV(x),
		\]
		where $c>0$ is independent of $x$. If $d_p>0$, then
		\[
			B(x)\geq d_p\int_{B_1(x)}
			\frac{V(y)^p}{|x-y|^\mu}\,\d y
			\geq cV(x)^p\int_{B_1}\frac{1}{|z|^\mu}\,\d z
			\geq cV(x)^p,\quad\forall\,  x\in\R^N.
		\]
		This, together with the fact that $g=BV^{p-1}$, yields
		\[
		g(x)\geq cV(x)^{2p-1},\quad\forall\,  x\in\R^N.
		\]
		If $d_p=0$, then $B\equiv\beta_p>0$ in $\R^N$, and hence
		\[
		g(x)=\beta_p V(x)^{p-1},\quad\forall\,  x\in\R^N.
		\]
		Similarly, arguing as above for $U$ and $f$ and recalling
		the definitions of $r_p$ and $r_q$ in
		\eqref{eq:reduced-powers}, we obtain
		\be\label{eq:power-controls}
		cV^{r_p}\leq g\leq4U,\quad
		cU^{r_q}\leq f\leq4V
		\quad\text{ in }\,\R^N.
		\ee
		It follows from \eqref{eq:power-controls} that
		\[
		V\geq cU^{r_q},\quad U\geq cV^{r_p}
		\quad\text{ in }\,\R^N.
		\]
		Consequently, we have
		\[
		cU^{r_pr_q}\leq g\leq4U,\quad
		cV^{r_pr_q}\leq f\leq4V
		\quad\text{ in }\,\R^N.
		\]
		
		We first show that $r_pr_q\geq1$. Indeed, if $r_pr_q<1$,
		then it follows from the above inequalities that
		\[
		U^{1-r_pr_q}\geq\frac{c}{4}
		\quad\text{ in }\,\R^N.
		\]
		Since $1-r_pr_q>0$, we deduce that $U$ is bounded
		from below by a positive constant in $\R^N$. Thus,
		\[
		-\Delta U=g\geq cU^{r_pr_q}\geq c'>0
		\quad\text{ in }\,\R^N,
		\]
		which contradicts \eqref{eq:mean-obstruction}.
		Therefore, we must have $r_pr_q\geq1$.

		We next rule out the case $r_pr_q=1$. In this case, it
		follows from the above inequalities that
		\[
		-\Delta U\geq cU\quad\text{ in }\,\R^N.
		\]
		Let $\lam _1(B_t)$ be the first Dirichlet eigenvalue of
		$-\Delta$ on $B_t$ and $\phi_t$ be a corresponding positive
		eigenfunction. Then
		\[
		-\Delta\phi_t=\lam _1(B_t)\phi_t
		\quad\text{ in }\,B_t,
		\]
		and $\phi_t=0$, $\pa _\nu\phi_t<0$ on $\pa  B_t$, where $\nu$ is the outward unit normal.
		Thus, by Green's formula, we obtain
		\begin{align*}
			c\int_{B_t}U(x)\phi_t(x)\,\d x
			\leq&\,\int_{B_t}(-\Delta U)(x)\phi_t(x)\,\d x\\
			=&\,\lam _1(B_t)\int_{B_t}U(x)\phi_t(x)\,\d x
			+\int_{\pa  B_t}U(x)\pa _\nu\phi_t(x)\,\d S_x\\
			\leq&\,\lam _1(B_t)\int_{B_t}U(x)\phi_t(x)\,\d x.
		\end{align*}
		Since $U,\phi_t>0$ in $B_t$, we deduce that
		\[
		c\leq\lam _1(B_t)=\frac{\lam _1(B_1)}{t^2},
		\quad\forall\,  t>0,
		\]
		which is impossible for $t$ sufficiently large.
		Therefore, we must have $r_pr_q>1$.
		
		It then follows from the above inequalities that
		\[
		U^{r_pr_q-1}\leq C,\quad V^{r_pr_q-1}\leq C
		\quad\text{ in }\,\R^N.
		\]
		Since $r_pr_q>1$, we conclude that both $U$ and $V$ are
		bounded in $\R^N$. This, together with
		\eqref{eq:power-controls}, implies that both $f$ and $g$
		are also bounded in $\R^N$.
		
		For any $x\in\R^N$ and $t>0$, applying Green's representation
		formula to $U$ on $B_t(x)$, we have
		\[
			U(x)=\frac{1}{|\pa  B_t(x)|}
			\int_{\pa  B_t(x)}U(y)\,\d S_y+\frac{1}{n|\mathbb S^{N-1}|}\int_{B_t(x)}
			\Big(\frac{1}{|x-y|^n}-\frac{1}{t^n}\Big)g(y)\,\d y.
		\]
		Since $U,g>0$ in $\R^N$, letting $t\to+\infty$ and applying
		the monotone convergence theorem, we obtain
		\be\label{eq:newton-minorant}
		\frac{1}{n|\mathbb S^{N-1}|}
		\int_{\R^N}\frac{g(y)}{|x-y|^n}\,\d y
		\leq U(x),\quad\forall\,  x\in\R^N.
		\ee
		For any $\varphi\in C_c^\infty(\R^N)$, it follows from
		\eqref{eq:newton-minorant} that
		\[
		\frac{1}{n|\mathbb S^{N-1}|}
		\int_{\R^N}\int_{\R^N}
		\frac{g(y)|\Delta\varphi(x)|}{|x-y|^n}\,\d y\,\d x
		\leq\int_{\R^N}U(x)|\Delta\varphi(x)|\,\d x<+\infty.
		\]
		Thus, by Fubini's theorem and the fact that $\G$ is the
		fundamental solution of $-\Delta$, we derive
		\begin{align*}
			&\,\frac{1}{n|\mathbb S^{N-1}|}
			\int_{\R^N}\Big(\int_{\R^N}
			\frac{g(y)}{|x-y|^n}\,\d y\Big)
			(-\Delta\varphi)(x)\,\d x\\
			=&\,\int_{\R^N}g(y)
			\Big(\frac{1}{n|\mathbb S^{N-1}|}
			\int_{\R^N}\frac{(-\Delta\varphi)(x)}{|x-y|^n}
			\,\d x\Big)\,\d y\\
			=&\,\int_{\R^N}g(y)\varphi(y)\,\d y.
		\end{align*}
		Arguing as in Step 3 and using the finiteness of the integral
		in \eqref{eq:newton-minorant} at $x=0$, we see that this
		integral is continuous in $\R^N$. Hence, by
		\eqref{eq:newton-minorant}, the above identity and Weyl's lemma,
		the function
		\[
		U(x)-\frac{1}{n|\mathbb S^{N-1}|}
		\int_{\R^N}\frac{g(y)}{|x-y|^n}\,\d y
		\]
		is nonnegative and harmonic in $\R^N$. By Liouville's theorem,
		this function must be a nonnegative constant. If this constant
		were positive, then $\inf_{\R^N}U>0$. This, together with
		\eqref{eq:power-controls}, yields
		\[
		-\Delta V=f\geq cU^{r_q}\geq c'>0
		\quad\text{ in }\,\R^N,
		\]
		which contradicts \eqref{eq:mean-obstruction}. Therefore,
		we must have
		\[
		U(x)=\frac{1}{n|\mathbb S^{N-1}|}
		\int_{\R^N}\frac{g(y)}{|x-y|^n}\,\d y,
		\quad\forall\,  x\in\R^N.
		\]
		Similarly, we can derive the integral representation formula
		for $V$ in \eqref{eq:lift-system}.
	\end{proof}

\begin{cor}\label{cor:ball-estimates}
		For the pair $(U,V)$ in Proposition \ref{prop:lift-reduction},
		let $(\si ,\tau)$ be the unique solution of
		\be\label{eq:lift-weights}
		r_p\tau-\si =
		\left\{\begin{aligned}
			&2+\al && \text{ if }\, d_p>0,\\
			&2 && \text{ if }\, d_p=0,
		\end{aligned}\right.
		\quad
		r_q\si -\tau=
	\left\{\begin{aligned}
			&2+\al && \text{ if }\, d_q>0,\\
			&2&& \text{ if }\, d_q=0.
	\end{aligned}\right.
		\ee
		Then $\si ,\tau>0$ and $\delta:=\si +\tau-n>0$.
		For any $z\in\R^N$ and $t>0$, we have
		\be\label{eq:scaled-minima}
		t^\si \inf_{x\in B_t(z)}U(x)
		+t^\tau\inf_{x\in B_t(z)}V(x)\leq C
		\ee
		and
		\be\label{eq:mass}
		\int_{B_t(z)}g(x)\,\d x\leq Ct^{n-\si },
		\quad
		\int_{B_t(z)}f(x)\,\d x\leq Ct^{n-\tau},
		\ee
		where $C>0$ is independent of $z$ and $t$.
	\end{cor}

	\begin{proof}
		We first show that $\si ,\tau>0$. Multiplying the second
		equation in \eqref{eq:lift-weights} by $r_p$ and adding it
		to the first, we obtain
		\[
		(r_pr_q-1)\si >0.
		\]
		Since $r_pr_q>1$, we have $\si >0$. Similarly, we can
		show that $\tau>0$. Note also that the solution
		$(\si ,\tau)$ of \eqref{eq:lift-weights} is unique
		since $r_pr_q-1\neq0$.
		
		Let $S:=\si +\tau$. By the definitions of $r_p$ and $r_q$
		in \eqref{eq:reduced-powers} and the equations in
		\eqref{eq:lift-weights}, we have
		\be\label{eq:mass-rates}
		q\si =
		\left\{\begin{aligned}
		    &\frac{S+2+\al }{2}&& \text{ if }\,d_q>0,\\
			&S+2&& \text{ if }\,d_q=0,
		\end{aligned}\right.
		\quad
		p\tau=
			\left\{\begin{aligned}
			&\frac{S+2+\al }{2}&& \text{ if }\,d_p>0,\\
			&S+2&& \text{ if }\,d_p=0.
		\end{aligned}\right.
		\ee
		We now prove that $S>n$. Indeed, if $S\leq n$, then,
		recalling that $n=N-2$ and $\al =N-\mu$, we have
		\[
			\frac{S+2+\al }{2S}
			\geq\frac{n+2+\al }{2n}
			=\frac{N-\frac{\mu}{2}}{n},\quad 
			\frac{S+2}{S}
			\geq \frac{N}{n}
			>\frac{N-\frac{\mu}{2}}{n}.
		\]
		Dividing the two equations in \eqref{eq:mass-rates} by
		$qS$ and $pS$, respectively, and using the above inequalities
		and \eqref{eq:strict}, we obtain
		\[
		1=\frac{\si }{S}+\frac{\tau}{S}
		\geq\frac{N-\frac{\mu}{2}}{n}\Big(\frac{1}{q}+\frac{1}{p}\Big)>1,
		\]
		which is impossible. Therefore, we must have $S>n$, i.e.,
		$\delta=S-n>0$.
		
		For any $z\in\R^N$ and $t>0$, let $D=B_t(z)$.
		Noting that $|x-y|\leq2t$ for any $x,y\in D$, we deduce
		from the integral representation formula for $U$ in
		\eqref{eq:lift-system} that
		\be\label{eq:ball-newton}
		\inf_{x\in D}U(x)
		\geq ct^{-n}\int_{B_t(z)}g(y)\,\d y
		\geq ct^2\inf_{x\in D}g(x).
		\ee
		Similarly, we have
		\[
		\inf_{x\in D}V(x)
		\geq ct^{-n}\int_{B_t(z)}f(y)\,\d y
		\geq ct^2\inf_{x\in D}f(x).
		\]
		These estimates, together with the fact that $g=BV^{p-1}$
		and $f=AU^{q-1}$, yield
		\begin{align}
			t^\si \inf_{x\in D}U(x)
			\geq&\,ct^{\si +2-(p-1)\tau}
			\Big(t^\tau\inf_{x\in D}V(x)\Big)^{p-1}
			\inf_{x\in D}B(x),\nonumber\\
			t^\tau\inf_{x\in D}V(x)
			\geq&\,ct^{\tau+2-(q-1)\si }
			\Big(t^\si \inf_{x\in D}U(x)\Big)^{q-1}
			\inf_{x\in D}A(x).
			\label{eq:minima-potential}
		\end{align}
		If $d_p>0$, then for any $x\in D$, we have
		\[
			B(x)\geq d_p\int_{B_t(z)}
			\frac{V(y)^p}{|x-y|^\mu}\,\d y
			\geq ct^\al \Big(\inf_{y\in D}V(y)\Big)^p
			=ct^{\al -p\tau}
			\Big(t^\tau\inf_{y\in D}V(y)\Big)^p.
		\]
		Recall from \eqref{eq:lift-weights} that
		\[
		\si +2+\al -(2p-1)\tau=0.
		\]
		If $d_p=0$, then $B\equiv\beta_p>0$ in $\R^N$ and
		\[
		\si +2-(p-1)\tau=0.
		\]
		Arguing similarly for $A$ and substituting these estimates
		into \eqref{eq:minima-potential}, we obtain
		\be\label{eq:minima-system}
			t^\si \inf_{x\in D}U(x)
			\geq c\Big(t^\tau\inf_{x\in D}V(x)\Big)^{r_p},
		\quad 
			t^\tau\inf_{x\in D}V(x)
			\geq c\Big(t^\si \inf_{x\in D}U(x)\Big)^{r_q},	
		\ee
		where $c>0$ is independent of $z$ and $t$.
		Combining the two inequalities in \eqref{eq:minima-system},
		we get
		\[
		\Big(t^\si \inf_{x\in D}U(x)\Big)^{r_pr_q-1}
		+\Big(t^\tau\inf_{x\in D}V(x)\Big)^{r_pr_q-1}
		\leq C.
		\]
		Since $r_pr_q>1$, the estimate \eqref{eq:scaled-minima}
		follows immediately.
		
		Finally, by \eqref{eq:ball-newton} and
		\eqref{eq:scaled-minima}, we have
		\[
		\int_{B_t(z)}g(y)\,\d y
		\leq Ct^n\inf_{x\in B_t(z)}U(x)
		\leq Ct^{n-\si }.
		\]
		Similarly, we obtain
		\[
		\int_{B_t(z)}f(y)\,\d y\leq Ct^{n-\tau}.
		\]
		This proves \eqref{eq:mass}.
	\end{proof}

	\subsection{Local energy estimates}
	
	Let $(U,V)$ be the pair obtained in
	Proposition \ref{prop:lift-reduction}. Multiplying the equations
	$-\Delta V=f$ and $-\Delta U=g$ by $U$ and $V$, respectively,
	we define
	\[
	m_q(x):=U(x)f(x)=A(x)U(x)^q,\quad
	m_p(x):=V(x)g(x)=B(x)V(x)^p.
	\]
	From the integral representation formulas in
	\eqref{eq:lift-system}, we have
	\begin{align*}
		m_q(x)=&\,\frac{1}{n|\mathbb S^{N-1}|}
		\int_{\R^N}\frac{f(x)g(y)}{|x-y|^n}\,\d y
		=\beta_q U(x)^q+d_q\int_{\R^N}
		\frac{U(x)^qU(y)^q}{|x-y|^\mu}\,\d y,\\
		m_p(x)=&\,\frac{1}{n|\mathbb S^{N-1}|}
		\int_{\R^N}\frac{g(x)f(y)}{|x-y|^n}\,\d y
		=\beta_p V(x)^p+d_p\int_{\R^N}
		\frac{V(x)^pV(y)^p}{|x-y|^\mu}\,\d y.
	\end{align*}
	Note that the integrands involving the Newton kernel in the
	above two identities are obtained from each other by
	interchanging $x$ and $y$. To compare the corresponding
	integrals with cut-off functions in $x$ and $y$, we define
	the following three nonnegative measures on
	$\R^{2N}=\R^N\times\R^N$:
	\begin{align*}
		\d\Pi(x,y)=&\,\frac{f(x)g(y)}
		{n|\mathbb S^{N-1}|\,|x-y|^n}\,\d x\,\d y,\\
		\d\nu_q(x,y)=&\,d_q\frac{U(x)^qU(y)^q}{|x-y|^\mu}
		\,\d x\,\d y,\\
		\d\nu_p(x,y)=&\,d_p\frac{V(x)^pV(y)^p}{|x-y|^\mu}
		\,\d x\,\d y.
	\end{align*}
	Here and throughout, we set $\nu_q=0$ if $d_q=0$ and
	$\nu_p=0$ if $d_p=0$. By Tonelli's theorem and the symmetry
	of the kernels, for any nonnegative measurable function
	$\psi$ on $\R^N$, we have
\be\label{eq:marginals}
\begin{gathered}
    \int_{\R^{2N}}\psi(x)\,\d\Pi(x,y)
    =\int_{\R^N}\psi(x)m_q(x)\,\d x,\\
    \int_{\R^{2N}}\psi(y)\,\d\Pi(x,y)
    =\int_{\R^N}\psi(y)m_p(y)\,\d y,\\
    \int_{\R^{2N}}\psi(x)\,\d\nu_q(x,y)
    =\int_{\R^{2N}}\psi(y)\,\d\nu_q(x,y)
    =\int_{\R^N}\psi(x)
    (m_q(x)-\beta_q U(x)^q)\,\d x,\\
    \int_{\R^{2N}}\psi(x)\,\d\nu_p(x,y)
    =\int_{\R^{2N}}\psi(y)\,\d\nu_p(x,y)
    =\int_{\R^N}\psi(x)
    (m_p(x)-\beta_p V(x)^p)\,\d x.
\end{gathered}
\ee
	For any $R>0$, define the local energy
	\be\label{eq:local-mass}
	E(R):=\int_{B_R}
	\Big(\frac{m_q(x)}{q}+\frac{m_p(x)}{p}\Big)\,\d x.
	\ee
	It follows from \eqref{eq:marginals} that the measure of
	the set of pairs $(x,y)$ with at least one of $x$ and $y$
	in $B_R$, with respect to each of $\Pi,\nu_q$ and $\nu_p$,
	is bounded by $CE(R)$.
	
	Since $U,V,f,g$ are positive and bounded in $\R^N$, we have
	\[
	0<E(R)\leq CR^N,\quad\forall\,  R>0.
	\]
	We claim that there exists a sequence $\{R_j\}$ with
	$R_j\to+\infty$ as $j\to+\infty$ such that
	\be\label{eq:double-radius}
	E(8R_j)\leq 8^{N+1}E(R_j),\quad j\in\N.
	\ee
	Indeed, if this were false, then there would exist some
	$R_0>0$ such that
	\[
	E(8R)>8^{N+1}E(R),\quad\forall\,  R\geq R_0.
	\]
	Applying the above inequality repeatedly, we obtain
	\[
	8^{k(N+1)}E(R_0)<E(8^kR_0)
	\leq C8^{kN}R_0^N,\quad\forall\,  k\in\N.
	\]
	Letting $k\to+\infty$, we arrive at a contradiction.
	
	In what follows, we always let $R\to+\infty$ along the
	sequence $\{R_j\}$ satisfying \eqref{eq:double-radius}.
	We denote by $o(E(R))$ a quantity whose ratio to $E(R)$
	tends to zero along this sequence. Note that
	$E(R)\geq E(1)>0$ for any $R\geq1$. Thus, any quantity
	tending to zero as $R\to+\infty$ along this sequence
	is also $o(E(R))$.
	
	Taking $\psi$ to be the characteristic function of
	$\overline{B_{8R}}$ in \eqref{eq:marginals} and using
	\eqref{eq:double-radius}, we obtain
	\begin{align}
		&\,(\Pi+\nu_q+\nu_p)
		\{(x,y)\in\R^{2N}:\min(|x|,|y|)\leq8R\}
		\nonumber\\
		\leq&\,3\int_{B_{8R}}(m_q(x)+m_p(x))\,\d x
		\nonumber\\
		\leq&\,3\max\{p,q\}E(8R)\leq CE(R).
		\label{eq:pair-balls}
	\end{align}
	Recall from Corollary \ref{cor:ball-estimates} that $\delta=\si +\tau-n>0$. We next show that,
	for any fixed $\var >0$, the $\Pi$-measure of the pairs
	$(x,y)$ satisfying $\min(|x|,|y|)\leq4R$ and
	$|x-y|>\var  R$ tends to zero as $R\to+\infty$.
	More precisely, we have
	\begin{align}
		&\,\Pi\{(x,y)\in\R^{2N}:
		\min(|x|,|y|)\leq4R,\ |x-y|>\var  R\}
		\nonumber\\
		\leq&\,C_\var R^{-\delta}=o(E(R)).
		\label{eq:near-newton}
	\end{align}
	To prove \eqref{eq:near-newton}, for any fixed $\var >0$
	and $x\in\R^N$, we decompose the region $|x-y|>\var  R$
	into annuli with $|x-y|\in(2^k\var R,2^{k+1}\var R]$,
	$k\in\N_0$. By \eqref{eq:mass}, we have
	\begin{align*}
	\frac{1}{n|\mathbb S^{N-1}|}
		\int_{\{y\in\R^N:|x-y|>\var  R\}}
		\frac{g(y)}{|x-y|^n}\,\d y
		\leq&\,C\sum_{k=0}^{+\infty}(2^k\var  R)^{-n}
		\int_{B_{2^{k+1}\var  R}(x)}g(y)\,\d y\\
		\leq&\,C\sum_{k=0}^{+\infty}
		(2^k\var  R)^{-\si }
		\leq C_\var  R^{-\si }.
	\end{align*}
	Similarly, we obtain
	\[
	\frac{1}{n|\mathbb S^{N-1}|}
	\int_{\{x\in\R^N:|x-y|>\var  R\}}
	\frac{f(x)}{|x-y|^n}\,\d x
	\leq C_\var  R^{-\tau}.
	\]
	Combining these two estimates and using \eqref{eq:mass} again,
	we derive
	\begin{align*}
		&\,\Pi\{(x,y)\in\R^{2N}:
		\min(|x|,|y|)\leq4R,\ |x-y|>\var  R\}\\
		\leq&\,C_\var \Big(
		R^{-\si }\int_{B_{4R}}f(x)\,\d x
		+R^{-\tau}\int_{B_{4R}}g(y)\,\d y\Big)\\
		\leq&\,C_\var  R^{n-\si -\tau}
		=C_\var  R^{-\delta}.
	\end{align*}
	Since $\delta>0$ and $E(R)\geq E(1)>0$ for $R\geq1$,
	we obtain \eqref{eq:near-newton}.

	\subsection{Lower estimate for \texorpdfstring{$\mathcal W_R-\mathcal P_R$}{W\_R-P\_R}}
	
	Let $\eta\in C_c^\infty(\R^N)$ be a radially nonincreasing
	cut-off function such that $\eta\equiv1$ in $B_1$ and
	$\eta\equiv0$ in $\R^N\setminus B_2$. For any $R>0$, define
	\[
	\eta_R(x):=\eta\Big(\frac{x}{R}\Big),\quad
	W_R(x):=-x\cdot\nabla\eta_R(x).
	\]
	Note that the map $x\mapsto x+tx\eta_R(x)$ reduces to the
	dilation $x\mapsto(1+t)x$ in $B_R$ and leaves the points
	outside $B_{2R}$ unchanged. The term $W_R$ arises from
	the change of volume under this map, as we shall see in
	Step 2 below. To study the change of distance between
	two points under the same map, we define
	\be\label{eq:cutoff-pairs}
	Q_R(x,y):=-\frac{(\eta_R(x)-\eta_R(y))(|x|^2-|y|^2)}
	{2|x-y|^2},\quad \forall\, x\neq y.
	\ee
	Set $Q_R(x,x)=0$. By the radial monotonicity of $\eta$,
	we have $W_R\geq0$ and $Q_R\geq0$. Moreover, $W_R$ is
	uniformly bounded and vanishes outside the annulus
	$\{x\in\R^N:|x|\in[R,2R]\}$, while $Q_R(x,y)=0$
	if both $x$ and $y$ lie outside $B_{2R}$.
	By the symmetry of $Q_R(x,y)$, it suffices to consider
	the case $|x|\leq2R$. Noting that
	$|x|+|y|\leq4R+|x-y|$, we deduce from
	\eqref{eq:cutoff-pairs} that
	\[
	Q_R(x,y)\leq C\min\Big\{1,\frac{|x-y|}{R}\Big\}
	\frac{4R+|x-y|}{|x-y|}\leq C,\quad \forall\, x\neq y,
	\]
	where $C>0$ is independent of $R$.
	
	We now define
\be\label{eq:pressure-terms}
\begin{gathered}
    \mathcal W_R:=\int_{\R^N}W_R(x)
    \Big(\frac{m_q(x)}{q}+\frac{m_p(x)}{p}\Big)\,\d x,\\
    \mathcal P_R:=n\int_{\R^{2N}}Q_R(x,y)\,\d\Pi(x,y)
    +\frac{\mu}{2q}\int_{\R^{2N}}Q_R(x,y)\,\d\nu_q(x,y)
    +\frac{\mu}{2p}\int_{\R^{2N}}Q_R(x,y)\,\d\nu_p(x,y).
\end{gathered}
\ee
	By the above estimates and \eqref{eq:marginals}, both
	$\mathcal W_R$ and $\mathcal P_R$ are finite.

	We now use the localized Pohozaev identity and \eqref{eq:strict}
	to estimate $\mathcal W_R-\mathcal P_R$ from below. 

	\begin{prop}\label{prop:lower}
		Assume that \eqref{eq:strict} holds. Then there exists
		a constant $c>0$ such that, for all sufficiently large
		$R$ along the sequence in \eqref{eq:double-radius},
		\be\label{eq:strict-pressure}
		\mathcal W_R\geq\mathcal P_R+cE(R).
		\ee
	\end{prop}
	
	\begin{proof}
		We first derive a Pohozaev identity for a general vector
		field $X$. Taking $X(x)=x\eta_R(x)$ in this identity,
		we then reduce the desired estimate for
		$\mathcal W_R-\mathcal P_R$ to a comparison between
		$\int_{\R^N}\eta_R(x)m_q(x)\,\d x$ and
		$\int_{\R^N}\eta_R(x)m_p(x)\,\d x$.
		
		\textbf{Step 1.} Changes in volume and distance. 

		For any $X\in C_c^1(\R^N,\R^N)$, the derivative at $t=0$
		of the Jacobian determinant of the map $x\mapsto x+tX(x)$
		is given by $(\operatorname{div}X)(x)$. For any $x\neq y$,
		define
		\[
		\Phi_X(x,y):=
		\frac{\d}{\d t}\ln|x+tX(x)-y-tX(y)|\Big|_{t=0}
		=\frac{(X(x)-X(y))\cdot(x-y)}{|x-y|^2}.
		\]
		Set $\Phi_X(x,x)=0$. By the mean value theorem, we have
		\[
		|\Phi_X(x,y)|\leq\|\nabla X\|_{L^\infty(\R^N)},
		\quad\forall\,  x,y\in\R^N.
		\]
		Note also that $\Phi_X(x,y)=0$ if both $x$ and $y$ lie
		outside the support of $X$. We claim that
		\begin{align}
			&\,\int_{\R^N}(\operatorname{div}X)(x)
			\Big(\frac{m_q(x)}{q}+\frac{m_p(x)}{p}\Big)\,\d x
			\nonumber\\
			=&\,n\int_{\R^{2N}}\Phi_X(x,y)\,\d\Pi(x,y)
			+\frac{\mu}{2q}\int_{\R^{2N}}\Phi_X(x,y)\,\d\nu_q(x,y)
		+\frac{\mu}{2p}\int_{\R^{2N}}\Phi_X(x,y)\,\d\nu_p(x,y).
			\label{eq:compact-virial}
		\end{align}
		Differentiating the integral representation formulas in
		\eqref{eq:lift-system} and noting that
		\[
		\nabla\G(z)=-n\G(z)\frac{z}{|z|^2},\quad
		\forall\,  z\in\R^N\setminus\{0\},
		\]
		we obtain
		\begin{align*}
			\int_{\R^N}f(x)X(x)\cdot\nabla U(x)\,\d x
			=&\,-n\int_{\R^{2N}}
			\frac{X(x)\cdot(x-y)}{|x-y|^2}\,\d\Pi(x,y),\\
			\int_{\R^N}g(y)X(y)\cdot\nabla V(y)\,\d y
			=&\,n\int_{\R^{2N}}
			\frac{X(y)\cdot(x-y)}{|x-y|^2}\,\d\Pi(x,y).
		\end{align*}
		Indeed, for $|x-y|\leq1$, the above integrals are finite
		since $f,g$ are bounded, $X$ has compact support and
		$|x-y|^{1-N}$ is locally integrable. For $|x-y|>1$,
		the finiteness follows from
		$|\nabla\G(x-y)|\leq n\G(x-y)$ and \eqref{eq:marginals}.
		
		Adding the above two identities and recalling the definition
		of $\Phi_X(x,y)$, we derive
		\begin{align}
			&\,\int_{\R^N}[f(x)X(x)\cdot\nabla U(x)
			+g(x)X(x)\cdot\nabla V(x)]\,\d x\nonumber\\
			=&\,-n\int_{\R^{2N}}
			\frac{(X(x)-X(y))\cdot(x-y)}{|x-y|^2}
			\,\d\Pi(x,y)\nonumber\\
			=&\,-n\int_{\R^{2N}}\Phi_X(x,y)\,\d\Pi(x,y).
			\label{eq:newton-variation}
		\end{align}
		
		Next, noting that $f\nabla U=A\nabla(U^q)/q$, we shall
		integrate by parts. Since $\nabla\mathcal K$ is not locally
		integrable when $\mu\geq N-1$, we first regularize the
		kernel $\mathcal K$. In the case $d_q>0$, for any
		$\var >0$, define
		\[
		A_\var (x):=\beta_q+d_q\int_{\R^N}
		\frac{U(y)^q}{(\var ^2+|x-y|^2)^{\frac{\mu}{2}}}\,\d y.
		\]
		For any fixed $\var >0$, the gradient of the regularized
		kernel is bounded near the origin and satisfies
		\[
	|\nabla_x(\var ^2+|x-y|^2)^{-\frac{\mu}{2}}|
		\leq\mu|x-y|^{-\mu},\quad |x-y|\geq1.
		\]
		Thus, by the finiteness of $A$ and the compact support of $X$,
		we can differentiate under the integral and apply Fubini's
		theorem. Interchanging $x$ and $y$ and taking the average
		of the resulting two expressions, we obtain
		\begin{align*}
			&\,\int_{\R^N}U(x)^qX(x)\cdot\nabla A_\var (x)\,\d x\\
			=&\,-\mu d_q\iint_{\R^N\times\R^N}
			\frac{X(x)\cdot(x-y)}{\var ^2+|x-y|^2}
			\frac{U(x)^qU(y)^q}{(\var ^2+|x-y|^2)^{\frac{\mu}{2}}}
			\,\d x\,\d y\\
			=&\,-\frac{\mu d_q}{2}\iint_{\R^N\times\R^N}
			\frac{(X(x)-X(y))\cdot(x-y)}{\var ^2+|x-y|^2}
			\frac{U(x)^qU(y)^q}{(\var ^2+|x-y|^2)^{\frac{\mu}{2}}}
			\,\d x\,\d y.
		\end{align*}
		By the mean value theorem, we have
		\[
		|X(x)-X(y)|\leq\|\nabla X\|_{L^\infty(\R^N)}|x-y|,
		\]
		and hence
		\[
		\Big|\frac{(X(x)-X(y))\cdot(x-y)}
		{\var ^2+|x-y|^2}\Big|
		\leq\|\nabla X\|_{L^\infty(\R^N)}.
		\]
		Note that the integrand in the last integral vanishes if both
		$x$ and $y$ lie outside the support of $X$, and is bounded
		in absolute value by
		\[
		C\frac{U(x)^qU(y)^q}{|x-y|^\mu}.
		\]
		By \eqref{eq:marginals} and the compact support of $X$,
		this bound is integrable over the region where at least
		one of $x$ and $y$ belongs to the support of $X$.
		Thus, by the dominated convergence theorem, letting
		$\var \to0^+$, we obtain
		\[
		\lim_{\var \to0^+}\int_{\R^N}
		U(x)^qX(x)\cdot\nabla A_\var (x)\,\d x
		=-\frac{\mu}{2}\int_{\R^{2N}}\Phi_X(x,y)\,\d\nu_q(x,y).
		\]
		Integrating $A_\var  X\cdot\nabla(U^q)/q$ by parts,
		we have
		\begin{align*}
			&\,\frac{1}{q}\int_{\R^N}
			A_\var (x)X(x)\cdot\nabla(U(x)^q)\,\d x\\
			=&\,-\frac{1}{q}\int_{\R^N}
			(\operatorname{div}X)(x)A_\var (x)U(x)^q\,\d x-\frac{1}{q}\int_{\R^N}
			U(x)^qX(x)\cdot\nabla A_\var (x)\,\d x.
		\end{align*}
		Since $0\leq A_\var \leq A$, $A_\var \to A$ pointwise
		as $\var \to0^+$ and $A$ is locally bounded, by the
		dominated convergence theorem and the above limit, we obtain
	\[
		\int_{\R^N}f(x)X(x)\cdot\nabla U(x)\,\d x
			=-\frac{1}{q}\int_{\R^N}
			(\operatorname{div}X)(x)m_q(x)\,\d x
			+\frac{\mu}{2q}\int_{\R^{2N}}
			\Phi_X(x,y)\,\d\nu_q(x,y).
	\]
		If $d_q=0$, then $A\equiv\beta_q$ and $\nu_q=0$.
		In this case, the above identity follows directly by
		integration by parts. Similarly, we have
		\[
		\int_{\R^N}g(x)X(x)\cdot\nabla V(x)\,\d x
			=-\frac{1}{p}\int_{\R^N}
			(\operatorname{div}X)(x)m_p(x)\,\d x
			+\frac{\mu}{2p}\int_{\R^{2N}}
			\Phi_X(x,y)\,\d\nu_p(x,y).
	\]
		Adding these two identities and recalling
		\eqref{eq:newton-variation}, we arrive at
		\eqref{eq:compact-virial}.
		
		\textbf{Step 2.} The dilation on $B_R$. 

		Taking $X(x)=x\eta_R(x)$ in \eqref{eq:compact-virial},
		we have
		\[
		(\operatorname{div}X)(x)
		=N\eta_R(x)+x\cdot\nabla\eta_R(x)
		=N\eta_R(x)-W_R(x).
		\]
		On the other hand, by the definition of $X$, we have
		\[
			X(x)-X(y)
			=x\eta_R(x)-y\eta_R(y)
			=\frac{\eta_R(x)+\eta_R(y)}{2}(x-y)
			+\frac{\eta_R(x)-\eta_R(y)}{2}(x+y).
		\]
		Taking the scalar product with $(x-y)/|x-y|^2$ and recalling
		the definition of $Q_R$ in \eqref{eq:cutoff-pairs}, we have
		\[
		\Phi_X(x,y)=\frac{\eta_R(x)+\eta_R(y)}{2}-Q_R(x,y),
		\quad \forall\,  x\neq y.
		\]
		Substituting the expressions for $\operatorname{div}X$
		and $\Phi_X$ into \eqref{eq:compact-virial}, we obtain
		the terms $\mathcal W_R$ and $\mathcal P_R$ defined in
		\eqref{eq:pressure-terms}. To estimate the remaining
		terms, set
		\[
		F_R:=\int_{\R^N}\eta_R(x)m_q(x)\,\d x,\quad
		G_R:=\int_{\R^N}\eta_R(x)m_p(x)\,\d x.
		\]
		By \eqref{eq:marginals} and the symmetry of $\nu_q$ and
		$\nu_p$, we have
		\begin{align*}
			\int_{\R^{2N}}\frac{\eta_R(x)+\eta_R(y)}{2}\,\d\Pi(x,y)
			=&\,\frac{F_R+G_R}{2},\\
			\int_{\R^{2N}}\frac{\eta_R(x)+\eta_R(y)}{2}\,\d\nu_q(x,y)
			=&\,F_R-\beta_q\int_{\R^N}\eta_R(x)U(x)^q\,\d x,\\
			\int_{\R^{2N}}\frac{\eta_R(x)+\eta_R(y)}{2}\,\d\nu_p(x,y)
			=&\,G_R-\beta_p\int_{\R^N}\eta_R(x)V(x)^p\,\d x.
		\end{align*}
		Substituting these identities into \eqref{eq:compact-virial}
		and recalling the definitions of $\mathcal W_R$ and
		$\mathcal P_R$ in \eqref{eq:pressure-terms}, we obtain
		\begin{align}
			\mathcal W_R-\mathcal P_R
			=&\,\Big(\frac{N-\frac{\mu}{2}}{q}-\frac{n}{2}\Big)F_R
			+\Big(\frac{N-\frac{\mu}{2}}{p}-\frac{n}{2}\Big)G_R
			\nonumber\\
			&\,+\frac{\mu\beta_q}{2q}
			\int_{\R^N}\eta_R(x)U(x)^q\,\d x
			\nonumber\\
			&\,+\frac{\mu\beta_p}{2p}
			\int_{\R^N}\eta_R(x)V(x)^p\,\d x.
			\label{eq:bulk}
		\end{align}
		
		\textbf{Step 3.} Comparison of $F_R$ and $G_R$. 

		The terms involving $F_R$ and $G_R$ in \eqref{eq:bulk} may have
		opposite signs. To compare $F_R$ and $G_R$,
		we estimate the error in replacing $\eta_R(x)$ by $\eta_R(y)$
		in the integral with respect to $\Pi$. By \eqref{eq:marginals},
		\[
		|F_R-G_R|\leq\int_{\R^{2N}}
		|\eta_R(x)-\eta_R(y)|\,\d\Pi(x,y).
		\]
		For any fixed $\var >0$, by the mean value theorem, we have
		\[
		|\eta_R(x)-\eta_R(y)|
		\leq C\frac{|x-y|}{R}\leq C\var 
		\quad\text{ if }\,|x-y|\leq\var  R.
		\]
		Note also that $\eta_R(x)-\eta_R(y)=0$ if both $x$ and $y$
		lie outside $B_{2R}$. Thus, splitting the above integral
		into two parts according to whether $|x-y|\leq\var  R$
		or $|x-y|>\var  R$, and applying \eqref{eq:pair-balls}
		and \eqref{eq:near-newton}, we obtain
		\begin{align*}
			|F_R-G_R|
			\leq&\,C\var \,\Pi\{(x,y)\in\R^{2N}:
			\min(|x|,|y|)\leq2R\}\\
			&\,+\Pi\{(x,y)\in\R^{2N}:
			\min(|x|,|y|)\leq2R,\ |x-y|>\var  R\}\\
			\leq&\,C\var  E(R)+C_\var  R^{-\delta}.
		\end{align*}
		Dividing both sides of the above inequality by $E(R)$
		and recalling that $E(R)\geq E(1)>0$, we obtain
		\[
		\limsup_{R\to+\infty}\frac{|F_R-G_R|}{E(R)}
		\leq C\var .
		\]
		Since $\var >0$ is arbitrary, we have
		\[
		F_R-G_R=o(E(R)).
		\]
		Moreover, noting that $\eta_R\equiv1$ in $B_R$ and
		$\eta_R\geq0$ in $\R^N$, we deduce from the definition
		of $E(R)$ in \eqref{eq:local-mass} that
		\[
		E(R)\leq\frac{F_R}{q}+\frac{G_R}{p}
		=\Big(\frac{1}{q}+\frac{1}{p}\Big)F_R+o(E(R)).
		\]
		Since $\beta_p,\beta_q\geq0$, it follows from \eqref{eq:bulk}
		and $F_R-G_R=o(E(R))$ that
		\[
		\mathcal W_R-\mathcal P_R
		\geq\Big[\Big(N-\frac{\mu}{2}\Big)
		\Big(\frac{1}{p}+\frac{1}{q}\Big)-n\Big]F_R+o(E(R)).
		\]
		Recall from \eqref{eq:strict} that
		\[
		\Big(N-\frac{\mu}{2}\Big)
		\Big(\frac{1}{p}+\frac{1}{q}\Big)-n>0.
		\]
		Moreover, by the above estimate for $E(R)$, we have
		\[
		F_R\geq\frac{E(R)}{2(\frac{1}{q}+\frac{1}{p})}
		\]
		for $R$ sufficiently large. Combining these estimates,
		we obtain
		\[
		\mathcal W_R-\mathcal P_R\geq cE(R)
		\]
		for some constant $c>0$ and all sufficiently large $R$.
		This completes the proof of \eqref{eq:strict-pressure}.
	\end{proof}

	\section{Gaussian kernel estimates}\label{sec:lift-convexity}

	To contradict \eqref{eq:strict-pressure}, we seek the upper estimate
	$\mathcal W_R\leq\mathcal P_R+o(E(R))$ along a subsequence of the
	radii in \eqref{eq:double-radius}. In Section \ref{sec:fields},
	we write the Newton and Hartree kernels in \eqref{eq:lift-system}
	as positive integrals of Gaussian kernels. This representation
	allows us to recover the constants in \eqref{eq:pressure-terms}
	from a sharp inequality on the line.

	For a Gaussian with variance $1/\kap $ in each coordinate, we have
	\[
	e^{-\frac{\kap |x-y|^2}{2}}=\prod_{i=1}^N e^{-\frac{\kap (x_i-y_i)^2}{2}},
	\quad \forall\,  x,y\in\R^N,\quad \kap >0,
	\]
	so we begin in one dimension and estimate the contributions
	from $x$ and $y$ together.

	\subsection{Logarithmic convexity}
	
	We write $s\in\R$ for position and $h\geq0$ for height.
	For any $a>0$ and $b\in\R$, define
	\[
	F(s,h):=e^{-a(h+\frac{(s-b)^2}{2})},\quad s\in\R,\quad h\geq0.
	\]
	Clearly, $F(s,0)$ is the usual Gaussian function. Let
	$\zeta=h+s^2/2$ be the new vertical coordinate. Then
	\[
	\ln F\Big(s,\zeta-\frac{s^2}{2}\Big)=-a\zeta+abs-\frac{ab^2}{2},
	\quad \zeta\geq\frac{s^2}{2}.
	\]
	Since the right-hand side is affine in $(s,\zeta)$, the function
	$F(s,\zeta-s^2/2)$ is log-convex in $(s,\zeta)$.
	
	Note that log-convexity is preserved under multiplication
	and positive powers. Moreover, by H\"older's inequality,
	any finite positive integral of log-convex functions
	is also log-convex.
	
	We now give the integral form of the above property.
	Let $(S,\nu)$ be a measure space with a positive measure.
	Assume that $F_\lam (s,h)>0$ is measurable with respect
	to $\lam $ and that
	\[
	\int_S F_\lam (s,h)\,\d\nu(\lam )\in(0,+\infty),
	\quad\forall\,  s\in\R,\quad h\geq0.
	\]
	Suppose further that, for each $\lam \in S$,
	$\ln F_\lam (s,\zeta-s^2/2)$ is convex in $(s,\zeta)$ on
	the region $\zeta\geq s^2/2$. For any $s_0,s_1\in\R$,
	$h_0,h_1\geq0$ and $\theta\in(0,1)$, define
	\[
		s_\theta=(1-\theta)s_0+\theta s_1,\quad 
		h_\theta=(1-\theta)h_0+\theta h_1
		+\frac{1}{2}\theta(1-\theta)(s_0-s_1)^2.
	\]
	By a direct calculation, we have
	\[
	h_\theta+\frac{s_\theta^2}{2}
	=(1-\theta)\Big(h_0+\frac{s_0^2}{2}\Big)
	+\theta\Big(h_1+\frac{s_1^2}{2}\Big).
	\]
	Thus, by the convexity of $\ln F_\lam (s,\zeta-s^2/2)$
	and H\"older's inequality, we obtain
	\begin{align}
		\int_S F_\lam (s_\theta,h_\theta)\,\d\nu(\lam )
		\leq&\,\int_S F_\lam (s_0,h_0)^{1-\theta}
		F_\lam (s_1,h_1)^\theta\,\d\nu(\lam )\nonumber\\
		\leq&\,\Big(\int_S F_\lam (s_0,h_0)\,\d\nu(\lam )\Big)^{1-\theta}
		\Big(\int_S F_\lam (s_1,h_1)\,\d\nu(\lam )\Big)^\theta.
		\label{eq:lift-holder}
	\end{align}

	\subsection{Convexity under averaging}
	
	By completing the square, we have, for any $t>0$,
	\[
	\int_\R\frac{e^{-\frac{y^2}{2t}}}{\sqrt{2\pi t}}
	e^{-\frac{a(s+y-b)^2}{2}}\,\d y
	=\frac{1}{\sqrt{1+at}}e^{-\frac{a(s-b)^2}{2(1+at)}}.
	\]
	Thus, the Gaussian average in $s$ changes the parameter
	$a$ to $a/(1+at)$. To obtain the same change of parameter
	in $e^{-ah}$, we consider an average in $h$ involving
	a random sum of exponential random variables.
	
	For any fixed $t>0$ and $h\geq0$, let $M$ be a Poisson
	random variable with mean $h/t$, and let $E_1,E_2,\ldots$
	be independent exponential random variables with mean $t$,
	which are also independent of $M$. Denote by
	$\mathbb P_{t,h}$ and $\mathbb E_{t,h}$ the corresponding
	probability and expectation, respectively. Set
	\[
	p_j(t,h):=\mathbb P_{t,h}(M=j)
	=e^{-\frac{h}{t}}\frac{(\frac{h}{t})^j}{j!},\quad j\in\N_0,
	\]
	and define
	\[
	Z:=\sum_{i=1}^{M}E_i,
	\]
	where $Z=0$ if $M=0$.
	Since $Z=0$ if and only if $M=0$ almost surely, we have
	$\mathbb P_{t,h}(Z=0)=e^{-h/t}$. For any bounded or
	nonnegative measurable function $H$ on $[0,+\infty)$, define
	\[
	(\mathcal B_tH)(h):=\mathbb E_{t,h}[H(Z)].
	\]
	Clearly, $(\mathcal B_tH)(0)=H(0)$. Moreover, for any $a>0$,
	\[
	\mathbb E_{t,h}[e^{-aE_i}]
	=\frac{1}{t}\int_0^{+\infty}e^{-ax}e^{-\frac{x}{t}}\,\d x
	=\frac{1}{1+at}.
	\]
	Thus, conditioning on $M$ and using the independence of
	$E_1,E_2,\ldots$, we obtain
	\be\label{eq:lift-transform}
		\mathcal B_t(e^{-a\,\cdot})(h)
		=\mathbb E_{t,h}[e^{-aZ}]
		=e^{-\frac{h}{t}}\sum_{j=0}^{+\infty}
		\frac{(\frac{h}{t})^j}{j!}(1+at)^{-j}
		=e^{-\frac{ah}{1+at}}.	
	\ee
	
	Let $Y$ be a Gaussian random variable with mean zero and
	variance $t$, independent of $M$ and $E_1,E_2,\ldots$.
	For any bounded measurable function $F$ on
	$\R\times[0,+\infty)$, define
	\be\label{eq:joint-average}
		(P_tF)(s,h)
		:=\mathbb E_{t,h}[F(s+Y,Z)]
		=\int_{\R}\frac{e^{-\frac{y^2}{2t}}}{\sqrt{2\pi t}}
		(\mathcal B_t[F(s+y,\cdot)])(h)\,\d y.	
	\ee
	For $t=0$, we set $P_0F=F$ and $\mathcal B_0H=H$.
	For $F(s,h)=e^{-a(h+(s-b)^2/2)}$ with $a>0$ and $b\in\R$,
	\eqref{eq:lift-transform} and the Gaussian integral above yield
	\[
	(P_tF)(s,h)=\frac{1}{\sqrt{1+at}}
	e^{-\frac{a}{1+at}
	(h+\frac{(s-b)^2}{2})}.
	\]
	Thus $\ln(P_tF)(s,\zeta-s^2/2)$ is again affine in $(s,\zeta)$.

	If $F$ is smooth with bounded derivatives, then $P_tF$
	satisfies the evolution equation
	\be\label{eq:lift-evolution}
	\pa _t(P_tF)(s,h)
	=\frac{1}{2}\pa _{ss}(P_tF)(s,h)
	+h\,\pa _{hh}(P_tF)(s,h).
	\ee
	To study log-convexity, we consider the smallest eigenvalue of
	the Hessian of $\ln(P_tF)(s,\zeta-s^2/2)$ with respect to $(s,\zeta)$.
	Since the last term in \eqref{eq:lift-evolution} vanishes at $h=0$,
	the same minimum argument works in the interior and on the boundary.

	The next lemma shows that log-convexity in $(s,\zeta)$ is stable
	under the average \eqref{eq:joint-average}. 

	\begin{lem}\label{lem:propagation}
		Let $F(s,h)$ be a positive, bounded and continuous function
		on $\R\times[0,+\infty)$ which is nonincreasing in $h$.
		Assume that
		\[
		(s,\zeta)\mapsto\ln F\Big(s,\zeta-\frac{s^2}{2}\Big)
		\]
		is convex on $\{(s,\zeta)\in\R^2:\zeta\geq s^2/2\}$.
		Then, for any $t>0$, $P_tF$ is also positive, bounded,
		continuous and nonincreasing in $h$. Moreover,
		\[
		(s,\zeta)\mapsto\ln(P_tF)\Big(s,\zeta-\frac{s^2}{2}\Big)
		\]
		is convex on $\{(s,\zeta)\in\R^2:\zeta\geq s^2/2\}$.
	\end{lem}
	
	\begin{proof}
		It follows directly from \eqref{eq:joint-average} that
		$P_tF$ is positive and bounded. We first show that $P_tF$
		is nonincreasing in $h$. For $h_2\geq0$ and $h_1\in[0,h_2]$,
		the random sum at height $h_2$ can be obtained from
		that at height $h_1$ by adding an independent Poisson
		number of exponential random variables, where the
		Poisson variable has mean $(h_2-h_1)/t$.
		Using the same Gaussian random variable $Y$ at both
		heights and recalling that $F$ is nonincreasing in $h$,
		we obtain
		\[
		(P_tF)(s,h_2)\leq(P_tF)(s,h_1),\quad\forall\,  s\in\R.
		\]
		
		For any fixed $t>0$, conditioning on $M=j$, we can
		write $P_tF$ as a series of continuous functions.
		Note that
		\[
		p_j(t,h)\leq\frac{(\frac{h}{t})^j}{j!},\quad \forall\, j\in\N_0.
		\]
		Since $F$ is bounded, the series converges uniformly
		on compact subsets of $\R\times[0,+\infty)$.
		Therefore, $P_tF$ is continuous on $\R\times[0,+\infty)$.
		
		It remains to establish log-convexity in $(s,\zeta)$.
		To this end, we first derive \eqref{eq:lift-evolution}
		for smooth approximations and then apply a minimum
		argument to the second directional derivatives of
		$\ln(P_tF)(s,\zeta-s^2/2)$.
		
		\textbf{Step 1.} Smoothing the initial function. 

		For any fixed $\var >0$, choose a nonnegative function
		$\varphi_\var \in C_c^\infty((-\var ,\var )\times(0,\var ))$
		such that
		\[
		\iint_{\R\times(0,+\infty)}\varphi_\var (y,z)\,\d y\,\d z=1.
		\]
		Define the smooth approximation of $F$ by
		\be\label{eq:lift-elementary}
		F_\var (s,h):=e^{-\var (h+\frac{s^2}{2})}
		\iint_{\R\times(0,+\infty)}
		F(s+y,h+z)\varphi_\var (y,z)\,\d y\,\d z.
		\ee
		In the variables $(s,\zeta)$, the translation $(s,h)\mapsto
		(s+y,h+z)$ in \eqref{eq:lift-elementary} corresponds to
		the affine map
		\[
		(s,\zeta)\mapsto\Big(s+y,\zeta+sy+\frac{y^2}{2}+z\Big),
		\]
		with $h+z\geq0$. Thus, by \eqref{eq:lift-holder}, the
		integral in \eqref{eq:lift-elementary} is log-convex in
		$(s,\zeta)$. Since multiplication by $e^{-\var  \zeta}$
		preserves this property, we conclude that
		$\ln F_\var (s,\zeta-s^2/2)$ is convex in $(s,\zeta)$.
		It is also easy to see from \eqref{eq:lift-elementary}
		that $F_\var $ is positive and nonincreasing in $h$.
		
		To justify differentiation at $h=0$, we rewrite the
		integral in \eqref{eq:lift-elementary} as
		\[
		\iint_{\R\times(0,+\infty)}
		F(s',h')\varphi_\var (s'-s,h'-h)\,\d s'\,\d h'.
		\]
		Since the support of $\varphi_\var $ is separated from
		$z=0$, the above integral is also well defined for $h$
		in a small neighborhood of $0$. Moreover, since $F$ is
		bounded, for any $i,j\in\N_0$, we have
		\[
		\Big|\pa _s^i\pa _h^j
			\iint_{\R\times(0,+\infty)}
			F(s',h')\varphi_\var (s'-s,h'-h)\,\d s'\,\d h'\Big|
			\leq\|F\|_{L^\infty}
			\|\pa _y^i\pa _z^j\varphi_\var \|_{L^1(\R^2)}.
		\]
		Noting that each derivative of $e^{-\var (h+s^2/2)}$
		is a polynomial in $s$ multiplied by the same exponential,
		we deduce from \eqref{eq:lift-elementary} that
		\be\label{eq:lift-elementary-derivatives}
		|\pa _s^i\pa _h^j F_\var (s,h)|
		\leq C_{i,j,\var }e^{-c(h+\frac{s^2}{2})},
		\ee
		for all $i,j\in\N_0$, $s\in\R$ and $h\geq0$, where $c=\frac{\var }{2}$.
		
		Throughout Steps 2--4, we fix $\var >0$ and write
		$F$ for $F_\var $.

		\textbf{Step 2.} The equation for the average. 

		For each $j\in\N_0$, let
		\[
		Z_j:=\sum_{k=1}^{M+j}E_k,
		\]
		so that $Z_0=Z$. We first show that, for any
		$i,j\in\N_0$ and $t>0$,
		\be\label{eq:lift-intertwining}
		\pa _s^i\pa _h^j(P_tF)(s,h)
		=\mathbb E_{t,h}[(\pa _s^i\pa _h^jF)(s+Y,Z_j)].
		\ee
		By \eqref{eq:lift-elementary-derivatives}, we can differentiate
		directly under the integral with respect to $s$. To deal with
		the derivatives with respect to $h$, we recall the formula
		in Section \ref{sec:edge}. For any bounded function $H$ with
		bounded continuous derivative and any $z\geq0$, integration
		by parts yields
		\[
		\int_0^{+\infty}\frac{H(z+r)-H(z)}{t}
		\frac{e^{-\frac{r}{t}}}{t}\,\d r
		=\int_0^{+\infty}H'(z+r)\frac{e^{-\frac{r}{t}}}{t}\,\d r.
		\]
		Taking the expectation with $z=Z$, we obtain
		\eqref{eq:lift-intertwining} for $j=1$. Repeating the same
		argument with $Z_{j-1}$ in place of $Z$, we establish
		\eqref{eq:lift-intertwining} for all $j\in\N$
		by induction. Here, the derivatives with respect to $h$
		at $h=0$ are understood as right derivatives.
		
		We next establish the semigroup property in order to
		differentiate $P_tF$ with respect to $t$. By
		\eqref{eq:lift-transform}, for any $t,t'>0$ and $a\geq0$,
		we have
		\[
			(\mathcal B_t\mathcal B_{t'}(e^{-a\,\cdot}))(h)
			=e^{-\frac{\frac{a}{1+at'}}{1+\frac{ta}{1+at'}}h}
			=e^{-\frac{ah}{1+a(t+t')}}
			=(\mathcal B_{t+t'}(e^{-a\,\cdot}))(h).
		\]
		By the uniqueness of the Laplace transform, we obtain
		$\mathcal B_t\mathcal B_{t'}=\mathcal B_{t+t'}$.
		On the other hand, the sum of two independent Gaussian
		random variables with mean zero and variances $t$ and $t'$
		is again Gaussian with mean zero and variance $t+t'$.
		Combining these two facts, we have
		\[
		P_{t'}P_t=P_{t+t'}.
		\]
		
		Under $\mathbb P_{t',h}$ with $t'>0$, the random variables $Y$ and $Z-h$ are independent
		and both have mean zero. Moreover, we have
		\[
		\mathbb E_{t',h}[Y^2]=t',\quad
		\mathbb E_{t',h}[Y^4]=3(t')^2.
		\]
		By \eqref{eq:lift-transform}, for any $a\geq0$, we obtain
		\[
		\mathbb E_{t',h}[e^{-a(Z-h)}]
		=e^{ah}e^{-\frac{ah}{1+at'}}
		=e^{\frac{ha^2t'}{1+at'}}.
		\]
		Differentiating the above identity with respect to $a$
		at $a=0$, we obtain
		\[
		\mathbb E_{t',h}[(Z-h)^2]=2ht',\quad
		\mathbb E_{t',h}[(Z-h)^4]=24h(t')^3+12h^2(t')^2.
		\]
		For bounded $h$ and $t'\in(0,1]$, by the above moment
		estimates and H\"older's inequality, we have
		\[
		\mathbb E_{t',h}[|Y|^3+|Z-h|^3]=O((t')^{\frac{3}{2}}).
		\]
		Let $\psi$ be a smooth function with bounded derivatives
		up to order three. By Taylor's formula and the independence
		of $Y$ and $Z-h$, we obtain
		\[
		(P_{t'}\psi)(s,h)-\psi(s,h)
		=t'\Big(\frac{1}{2}\psi_{ss}(s,h)+h\psi_{hh}(s,h)\Big)
		+O((t')^{\frac{3}{2}}).
		\]
		Note that this formula also holds at $h=0$, since $Z=0$
		almost surely in this case.
		
		Taking $\psi=P_tF$ and using the semigroup property,
		we obtain the right derivative of $P_tF$ with respect to
		$t$. Similarly, taking $\psi=P_{t-t'}F$ with $t'\in(0,t)$,
		we obtain the left derivative. Note that
		\eqref{eq:lift-intertwining} gives uniform bounds for
		the derivatives of $P_tF$ with respect to $s$ and $h$.
		
		For $t>0$, the continuity of these derivatives with respect
		to $t$ follows by conditioning on $M$ and rescaling the
		Gaussian and exponential random variables to have unit
		variance and unit mean, respectively. As $t\to0^+$,
		$Y$, $Z-h$ and each additional exponential random variable
		converge to zero in mean square, locally uniformly in $h$.
		Thus, the left and right derivatives coincide, which proves
		\eqref{eq:lift-evolution}.
		
		Integrating \eqref{eq:lift-evolution} with respect to $t$
		and using the derivative estimates in
		\eqref{eq:lift-intertwining}, we may further differentiate
		under the integral with respect to $s$ and $h$.
		
		\textbf{Step 3.} Testing convexity in one direction. 

		For any fixed $c_0>0$, define
		\[
		r(t,s,\zeta):=\ln\Big((P_tF)\Big(s,\zeta-\frac{s^2}{2}\Big)+c_0\Big),
		\quad t\geq0,\quad \zeta\geq\frac{s^2}{2}.
		\]
		Here we introduce $c_0$ to ensure that the argument of
		the logarithm is bounded away from zero. By Step 1 and
		\eqref{eq:lift-holder}, $r(0,s,\zeta)$ is convex in $(s,\zeta)$.
		
		Under the change of variables $\zeta=h+s^2/2$, the operators
		$\pa _s$ and $\pa _h$ in the original coordinates
		become $\pa _s+s\pa _\zeta$ and $\pa _\zeta$,
		respectively. Hence, \eqref{eq:lift-evolution} can be
		rewritten as
		\[
		\pa _t e^r=L(e^r),
		\]
		where
		\[
			L=\frac{1}{2}(\pa _s+s\pa _\zeta)^2
			+\Big(\zeta-\frac{s^2}{2}\Big)\pa _{\zeta\zeta}
			=\frac{1}{2}\pa _{ss}+s\pa _{s\zeta}
			+\zeta\pa _{\zeta\zeta}+\frac{1}{2}\pa _\zeta.
		\]
		Thus, we have
		\[
			r_t= Lr+\frac{1}{2}r_s^2+sr_sr_\zeta+\zeta r_\zeta^2
			=Lr+\nabla r^T{\mathsf A}\nabla r,
		\]
		where $\nabla=(\pa _s,\pa _\zeta)^T$ and
		\[
		{\mathsf A}=\begin{pmatrix}
			\frac{1}{2}&\frac{s}{2}\\
			\frac{s}{2}&\zeta
		\end{pmatrix}.
		\]
		Note that $\mathsf A_{11}=1/2$ and
		\[
		\det\mathsf A=\frac{1}{2}\Big(\zeta-\frac{s^2}{2}\Big)\geq0,
		\quad\text{for }\zeta\geq\frac{s^2}{2}.
		\]
		Thus $\mathsf A$ is positive semidefinite. By Step 2,
		all the derivatives involved in the following calculations
		extend continuously to the boundary $\zeta=s^2/2$.
		
		For any unit vector $\mathbf{e}=(e_1,e_2)^T\in\R^2$, set
		\[
		r_{\mathbf{e}}:=e_1r_s+e_2r_\zeta
		\]
		and
		\[
		H(t,s,\zeta,\mathbf{e}):=r_{\mathbf{e}\mathbf{e}}(t,s,\zeta)
		=e_1^2r_{ss}+2e_1e_2r_{s\zeta}+e_2^2r_{\zeta\zeta}.
		\]
		Differentiating $Lr$ twice in the direction $\mathbf{e}$, we have
		\[
			\pa _{\mathbf{e}}^2(Lr)
			=LH+2e_1\pa _{s\zeta}r_{\mathbf{e}}
			+2e_2\pa _{\zeta\zeta}r_{\mathbf{e}}
	=LH+2\pa _\zeta(e_1\pa _s+e_2\pa _\zeta)r_{\mathbf{e}}
			=LH+2H_\zeta.
		\]
		Note that $\pa _{\mathbf{e}}^2{\mathsf A}=0$ and
		\[
		\pa _{\mathbf{e}}{\mathsf A}
		=\frac{1}{2}\begin{pmatrix}0&e_1\\e_1&2e_2\end{pmatrix}.
		\]
		Differentiating the quadratic term twice in the direction
		$\mathbf{e}$, we have
		\[
			\pa _{\mathbf{e}}^2(\nabla r^T{\mathsf A}\nabla r)
			=2({\mathsf A}\nabla r)\cdot\nabla H
			+2(\nabla r_{\mathbf{e}})^T{\mathsf A}\nabla r_{\mathbf{e}}
		+4(\nabla r_{\mathbf{e}})^T
			(\pa _{\mathbf{e}}{\mathsf A})\nabla r.
		\]
		By the expression for $\pa _{\mathbf{e}}{\mathsf A}$, we obtain
		\[
			4(\nabla r_{\mathbf{e}})^T(\pa _{\mathbf{e}}{\mathsf A})\nabla r
			=2(\mathbf{e}\cdot\nabla r_{\mathbf{e}})r_\zeta+2r_{\mathbf{e} \zeta}r_{\mathbf{e}}
			=2Hr_\zeta+2r_{\mathbf{e} \zeta}r_{\mathbf{e}}.
		\]
		Combining the above identities with
		$\pa _{\mathbf{e}}^2(Lr)=LH+2H_\zeta$, we derive the following
		equation for $H$:
		\be\label{eq:lift-directional}
			H_t=LH+2H_\zeta+2({\mathsf A}\nabla r)\cdot\nabla H
			+2r_\zeta H
		+2r_{\mathbf{e}} r_{\mathbf{e} \zeta}
			+2(\nabla r_{\mathbf{e}})^T{\mathsf A}\nabla r_{\mathbf{e}}.		
		\ee
		
		\textbf{Step 4.} Ruling out a negative second derivative. 

		For any fixed $T>0$, we first show that
		\be\label{eq:lift-log-bounds}
		\lim_{\zeta\to+\infty}
		\sup_{\substack{t\in[0,T]\\ |s|\leq\sqrt{2\zeta}}}
		(|\nabla r(t,s,\zeta)|+|\nabla^2r(t,s,\zeta)|)=0.
		\ee
		For any $t\in(0,T]$, let $h=\zeta-s^2/2$. Noting that
		$Z_j\geq Z$ and that $Y$ and $Z_j$ are independent,
		we deduce from \eqref{eq:lift-intertwining},
		\eqref{eq:lift-elementary-derivatives} and
		\eqref{eq:lift-transform} that, for all $i,j\in\N_0$,
	\[
			|\pa _s^i\pa _h^j(P_tF)(s,h)|
			\leq C_{i,j,\var }\mathbb E_{t,h}[e^{-cZ}]
			\mathbb E_{t,h}[e^{-\frac{c(s+Y)^2}{2}}]
			=\frac{C_{i,j,\var }}{\sqrt{1+ct}}
			e^{-\frac{c(h+\frac{s^2}{2})}{1+ct}}
			\leq C_{i,j,\var }e^{-\frac{c\zeta}{1+cT}}.
	\]
		For $t=0$, the same estimate follows from
		\eqref{eq:lift-elementary-derivatives}. Under the change
		of variables $h=\zeta-s^2/2$, the operators $\pa _s$ and
		$\pa _\zeta$ become $\pa _s-s\pa _h$ and
		$\pa _h$, respectively. Thus, for derivatives up to
		order two, this change of variables introduces at most
		a factor $C(1+s^2)$. Noting that $s^2\leq2\zeta$, we see that
		these derivatives still decay exponentially as $\zeta\to+\infty$,
		uniformly for $t\in[0,T]$. This, together with the fact
		that $e^r\geq c_0>0$, yields \eqref{eq:lift-log-bounds}.
		
		Choose a constant
		\[
		C>4\sup_{\substack{t\in[0,T],\,s\in\R\\\zeta\geq \frac{s^2}{2}}}
		|\nabla r(t,s,\zeta)|.
		\]
		For any $b_0>0$, consider $H+b_0 e^{Ct}$ on the region
		$t\in[0,T]$, $\zeta\geq s^2/2$ and $|\mathbf{e}|=1$.
		By the convexity of $r$ at $t=0$, we have
		$H+b_0 e^{Ct}>0$ at $t=0$. Moreover, it follows from
		\eqref{eq:lift-log-bounds} that
		\[
		H+b_0 e^{Ct}\geq\frac{b_0}{2}
		\]
		for $\zeta$ sufficiently large, uniformly for $t\in[0,T]$
		and $|\mathbf{e}|=1$. Since $s^2\leq2\zeta$, if $H+b_0 e^{Ct}$
		vanishes, its first zero must be attained in a compact set.
		Denote such a point by $(t_0,s_0,\zeta_0,\mathbf{e})$ with
		$t_0\in(0,T]$. At this point, we have
		\[
		H=-b_0 e^{Ct_0},\quad H_t\leq-Cb_0 e^{Ct_0}.
		\]
		At this point, $\mathbf{e}$ minimizes the quadratic form associated
		with $\nabla^2r$ over all unit vectors in $\R^2$. Hence,
		$\mathbf{e}$ is an eigenvector of $\nabla^2r$ corresponding to
		its smallest eigenvalue $H$, and we have
		\[
		\nabla^2r\,\mathbf{e}=H\mathbf{e},\quad r_{\mathbf{e} \zeta}=He_2.
		\]
		
		For this fixed direction $\mathbf{e}$, the function $H$ attains
		its spatial minimum at $(s_0,\zeta_0)$. If $\zeta_0>s_0^2/2$,
		then
		\[
		\nabla H=0,\quad \nabla^2H\succeq0.
		\]
		Since ${\mathsf A}$ is positive semidefinite, we have
		$LH\geq0$ at this point.
		
		If $\zeta_0=s_0^2/2$, then restricting $H$ to the boundary
		$\zeta=s^2/2$, we obtain
		\[
		H_s+s_0H_\zeta=0,\quad
		(\pa _s+s\pa _\zeta)^2H\geq0
		\]
		at $(t_0,s_0,\zeta_0,\mathbf{e})$. Moreover, by the definition of $L$
		and the fact that $\zeta_0-s_0^2/2=0$, we have
		\[
		LH=\frac{1}{2}(\pa _s+s\pa _\zeta)^2H\geq0.
		\]
		
		On the boundary $\zeta_0=s_0^2/2$, we have
		\[
		{\mathsf A}(s_0,\zeta_0)=\frac{1}{2}(1,s_0)^T(1,s_0).
		\]
		Since $H_s+s_0H_\zeta=0$ at this point, we obtain
		\[
		({\mathsf A}\nabla r)\cdot\nabla H=0.
		\]
		Moreover, since $H$ attains its minimum at $(s_0,\zeta_0)$
		and $(s_0,\zeta_0+h)$ lies in the region $\zeta\geq s^2/2$
		for any $h>0$, we have $H_\zeta\geq0$.
		
		In either case, by \eqref{eq:lift-directional}, the
		positive semidefiniteness of ${\mathsf A}$ and the fact
		that $r_{\mathbf{e} \zeta}=He_2$, we obtain
		\[
			-Cb_0 e^{Ct_0}\geq H_t
			\geq 2H(r_\zeta+e_2r_{\mathbf{e}})
			\geq-4|\nabla r(t_0,s_0,\zeta_0)|b_0 e^{Ct_0},
		\]
		which contradicts the choice of $C$.
		
		Therefore, $H+b_0 e^{Ct}>0$ for any $b_0>0$.
		Letting $b_0\to0^+$, we obtain $H\geq0$ for all
		$t\in[0,T]$, $\zeta\geq s^2/2$ and $|\mathbf{e}|=1$.
		Since $T>0$ is arbitrary, $r(t,s,\zeta)$ is convex in
		$(s,\zeta)$ in the interior of the region $\zeta\geq s^2/2$.
		By continuity, the convexity also holds up to the boundary.
		
		Letting $c_0\to0^+$, we deduce that
		$\ln(P_tF_\var )(s,\zeta-s^2/2)$ is convex in $(s,\zeta)$.
		Returning to the original notation for $F$, we recall from \eqref{eq:lift-elementary} that
		\[
		F_\var (s,h)\to F(s,h),\quad
		F_\var(s,h)\in(0,\sup F],
		\quad s\in\R,\ h\geq0.
		\]
		By the dominated convergence theorem, $P_tF_\var $
		converges pointwise to $P_tF$ as $\var \to0^+$.
		Passing to the limit in the convexity inequality for
		$\ln(P_tF_\var )(s,\zeta-s^2/2)$, we conclude that
		$\ln(P_tF)(s,\zeta-s^2/2)$ is convex in $(s,\zeta)$ on
		$\{\zeta\geq s^2/2\}$ for any $t>0$.
		This completes the proof of Lemma \ref{lem:propagation}.
	\end{proof}

	\subsection{Sharp two-point inequality}\label{sec:edge}
	
	Let $F$ and $G$ satisfy the assumptions of
	Lemma \ref{lem:propagation}. For any $x,y\in\R$, set
	$F_x(h):=F(x,h)$ and $G_y(h):=G(y,h)$.
	Here the subscripts specify fixed spatial points.
	For any fixed $\kap >0$, we shall compare the values of $F$ and $G$ at
	$x$ and $y$ by differentiating $\mathcal B_t$ with respect
	to $h$ at $t=1/\kap $.
	
	For any $t>0$, let $Z_1=\sum_{i=1}^{M+1}E_i$ and set
	$p_{-1}(t,h)=0$. By the definition of $p_j(t,h)$, we have
	\[
	\pa _h p_j(t,h)
	=\frac{p_{j-1}(t,h)-p_j(t,h)}{t},
	\quad j\in\N_0.
	\]
	For any fixed $T>0$ and $h\in[0,T]$, we have
	\[
	p_j(t,h)\leq\frac{(\frac{T}{t})^j}{j!},\quad j\in\N_0.
	\]
	For any bounded measurable $H$ on $[0,+\infty)$, this estimate
	allows us to differentiate the series for $\mathcal B_tH$ term
	by term. Changing the summation index, we obtain
	\[
		\pa _h(\mathcal B_tH)(h)
		=\frac{1}{t}\sum_{j=0}^{+\infty}p_j(t,h)
		\mathbb E_{t,h}\Big[
		H\Big(\sum_{i=1}^{j+1}E_i\Big)
		-H\Big(\sum_{i=1}^{j}E_i\Big)\Big]
		=\frac{1}{t}\mathbb E_{t,h}[H(Z_1)-H(Z)].
	\]
	Note that this derivative is continuous up to $h=0$,
	where it is understood as the right derivative.
	
	Since $Z_1\geq Z$ and $G_y$ is positive and nonincreasing,
	taking $t=1/\kap $ in the above identity yields
	\be\label{eq:height-derivative}
		0\leq-\pa _h(\mathcal B_{\frac{1}{\kap }}G_y)(h)
		= \kap \mathbb E_{\frac{1}{\kap },h}[G_y(Z)-G_y(Z_1)]
		\leq \kap  G(y,0),\quad\forall\,  h\geq0.	
	\ee
	
	We now define
	\be\label{eq:height-pair}
	J_\kap (F_x,G_y):=\int_0^{+\infty}F(x,h)
	[-\pa _h(\mathcal B_{\frac{1}{\kap }}G_y)(h)]\,\d h.
	\ee
	Since $F_x$ is nonincreasing in $h$ and
	$(\mathcal B_{1/\kap }G_y)(0)=G_y(0)$, we deduce from
	\eqref{eq:height-derivative} that
	\be\label{eq:J-bound}
		0\leq J_\kap (F_x,G_y)
		\leq F(x,0)\int_0^{+\infty}
		[-\pa _h(\mathcal B_{\frac{1}{\kap }}G_y)(h)]\,\d h
		\leq F(x,0)G(y,0).	
	\ee
	Similarly, we have $0\leq J_\kap (G_y,F_x)\leq F(x,0)G(y,0)$.
	
	\begin{samepage}
	To compare $\mathcal W_R$ and $\mathcal P_R$, we need a sharp estimate for
	the sum $J_\kap (F_x,G_y)+J_\kap (G_y,F_x)$.

	\begin{lem}\label{lem:edge}
		Let $F$ and $G$ satisfy the assumptions of
		Lemma \ref{lem:propagation}. For any fixed $\kap >0$, define
		$k_\kap (x,y):=e^{-\kap (x-y)^2/2}$. Then, for any nonnegative
		function $\phi\in C_c^2(\R)$, we have 
		\begin{align}
			&\,\iint_{\R^2}k_\kap (x,y)\phi(x)
			[J_\kap (F_x,G_y)+J_\kap (G_y,F_x)]\,\d x\,\d y
			\nonumber\\
			\leq&\,\iint_{\R^2}k_\kap (x,y)F(x,0)G(y,0)
			\Big(\kap (x-y)^2\phi(x)+2|x-y||\phi'(x)|
			+\frac{|\phi''(x)|}{\kap }\Big)\,\d x\,\d y.
			\label{eq:edge}
		\end{align}
	\end{lem}
	\end{samepage}
	\begin{proof}
		Fix $\kap >0$ and a nonnegative function $\phi\in C_c^2(\R)$.
		Throughout this proof, $h_1$ and $h_2$ denote the independent
		height variables corresponding to $x$ and $y$, respectively.
		In Steps 1--4, we work with the smooth approximations of
		$F$ and $G$ given by \eqref{eq:lift-elementary}, still denoted
		by $F$ and $G$ for simplicity. We denote by $F_x'$ and $G_y'$
		the derivatives of $F_x$ and $G_y$ with respect to their
		height variables.
		
		For $t=1/\kap $ and any initial height $h_1\geq0$, conditioned
		on $M=j$, the random variable $Z_1$ is the sum of $j+1$
		independent exponential random variables with mean $1/\kap $.
		Thus its conditional density is given by
		\[
		\kap  e^{-\kap  h_2}\frac{(\kap  h_2)^j}{j!},\quad h_2>0.
		\]
		Taking the average over $M$, we obtain the density of $Z_1$:
		\be\label{eq:height-kernel}
			T_\kap (h_1,h_2)
			= \kap \sum_{j=0}^{+\infty}p_j\Big(\frac{1}{\kap },h_1\Big)p_j\Big(\frac{1}{\kap },h_2\Big)
			= \kap  e^{-\kap (h_1+h_2)}
			\sum_{j=0}^{+\infty}\frac{(\kap ^2h_1h_2)^j}{(j!)^2}.	
		\ee
		Clearly, $T_\kap (h_1,h_2)=T_\kap (h_2,h_1)$.
		By \eqref{eq:height-kernel}, we have $T_\kap (h_1,h_2)\in[0,\kap ]$.
		Integrating by parts with respect to the additional
		exponential variable as in Step 2 of the proof of
		Lemma \ref{lem:propagation}, we obtain
		\[
		-\pa _{h_1}(\mathcal B_{\frac{1}{\kap }}G_y)(h_1)
		=\int_0^{+\infty}T_\kap (h_1,h_2)(-G_y'(h_2))\,\d h_2.
		\]
		Thus, by the definition of $J_\kap $ in \eqref{eq:height-pair}
		and the symmetry of $T_\kap (h_1,h_2)$, we have
		\begin{align}
			&\,J_\kap (F_x,G_y)+J_\kap (G_y,F_x)\nonumber\\
			=&\,\int_0^{+\infty}\int_0^{+\infty}T_\kap (h_1,h_2)
			[F_x(h_1)(-G_y'(h_2))+(-F_x'(h_1))G_y(h_2)]
			\,\d h_1\,\d h_2.
			\label{eq:edge-symmetric}
		\end{align}
		For simplicity, in what follows, we write
		\[
		d:=x-y,\quad a:=-\pa _{h_1},\quad b:=-\pa _{h_2},\quad
		(FG)(x,y,h_1,h_2):=F(x,h_1)G(y,h_2).
		\]
		
		\textbf{Step 1.} A sum of squares from convexity. 

		By the convexity of $\ln F(x,\zeta-x^2/2)$, we know that
		$F(x,\zeta-x^2/2)$ is also convex in $(x,\zeta)$.
		For any fixed $x\in\R$ and $h_1>0$, consider the affine map
		\[
		(\lam ,\rho)\mapsto
		\Big(x,h_1+\frac{x^2}{2}\Big)+\lam (1,x)+\rho(0,-1).
		\]
		Under this map, the function $F(x,\zeta-x^2/2)$ becomes
		\[
		F\Big(x+\lam ,h_1-\rho-\frac{\lam ^2}{2}\Big).
		\]
		By convexity, its Hessian matrix with respect to
		$(\lam ,\rho)$ at $(0,0)$ is positive semidefinite.
		By continuity, this also holds for $h_1=0$.
		Arguing similarly for $G$ and recalling that
		$a=-\pa _{h_1}$ and $b=-\pa _{h_2}$, we obtain
		\[
		\mathsf M_F=
		\begin{pmatrix}
			\pa _x^2F+aF & a\pa _xF\\
			a\pa _xF & a^2F
		\end{pmatrix}\succeq0,\quad
		\mathsf M_G=
		\begin{pmatrix}
			\pa _y^2G+bG & b\pa _yG\\
			b\pa _yG & b^2G
		\end{pmatrix}\succeq0.
		\]
		To motivate the choice of the matrix below, we first
		consider the Gaussian function
		\[
		F(x,h_1)=e^{-\lam _0(h_1+\frac{(x-c_1)^2}{2})},\quad\lam _0>0.
		\]
		By a direct calculation, we have
		\[
		\mathsf M_F=\lam _0^2F
		\begin{pmatrix}
			c_1-x\\1
		\end{pmatrix}
		(c_1-x,1).
		\]
		Similarly, for a Gaussian function $G$ centered at $c_2$,
		the corresponding vector is $(c_2-y,1)^T$. Recalling
		that $d=x-y$, we have
		\[
		(c_1-x,1)
		\begin{pmatrix}
			0&1\\-1&d
		\end{pmatrix}
		\begin{pmatrix}
			c_2-y\\1
		\end{pmatrix}
		=c_1-c_2.
		\]
		Thus, the above choice of matrix naturally gives the
		difference between the centers of the two Gaussian functions.
		For general $F$ and $G$, set
		\[
		\mathsf D=\begin{pmatrix}
			0&1\\
			-1&d
		\end{pmatrix}.
		\]
		Since both $\mathsf M_F$ and $\mathsf M_G$ are positive
		semidefinite, we have
		\[
		\operatorname{tr}(\mathsf M_F\mathsf D\mathsf M_G\mathsf D^T)
		=\|\mathsf M_F^{\frac{1}{2}}\mathsf D\mathsf M_G^{\frac{1}{2}}\|_{\mathrm F}^2
		\geq0,
		\]
		where $\|\cdot\|_{\mathrm F}$ denotes the Frobenius norm.
		Expanding the trace, we obtain
		\begin{align*}
			0\leq&\,(\pa _x^2F+aF)b^2G
			+a^2F(\pa _y^2G+bG)-2(a\pa _xF)(b\pa _yG)\\
			&\,+2d[(a\pa _xF)b^2G-a^2F(b\pa _yG)]+d^2(a^2F)(b^2G).
		\end{align*}
		Let $\mathcal Z:=b\pa _x-a\pa _y$. Then the above
		inequality can be rewritten as
		\be\label{eq:tensorsquare}
		0\leq[\mathcal Z^2+2d\,ab\,\mathcal Z
		+d^2a^2b^2+ab(a+b)](FG).
		\ee
		Here all differential operators act only on $FG$,
		and not on the coefficient $d$. Note that the last term
		$ab(a+b)(FG)$ comes from $(aF)b^2G+a^2F(bG)$.
		
		\textbf{Step 2.} Moving the spatial derivatives onto the weights. 

		For any fixed $h_1,h_2\geq0$, multiplying \eqref{eq:tensorsquare}
		by $k_\kap (x,y)\phi(x)=e^{-\kap (x-y)^2/2}\phi(x)$ and integrating
		with respect to $x$ and $y$ over $\R^2$, we may integrate
		by parts without boundary terms by virtue of
		\eqref{eq:lift-elementary-derivatives} and the compact
		support of $\phi$. For simplicity, write
		$(k_\kap \phi)(x,y):=k_\kap (x,y)\phi(x)$.
		To deal with the term involving $\mathcal Z^2$, we compute
		\begin{align*}
			\pa _{xx}(k_\kap \phi)(x,y)
			=&\,k_\kap (x,y)[(\kap ^2d^2-\kap )\phi(x)
			-2\kap  d\phi'(x)+\phi''(x)],\\
			\pa _{xy}(k_\kap \phi)(x,y)
			=&\,k_\kap (x,y)[-(\kap ^2d^2-\kap )\phi(x)+\kap  d\phi'(x)],\\
			\pa _{yy}(k_\kap \phi)(x,y)
			=&\,k_\kap (x,y)(\kap ^2d^2-\kap )\phi(x).
		\end{align*}
		To deal with the term involving $2d\,ab\,\mathcal Z$,
		we compute
		\begin{align*}
			\pa _x(k_\kap \phi d)(x,y)
			=&\,k_\kap (x,y)[(1-\kap  d^2)\phi(x)+d\phi'(x)],\\
			\pa _y(k_\kap \phi d)(x,y)
			=&\,-k_\kap (x,y)(1-\kap  d^2)\phi(x).
		\end{align*}
		Integrating by parts twice in the term involving
		$\mathcal Z^2$ and once in the term involving
		$2d\,ab\,\mathcal Z$, and setting
		\[
		D_\kap :=ab+\kap (a+b),
		\]
		we find that the coefficient of $\phi(x)$, after factoring
		out $k_\kap (x,y)$, can be written as
		\begin{align*}
			&\,(\kap ^2d^2-\kap )(a+b)^2+2(\kap  d^2-1)ab(a+b)
			+d^2a^2b^2+ab(a+b)\\
			=&\,d^2[ab+\kap (a+b)]^2
			-(a+b)[ab+\kap (a+b)]\\
			=&\,d^2D_\kap ^2-(a+b)D_\kap .
		\end{align*}
		Similarly, the coefficient of $\phi'(x)$ can be written as
		\[
		-2\kap  d\,b(a+b)-2d\,ab^2=-2dbD_\kap ,
		\]
		while the coefficient of $\phi''(x)$ is $b^2$.
		Combining the above calculations, we deduce from
		\eqref{eq:tensorsquare} that
		\begin{align}
			0\leq&\,\iint_{\R^2}k_\kap (x,y)
			\Big\{\phi(x)[d^2D_\kap ^2-(a+b)D_\kap ]\nonumber\\
			&\,-2d\phi'(x)bD_\kap +\phi''(x)b^2\Big\}
			[F(x,h_1)G(y,h_2)]\,\d x\,\d y.
			\label{eq:edge-parts}
		\end{align}
		
		\textbf{Step 3.} Inverting the height operator. 

		Let $H$ be a smooth function on $[0,+\infty)^2$ such
		that $H$ and all its derivatives decay exponentially in
		$h_1+h_2$. Define
		\[
		(I_\kap  H)(h_1,h_2):=\frac{1}{\kap }\int_0^{+\infty}
		\int_0^{+\infty}T_\kap (z,r)H(h_1+z,h_2+r)\,\d z\,\d r,
		\quad h_1,h_2\geq0.
		\]
		We claim that
		\be\label{eq:edge-inversion}
		I_\kap (D_\kap  H)=H,\quad D_\kap =(a+\kap )(b+\kap )-\kap ^2.
		\ee
		To this end, let $\psi$ be a smooth function such that
		both $\psi$ and $\psi'$ decay exponentially.
		By integration by parts and the formula for
		$\pa _z p_j(1/\kap ,z)$ given in Section \ref{sec:edge},
		we have
		\[
		\int_0^{+\infty}p_j\Big(\frac{1}{\kap },z\Big)(-\pa _z+\kap )
			\psi(z)\,\d z
			=\mathbf 1_{\{j=0\}}\psi(0)
			+\kap \int_0^{+\infty}p_{j-1}\Big(\frac{1}{\kap },z\Big)\psi(z)\,\d z.
		\]
		Recall that $p_{-1}=0$. Applying the above identity first
		with respect to $z$ and then with respect to $r$ to each
		term in \eqref{eq:height-kernel}, we find that the term
		corresponding to $j=0$ gives $H(h_1,h_2)$, while for $j\in\N$
		both indices are reduced by one. Hence
		\begin{align*}
			&\,I_\kap ((a+\kap )(b+\kap )H)(h_1,h_2)\\
			=&\,H(h_1,h_2)+\kap ^2\sum_{j=1}^{+\infty}
			\int_0^{+\infty}\int_0^{+\infty}
			p_{j-1}\Big(\frac{1}{\kap },z\Big)p_{j-1}\Big(\frac{1}{\kap },r\Big)
			H(h_1+z,h_2+r)\,\d z\,\d r\\
			=&\,H(h_1,h_2)+\kap ^2(I_\kap  H)(h_1,h_2).
		\end{align*}
		Since $T_\kap /\kap \leq1$ and $H$ and its derivatives decay
		exponentially, all the integrals above are absolutely
		convergent. Recalling that $D_\kap =(a+\kap )(b+\kap )-\kap ^2$,
		we obtain \eqref{eq:edge-inversion}.
		
		\textbf{Step 4.} Evaluating at height zero. 

		Since $T_\kap $ is nonnegative, applying $I_\kap $ twice to
		\eqref{eq:edge-parts} preserves the inequality.
		For any $c>0$, we have
		\[
		\int_0^{+\infty}\int_0^{+\infty}
		e^{-c(h_1+z+h_2+r)}\,\d z\,\d r
		=c^{-2}e^{-c(h_1+h_2)}.
		\]
		This, together with $T_\kap /\kap \leq1$, shows that $I_\kap $
		preserves the exponential decay in $h_1+h_2$.
		For smooth functions whose derivatives also decay
		exponentially, $I_\kap $ commutes with both $a$ and $b$.
		Moreover, by \eqref{eq:lift-elementary-derivatives},
		all the integrands are bounded in absolute value by
		a polynomial times an integrable Gaussian in $(x,y)$,
		so that Fubini's theorem applies.
		
		For fixed $x,y\in\R$, write
		$(F_xG_y)(h_1,h_2):=F(x,h_1)G(y,h_2)$.
		It follows from \eqref{eq:edge-inversion} that
		\[
		I_\kap ^2D_\kap ^2(F_xG_y)=F_xG_y,\quad
		I_\kap ^2D_\kap (F_xG_y)=I_\kap (F_xG_y).
		\]
		Applying $I_\kap $ twice to \eqref{eq:edge-parts}, evaluating
		at $(h_1,h_2)=(0,0)$ and multiplying by $\kap $, we obtain
		\begin{align*}
			0\leq&\,\iint_{\R^2}k_\kap (x,y)\phi(x)
			[\kap  d^2F(x,0)G(y,0)
			-\kap  I_\kap ((a+b)(F_xG_y))(0,0)]\,\d x\,\d y\\
			&\,-2\iint_{\R^2}k_\kap (x,y)d\phi'(x)
			\kap  I_\kap (b(F_xG_y))(0,0)\,\d x\,\d y\\
			&\,+\iint_{\R^2}k_\kap (x,y)\phi''(x)
			\kap  I_\kap ^2(b^2(F_xG_y))(0,0)\,\d x\,\d y.
		\end{align*}
		By the definition of $I_\kap $ and \eqref{eq:edge-symmetric},
		we have
		\[
		\kap  I_\kap ((a+b)(F_xG_y))(0,0)
		=J_\kap (F_x,G_y)+J_\kap (G_y,F_x).
		\]
		
		We next estimate the terms involving $\phi'(x)$ and $\phi''(x)$.
		Since $F$ and $G$ are nonincreasing and convex with respect
		to their height variables, we have
		$aF,a^2F,bG,b^2G\geq0$. Thus
		\[
		D_\kap (FG)=(aF)(bG)+\kap (aF)G+\kap  F(bG)
		\geq \kap  b(FG)\geq0.
		\]
		Similarly,
		\begin{align*}
			D_\kap ^2(FG)
			=&\,(a^2F)(b^2G)
			+2\kap [(a^2F)(bG)+(aF)(b^2G)]\\
			&\,+\kap ^2[(a^2F)G+2(aF)(bG)+F(b^2G)]\\
			\geq&\,\kap ^2b^2(FG)\geq0.
		\end{align*}
		Applying $I_\kap $ and $I_\kap ^2$ to the above two inequalities,
		respectively, and using \eqref{eq:edge-inversion}, we obtain
		\begin{align*}
			0\leq \kap  I_\kap (b(F_xG_y))(0,0)
			&\leq F(x,0)G(y,0),\\
			0\leq \kap ^2I_\kap ^2(b^2(F_xG_y))(0,0)
			&\leq F(x,0)G(y,0).
		\end{align*}
		Consequently, the absolute values of the integrands
		in the two error terms are bounded by
		\[
		2k_\kap (x,y)F(x,0)G(y,0)|d|\,|\phi'(x)|
		\]
		and
		\[
		k_\kap (x,y)F(x,0)G(y,0)\frac{|\phi''(x)|}{\kap },
		\]
		resp. This proves \eqref{eq:edge} for the smooth
		approximations.
		
		\textbf{Step 5.} Removing the smoothing. 

		Fix $\kap >0$, $y\in\R$ and $h\geq0$. By
		\eqref{eq:height-derivative} and the bounded convergence
		theorem, as $\var \downarrow0$, we have
		\begin{align*}
			-\pa _h(\mathcal B_{\frac{1}{\kap }}[G_\var (y,\cdot)])(h)
			=&\,\kap \mathbb E_{\frac{1}{\kap },h}
			[G_\var (y,Z)-G_\var (y,Z_1)]\\
			\to&\,\kap \mathbb E_{\frac{1}{\kap },h}[G_y(Z)-G_y(Z_1)]\\
			=&\,-\pa _h(\mathcal B_{\frac{1}{\kap }}G_y)(h).
		\end{align*}
		The same conclusion holds for $F_\var $.
		Since the integrands defining $J_\kap (F_x,G_y)$ and
		$J_\kap (G_y,F_x)$ in \eqref{eq:height-pair} are nonnegative,
		we may apply Fatou's lemma to the left-hand side of
		\eqref{eq:edge}. On the other hand, by the compact support
		of $\phi$, $\phi'$ and $\phi''$ and the uniform boundedness of
		$F_\var $ and $G_\var $, the integrand on the
		right-hand side of \eqref{eq:edge} is bounded by
		\[
		C_\kap \mathbf 1_{\operatorname{supp}\phi}(x)
		(1+|x-y|^2)e^{-\frac{\kap |x-y|^2}{2}},
		\]
		which is integrable on $\R^2$. Applying the dominated
		convergence theorem, we obtain \eqref{eq:edge} for
		$F$ and $G$.

		\textbf{Step 6.} Sharpness of the constant in \eqref{eq:edge}. 

		Take $\kap =1$, $F(x,h_1)=e^{-h_1-x^2/2}$ and
		$G(y,h_2)=e^{-h_2-y^2/2}$. By \eqref{eq:lift-transform}, we have
		$(\mathcal B_1G_y)(h)=G(y,0)e^{-h/2}$, which gives
		\[
			J_1(F_x,G_y)
			=\frac{F(x,0)G(y,0)}{2}
			\int_0^{+\infty}e^{-\frac{3h}{2}}\,\d h
			=\frac{F(x,0)G(y,0)}{3}
			=J_1(G_y,F_x).
		\]
		Noting that
		\[
		k_1(x,y)F(x,0)G(y,0)
		=e^{-\frac{(x+y)^2}{4}}e^{-\frac{3(x-y)^2}{4}},
		\]
		and making the change of variables $s=x+y$ and $r=x-y$,
		we obtain
		\[
			\frac{\iint_{\R^2}(x-y)^2k_1(x,y)F(x,0)G(y,0)
				\,\d x\,\d y}
			{\iint_{\R^2}k_1(x,y)F(x,0)G(y,0)\,\d x\,\d y}
			=\frac{\int_\R r^2e^{-\frac{3r^2}{4}}\,\d r}
			{\int_\R e^{-\frac{3r^2}{4}}\,\d r}
			=\frac{2}{3}.
		\]
		Now choose a nonnegative function $\phi\in C_c^2(\R)$ with
		$\phi(0)=1$ and apply \eqref{eq:edge} to $\phi_R(x)=\phi(x/R)$.
		As $R\to+\infty$, we have $\phi_R\to1$ pointwise, while
		$\phi_R'$ and $\phi_R''$ converge uniformly to zero.
		By dominated convergence, both sides of \eqref{eq:edge} tend
		to the same positive limit. Thus the constant $1$ in front
		of $\kap (x-y)^2\phi(x)$ cannot be reduced.
	\end{proof}

	\section{Extension of the integral system}\label{sec:fields}
	
	In this section, in order to apply Lemma \ref{lem:edge},
	we extend the functions in \eqref{eq:lift-system} by
	introducing a height variable $h\geq0$. In this way,
	we shall express $U(x)f(x)$ and $V(x)g(x)$ in terms of
	integrals involving their height derivatives and then
	derive an upper estimate for $\mathcal W_R$.
	
	For an extended function $F(x,h)$, we write
	$F(x)=F(x,0)$. We still denote the extensions of $U,V,A$
	and $B$ by the same letters, even if some of these
	functions coincide.

	\subsection{Gaussian representation of the kernels}
	
	Recall that both kernels $\G$ and $\mathcal K$ are of the
	form
	\[
	L(x)=c_L|x|^{-\ga },\quad \forall\, x\neq0,
	\]
	where
	\[
		\ga =n,\quad c_L=\frac{1}{n|\mathbb S^{N-1}|},
		\quad \text{ if }\, L=\G;\quad 
		\ga =\mu,\quad c_L=1,
		\quad\text{ if }\, L=\mathcal K.
	\]
	For each of these kernels, we introduce the positive measure
	\[
	\d\lam _L(\kap )=
	\frac{c_L}{2^{\frac{\ga }{2}}\Ga (\frac{\ga }{2})}
	\kap ^{\frac{\ga }{2}-1}\,\d \kap ,\quad \kap >0.
	\]
	For any $x,y\in\R^N$ with $x\neq y$, using the change
	of variables $r=\kap |x-y|^2/2$, we obtain
	\[
		\int_0^{+\infty}e^{-\frac{\kap |x-y|^2}{2}}\,\d\lam _L(\kap )
		=\frac{c_L}{|x-y|^\ga \Ga (\frac{\ga }{2})}
		\int_0^{+\infty}e^{-r}r^{\frac{\ga }{2}-1}\,\d r
		= c_L|x-y|^{-\ga }
		=L(x-y).
	\]
	Thus, for fixed $x\neq y$,
	\[
	\frac{e^{-\frac{\kap |x-y|^2}{2}}}{L(x-y)}\,\d\lam _L(\kap )
	\]
	defines a probability measure on $(0,+\infty)$. For any
	nonnegative measurable function $\Phi$ on $(0,+\infty)$,
	we denote the expectation with respect to this measure by
	\be\label{eq:gaussian-law}
	\mathbb E_{\kap \mid x,y}^{L}[\Phi(\kap )]
	:=\frac{1}{L(x-y)}\int_0^{+\infty}
	e^{-\frac{\kap |x-y|^2}{2}}\Phi(\kap )\,\d\lam _L(\kap ).
	\ee
	Under the probability measure defined in \eqref{eq:gaussian-law},
	the random variable $r=\kap |x-y|^2/2$ has density
	\[
	\frac{e^{-r}r^{\frac{\ga }{2}-1}}{\Ga (\frac{\ga }{2})},
	\quad r>0,
	\]
	which is independent of $x$ and $y$. Hence, for any $b\geq0$,
	\be\label{eq:gamma-moments}
		\mathbb E_{\kap \mid x,y}^{L}[(\kap |x-y|^2)^b]
		=\frac{1}{\Ga (\frac{\ga }{2})}
		\int_0^{+\infty}(2r)^b e^{-r}r^{\frac{\ga }{2}-1}\,\d r
	=\frac{2^b\Ga (\frac{\ga }{2}+b)}{\Ga (\frac{\ga }{2})}.		
	\ee
	In particular, taking $b=1$ yields
	\[
	\mathbb E_{\kap \mid x,y}^{L}[\kap |x-y|^2]=\ga .
	\]
	
	In each spatial coordinate, the Gaussian has variance $1/\kap $.
	Accordingly, we use the height average $\mathcal B_{1/\kap }$.
	For any nonnegative measurable function $F$ on
	$\R^N\times[0,+\infty)$, write $F_y(h):=F(y,h)$.
	Since $(\mathcal B_{1/\kap }F_y)(0)=F(y,0)$, the Gaussian
	representation of $L$ gives
\[
	\int_{\R^N}\int_0^{+\infty}e^{-\frac{\kap |x-y|^2}{2}}
		(\mathcal B_{\frac{1}{\kap }}F_y)(0)\,\d\lam _L(\kap )\,\d y
		=\int_{\R^N}\frac{c_LF(y,0)}{|x-y|^\ga }\,\d y.
\]
	If $F_y$ is nonincreasing in $h$, then so is
	$\mathcal B_{1/\kap }F_y$. For bounded functions, this follows
	from \eqref{eq:height-derivative}, and the general case
	follows by truncation. Thus replacing $(\mathcal B_{1/\kap }F_y)(0)$ by
	$(\mathcal B_{1/\kap }F_y)(h)$ for $h\geq0$ does not increase the integral on the left.
	
	To ensure that the extended densities decay to zero as
	$h\to+\infty$, we introduce an exponential weight.
	Fix $\ell>0$. We omit the dependence on $\ell$ from the notation for the extended functions. Set
	\begin{align}
		f(x,h)=&\,e^{-\ell h}A(x,h)U(x,h)^{q-1},\quad
		\rho_q(x,h)=e^{-\ell h}U(x,h)^q,\nonumber\\
		g(x,h)=&\,e^{-\ell h}B(x,h)V(x,h)^{p-1},\quad
		\rho_p(x,h)=e^{-\ell h}V(x,h)^p.
		\label{eq:lift-densities}
	\end{align}
	Here, for instance, $(\rho_q)_y(h)=\rho_q(y,h)$.
	As before, the subscripts $q$ and $p$ refer to the second
	and first equations, respectively, even when $p=q$.
	We shall construct a solution of the following extended
	integral system:
	\be\label{eq:propagated}
\begin{gathered}
    U(x,h)=\int_{\R^N}\int_0^{+\infty}
    e^{-\frac{\kap |x-y|^2}{2}}
    (\mathcal B_{\frac{1}{\kap}}g_y)(h)
    \,\d\lam_{\G}(\kap)\,\d y,\\
    V(x,h)=\int_{\R^N}\int_0^{+\infty}
    e^{-\frac{\kap |x-y|^2}{2}}
    (\mathcal B_{\frac{1}{\kap}}f_y)(h)
    \,\d\lam_{\G}(\kap)\,\d y,\\
    A(x,h)=\beta_q+d_q\int_{\R^N}\int_0^{+\infty}
    e^{-\frac{\kap |x-y|^2}{2}}
    (\mathcal B_{\frac{1}{\kap}}(\rho_q)_y)(h)
    \,\d\lam_{\mathcal K}(\kap)\,\d y,\\
    B(x,h)=\beta_p+d_p\int_{\R^N}\int_0^{+\infty}
    e^{-\frac{\kap |x-y|^2}{2}}
    (\mathcal B_{\frac{1}{\kap}}(\rho_p)_y)(h)
    \,\d\lam_{\mathcal K}(\kap)\,\d y.
\end{gathered}
\ee
	As in \eqref{eq:lift-system}, the integral terms in the
	equations for $A$ and $B$ are omitted when $d_q=0$ and
	$d_p=0$, respectively. Note that the introduction of
	$\ell$ affects only the values at positive heights and
	leaves the original system at $h=0$ unchanged.

	We now construct an extension for which Lemma \ref{lem:edge}
	applies along every line. 
	\begin{lem}\label{lem:exist-lift}
		For any $\ell>0$, there exists a positive solution of
		\eqref{eq:propagated} which agrees with the prescribed
		functions $U,V,A,B$ at $h=0$.
		Moreover, for any $\mathbf{e}\in\mathbb S^{N-1}$,
		$z\in \mathbf{e}^\perp$ and
		$F\in\{U,V,A,B,f,g,\rho_q,\rho_p\}$, the function
		\[
		(s,h)\mapsto F(z+s\mathbf{e},h)
		\]
		is continuous on $\R\times[0,+\infty)$, and the function
		\[
		(s,\zeta)\mapsto\ln F\Big(z+s\mathbf{e},\zeta-\frac{s^2}{2}\Big)
		\]
		is convex on $\{(s,\zeta)\in\R^2:\zeta\geq s^2/2\}$.
		The corresponding restrictions of $f,g,\rho_q,\rho_p$
		are also bounded and nonincreasing in $h$, and thus
		satisfy the assumptions of Lemma \ref{lem:edge}.
	\end{lem}

	\begin{proof}
		\textbf{Step 1.} Construction by iteration. 

		We construct a solution of \eqref{eq:propagated} by iteration.
		We use $[j]$ as a superscript for the $j$-th iterate. For each $F\in\{U,V,A,B\}$, set
		\[
		F^{[0]}(x,h)=F(x)\mathbf{1}_{\{h=0\}},
		\quad x\in\R^N,\ h\geq0.
		\]
		For each $j\in\N_0$, we define $f^{[j]},g^{[j]},\rho_q^{[j]},\rho_p^{[j]}$
		from $U^{[j]},V^{[j]},A^{[j]},B^{[j]}$ by \eqref{eq:lift-densities},
		and then obtain $U^{[j+1]},V^{[j+1]},A^{[j+1]},B^{[j+1]}$
		by \eqref{eq:propagated}.
		It follows from \eqref{eq:lift-system} that
		$F^{[j]}(x,0)=F(x)$ for all $j\in\N_0$.
		Since all the powers in \eqref{eq:lift-densities} are
		positive and $\mathcal B_{1/\kap }$ preserves monotonicity
		in the height variable, each $F^{[j]}$ is nonincreasing in $h$.
		Moreover, by the choice of $F^{[0]}$, we have $F^{[1]}\geq F^{[0]}$.
		Noting that the right-hand sides of \eqref{eq:lift-densities}
		and \eqref{eq:propagated} are nondecreasing in each of
		their inputs, we obtain by induction that
		\[
		0\leq F^{[j]}(x,h)\leq F^{[j+1]}(x,h)
		\leq F^{[j+1]}(x,0)=F(x),
		\quad j\in\N_0,\ x\in\R^N,\ h\geq0.
		\]
		The measurability of each iterate follows from the
		Poisson series representation of $\mathcal B_{1/\kap }$
		and Tonelli's theorem. Since the sequence $\{F^{[j]}\}$ is
		nondecreasing and bounded from above, the pointwise limit
		\[
		F(x,h)=\lim_{j\to+\infty}F^{[j]}(x,h)
		\]
		exists. Passing to the limit in the iterative equations
		by the monotone convergence theorem, we see that the
		limiting functions satisfy \eqref{eq:propagated}.
		
		\textbf{Step 2.} Positivity and continuity at height zero. 

		Recall that at time $1/\kap $, the event $Z=0$ has probability
		$e^{-\kap  h}$. By the definition of the first iterate, we have
		\[
		U^{[1]}(x,h)=\int_{\R^N}\int_0^{+\infty}
		e^{-\frac{\kap |x-y|^2}{2}-\kap  h}g(y)\,\d\lam _{\G}(\kap )\,\d y>0
		\]
		and
		\[
		A^{[1]}(x,h)=\beta_q+d_q\int_{\R^N}\int_0^{+\infty}
		e^{-\frac{\kap |x-y|^2}{2}-\kap  h}U(y)^q
		\,\d\lam _{\mathcal K}(\kap )\,\d y.
		\]
		If $d_q=0$, then $A^{[1]}=\beta_q=A>0$; if $d_q>0$,
		the positivity of $A^{[1]}$ follows from that of the integral.
		Similarly, we have $V^{[1]},B^{[1]}>0$. Since the iterates are
		nondecreasing in $j$, their limits $U,V,A,B$ are all positive.
		
		We next prove continuity at height zero. Note that the
		prescribed functions $U,V,A,B$ are continuous on $\R^N$.
		Indeed, the continuity of $A=f/U^{q-1}$ and $B=g/V^{p-1}$
		follows from Proposition \ref{prop:lift-reduction}.
		
		Let $(x_k,h_k)\to(x,0)$. For any $j\in\N$, we have
		\[
		F^{[1]}(x_k,h_k)\leq F^{[j]}(x_k,h_k)
		\leq F(x_k,h_k)\leq F(x_k).
		\]
		By Fatou's lemma and the expression for the first iterate,
		\[
		\liminf_{k\to+\infty}F^{[1]}(x_k,h_k)
		\geq F^{[1]}(x,0)=F(x).
		\]
		This, together with the above inequalities and the
		continuity of $F(x)$, yields
		\[
		\lim_{k\to+\infty}F(x_k,h_k)=F(x).
		\]
		The same argument also gives the continuity of each
		iterate $F^{[j]}$ with $j\in\N$ at height zero.
		
		\textbf{Step 3.} Logarithmic convexity on lines. 

		Fix $\mathbf{e}\in\mathbb S^{N-1}$ and $z\in \mathbf{e}^\perp$.
		Writing $x=z+s\mathbf{e}$ and setting $\zeta=h+s^2/2$, we have by
		$z\cdot \mathbf{e}=0$ that
		\[
			|x-y|^2=|z-y|^2-2s(y\cdot \mathbf{e})+s^2,\quad 
			e^{-\frac{\kap |x-y|^2}{2}-\kap  h}
			=e^{-\kap \zeta+\kap  s(y\cdot \mathbf{e})-\frac{\kap |z-y|^2}{2}}.
		\]
		For fixed $\kap $ and $y$, the logarithm of the above
		exponential function is affine in $(s,\zeta)$.
		It follows from \eqref{eq:lift-holder} and the expressions
		for $U^{[1]},V^{[1]},A^{[1]},B^{[1]}$ in Step 2 that, for each
		$F^{[1]}\in\{U^{[1]},V^{[1]},A^{[1]},B^{[1]}\}$, the function
		\[
		(s,\zeta)\mapsto\ln F^{[1]}\Big(z+s\mathbf{e},\zeta-\frac{s^2}{2}\Big)
		\]
		is convex on $\{(s,\zeta)\in\R^2:\zeta\geq s^2/2\}$.
		In particular, by the continuity of finite convex
		functions in the interior of their domains,
		$F^{[1]}(z+s\mathbf{e},h)$ is continuous in $(s,h)$ for $h>0$.
		
		Suppose now that the above properties hold for the $j$-th
		iterate with $j\in\N$ on every line. We shall show that
		they also hold for the $(j+1)$-th iterate.
		By \eqref{eq:lift-densities} and $h=\zeta-s^2/2$, we have
		\[
		\ln f^{[j]}(x,h)
		=-\ell \zeta+\frac{\ell s^2}{2}
		+\ln A^{[j]}(x,h)+(q-1)\ln U^{[j]}(x,h).
		\]
		Since $q>1$, each term on the right-hand side is convex
		in $(s,\zeta)$. The same argument applies to
		$g^{[j]},\rho_q^{[j]}$ and $\rho_p^{[j]}$.
		By the induction hypothesis and Steps 1 and 2, these
		four functions are continuous up to $h=0$ and
		nonincreasing in $h$. Moreover, by \eqref{eq:lift-densities}
		and the upper bounds obtained in Step 1, we have
		\begin{align*}
			0<f^{[j]}(x,h)\leq e^{-\ell h}f(x),&\quad
			0<g^{[j]}(x,h)\leq e^{-\ell h}g(x),\\
			0<\rho_q^{[j]}(x,h)\leq e^{-\ell h}U(x)^q,&\quad
			0<\rho_p^{[j]}(x,h)\leq e^{-\ell h}V(x)^p.
		\end{align*}
		By Proposition \ref{prop:lift-reduction}, $f,g,U,V$ are
		bounded on $\R^N$. Thus $f^{[j]},g^{[j]},\rho_q^{[j]},\rho_p^{[j]}$
		are bounded, and no uniform bound on $A$ or $B$ is needed.
		
		For any $F\in\{f^{[j]},g^{[j]},\rho_q^{[j]},\rho_p^{[j]}\}$ and
		$z'\in \mathbf{e}^\perp$, write $H_{z'}(s',h)=F(z'+s'\mathbf{e},h)$.
		Making the change of variables $y=z'+s'\mathbf{e}$, we have
		$|x-y|^2=|z-z'|^2+(s-s')^2$. Then by Tonelli's theorem
		and \eqref{eq:joint-average}, we obtain
		\[
			\int_{\R^N}\int_0^{+\infty}e^{-\frac{\kap |z+s\mathbf{e}-y|^2}{2}}
			(\mathcal B_{\frac{1}{\kap }}F_y)(h)\,\d\lam _L(\kap )\,\d y
			=\int_{\mathbf{e}^\perp}\int_0^{+\infty}e^{-\frac{\kap |z-z'|^2}{2}}
			\Big(\frac{2\pi}{\kap }\Big)^{\frac{1}{2}}
			(P_{\frac{1}{\kap }}H_{z'})(s,h)\,\d\lam _L(\kap )\,\d z',
	\]
		where $\d z'$ denotes the Lebesgue measure on $\mathbf{e}^\perp$.
		By Lemma \ref{lem:propagation}, the function
		\[
		(s,\zeta)\mapsto(P_{\frac{1}{\kap }}H_{z'})\Big(s,\zeta-\frac{s^2}{2}\Big)
		\]
		is log-convex on $\{(s,\zeta)\in\R^2:\zeta\geq s^2/2\}$.
		Since the remaining factors in the above integral are
		independent of $(s,\zeta)$, we deduce from
		\eqref{eq:lift-holder} that the logarithmic convexity
		is preserved at step $j+1$. As before, convexity also
		gives continuity for $h>0$ along each line.
		
		Since the four limiting functions $U,V,A,B$ are finite
		and positive, we may pass to the limit in the logarithmic
		convexity inequalities. Their continuity along each line
		for $h>0$ follows from convexity, while continuity at $h=0$
		has been established in Step 2. By \eqref{eq:lift-densities},
		the same properties hold for $f,g,\rho_q,\rho_p$.
		This completes the proof.
	\end{proof}

	\subsection{Integral identities for the densities}
	
	For any $x\in\R^N$ and $h\geq0$, we define
	\begin{align*}
		m_q(x,h)=&\,U(x,h)f(x,h)
		=e^{-\ell h}A(x,h)U(x,h)^q,\\
		m_p(x,h)=&\,V(x,h)g(x,h)
		=e^{-\ell h}B(x,h)V(x,h)^p.
	\end{align*}
	By \eqref{eq:lift-densities} and the monotonicity
	of $U,V,A,B$ in $h$ established in the proof of
	Lemma \ref{lem:exist-lift}, we have
	\[
	0<m_q(x,h)\leq e^{-\ell h}m_q(x),\quad
	0<m_p(x,h)\leq e^{-\ell h}m_p(x).
	\]
	Since both densities tend to zero as $h\to+\infty$,
	we can recover their values at $h=0$ by integrating
	their derivatives with respect to $h$.
	
	We first justify the differentiation of \eqref{eq:propagated}
	with respect to $h$ and the subsequent integration from
	$h=0$. Fix $L\in\{\G,\mathcal K\}$,
	$F,G\in\{f,g,\rho_q,\rho_p\}$ and $x\in\R^N$ such that
	\[
	\int_{\R^N}\frac{c_LG(y,0)}{|x-y|^\ga }\,\d y<+\infty.
	\]
	By \eqref{eq:height-derivative} and Tonelli's theorem,
	for any $T>0$, we have
	\begin{align*}
		&\,\int_{\R^N}\int_0^{+\infty}e^{-\frac{\kap |x-y|^2}{2}}
		[G(y,0)-(\mathcal B_{\frac{1}{\kap }}G_y)(T)]
		\,\d\lam _L(\kap )\,\d y\\
		=&\,\int_0^T\int_{\R^N}\int_0^{+\infty}
		e^{-\frac{\kap |x-y|^2}{2}}
		[-\pa _h(\mathcal B_{\frac{1}{\kap }}G_y)(h)]
		\,\d\lam _L(\kap )\,\d y\,\d h.
	\end{align*}
	The finiteness of the left-hand side implies that the
	potential is absolutely continuous on $[0,T]$ for any
	$T>0$. Hence we may differentiate the above identity
	with respect to $T$ almost everywhere.
	Writing $h$ for $T$ in the resulting identity, we multiply
	by $F(x,h)$ and integrate on $h\in(0,+\infty)$. Then
	we deduce from \eqref{eq:height-pair} and Tonelli's
	theorem that
	\begin{align}
		&\,\int_0^{+\infty}F(x,h)
		\Big[-\pa _h\int_{\R^N}\int_0^{+\infty}
		e^{-\frac{\kap |x-y|^2}{2}}(\mathcal B_{\frac{1}{\kap }}G_y)(h)
		\,\d\lam _L(\kap )\,\d y\Big]\,\d h\nonumber\\
		=&\,\int_{\R^N}\int_0^{+\infty}
		e^{-\frac{\kap |x-y|^2}{2}}J_\kap (F_x,G_y)
		\,\d\lam _L(\kap )\,\d y.
		\label{eq:height-J}
	\end{align}

	By \eqref{eq:lift-system}, all the integrals in
	\eqref{eq:propagated} are finite at $h=0$. Thus the
	functions $U,V,A,B$ are absolutely continuous in $h$
	on $[0,T]$ for any $T>0$. By the product rule, for
	almost every $h>0$, we have
\[
		-\pa _h m_q(x,h)
		=\ell m_q(x,h)
		+qf(x,h)[-\pa _h U(x,h)]
		+\rho_q(x,h)[-\pa _h A(x,h)].
\]
	Similarly, we obtain the corresponding identity for
	$-\pa _h m_p(x,h)$. Integrating these two identities
	on $[0,T]$ and letting $T\to+\infty$, by the monotone
	convergence theorem, we obtain
	\be	\label{eq:row}
		m_q(x)=\ell\int_0^{+\infty}m_q(x,h)\,\d h
		+q\int_0^{+\infty}f(x,h)[-\pa _h U(x,h)]\,\d h
		+\int_0^{+\infty}\rho_q(x,h)
		[-\pa _h A(x,h)]\,\d h,
	\ee
	and
	\be\label{eq:row2}
		m_p(x)=\ell\int_0^{+\infty}m_p(x,h)\,\d h
		+p\int_0^{+\infty}g(x,h)[-\pa _h V(x,h)]\,\d h
+\int_0^{+\infty}\rho_p(x,h)
		[-\pa _h B(x,h)]\,\d h.		
	\ee 

	\subsection{Weighted error estimate}

	In \eqref{eq:row} and \eqref{eq:row2}, we can treat the four terms
	involving height derivatives by \eqref{eq:height-J} and
	Lemma \ref{lem:edge}. We still need to estimate the first term
	in each identity.

	By the exponential decay of $m_q(x,h)$ and
	\eqref{eq:double-radius}, we have
\[
		\ell\int_{B_{2R}}\int_0^{+\infty}m_q(x,h)\,\d h\,\d x
		\leq \int_{B_{2R}}m_q(x)\,\d x
		\leq qE(2R)\leq CE(R).
\]
	An error of order $E(R)$ is too large for a comparison
	with the lower estimate \eqref{eq:strict-pressure}.
	
	By the change of variables in \eqref{eq:gaussian-law},
	the distribution of $\kap |x-y|^2$ is independent of $|x-y|$.
	This suggests that when $|x-y|$ is of order $R$, the
	natural scale of $1/\kap $ is $R^2$. Accordingly, we choose
	$\ell= \Lam /R^2$, where $ \Lam >0$ is a fixed constant
	to be specified in Section \ref{sec:proof}.

	For this choice of $\ell$, both errors are $o(E(R))$ along
	a subsequence independent of $ \Lam $. 

	\begin{lem}\label{lem:decay}
		There exists a subsequence of the radii in
		\eqref{eq:double-radius} such that, for any fixed
		$ \Lam >0$, the extension constructed in
		Lemma \ref{lem:exist-lift} with $\ell= \Lam /R^2$
		satisfies
		\be\label{eq:height-decay}
		\ell\int_{B_{2R}}\int_0^{+\infty}
		[m_q(x,h)+m_p(x,h)]\,\d h\,\d x=o(E(R)).
		\ee
		Moreover, the choice of this subsequence is independent
		of $ \Lam $.
	\end{lem}
	
	\begin{proof}
		By \eqref{eq:near-newton}, we can transfer the cut-off
		function from $x$ to $y$ in the Newton terms. We first
		choose suitable powers for the iteration and then
		establish a similar estimate for the Hartree terms.
		
		\textbf{Step 1.} Choosing the powers. 

		Passing to a subsequence of the radii in
		\eqref{eq:double-radius}, we may assume that each of
		the quantities
		\[
		R^{\frac{\mu+\delta}{2}}\inf_{x\in B_{4R}}A(x),\quad
		R^{\frac{\mu+\delta}{2}}\inf_{x\in B_{4R}}B(x)
		\]
		either remains bounded or tends to infinity.
		We choose $s_q=2q-1$ if the first quantity remains
		bounded and $s_q=q-1$ otherwise. Similarly, we choose
		$s_p=2p-1$ if the second quantity remains bounded and
		$s_p=p-1$ otherwise. We claim that
		\be\label{eq:lift-power-product}
		s_qs_p>1.
		\ee
		
		Recall the definitions of $r_q$ and $r_p$ in
		\eqref{eq:reduced-powers}. Set
		\[
		\underline{U}_R=R^\si \inf_{x\in B_{4R}}U(x),\quad
		\underline{V}_R=R^\tau\inf_{x\in B_{4R}}V(x).
		\]
		By \eqref{eq:scaled-minima} and \eqref{eq:minima-system},
		we have
		\[
		\underline{U}_R+\underline{V}_R\in(0,C],\quad
		\underline{V}_R\geq c\underline{U}_R^{r_q},\quad \underline{U}_R\geq c\underline{V}_R^{r_p}.
		\]
		If $d_q=0$, then $A=\beta_q>0$, and hence
		\[
		R^{\frac{\mu+\delta}{2}}\inf_{x\in B_{4R}}A(x)
		\to+\infty
		\quad\text{ as }\, R\to+\infty.
		\]
		By the choice of $s_q$, we have $s_q=q-1=r_q$.
		Thus, $s_q\neq r_q$ occurs only when $d_q>0$ and
		$s_q=q-1$. In this case, by \eqref{eq:lift-weights}
		and the definition of $\delta$, we have
		\[
		2(\tau+2-(q-1)\si )
		=\si +\tau+2-(N-\mu)=\mu+\delta.
		\]
		Since $s_q=q-1$ in this case, by the choice of $s_q$,
		we have
		\[
		R^{\frac{\mu+\delta}{2}}\inf_{x\in B_{4R}}A(x)\to+\infty.
		\]
		Applying \eqref{eq:minima-potential} on $B_{4R}$, we obtain
		\[
			\frac{\underline{V}_R}{\underline{U}_R^{s_q}}
			\geq cR^{\tau+2-(q-1)\si }\inf_{x\in B_{4R}}A(x)\\
			= cR^{\frac{\mu+\delta}{2}}\inf_{x\in B_{4R}}A(x)
			\to+\infty.
	\]
		Similarly, if $s_p\neq r_p$, then $d_p>0$ and $s_p=p-1$,
		and we have
		\[
		\frac{\underline{U}_R}{\underline{V}_R^{s_p}}
		\geq cR^{\frac{\mu+\delta}{2}}\inf_{x\in B_{4R}}B(x)
		\to+\infty.
		\]
		If at least one of the powers differs from its original
		value, then at least one of the two ratios above tends
		to infinity, while the other is bounded away from zero.
		Consequently,
		\[
		\underline{V}_R^{1-s_qs_p}
		=\frac{\underline{V}_R}{\underline{U}_R^{s_q}}
		\Big(\frac{\underline{U}_R}{\underline{V}_R^{s_p}}\Big)^{s_q}
		\to+\infty.
		\]
		Since $\underline{V}_R\in(0,C]$, we must have $1-s_qs_p<0$.
		If neither power changes, then $s_qs_p=r_qr_p>1$
		by Proposition \ref{prop:lift-reduction}. This proves
		\eqref{eq:lift-power-product}.
		
		\textbf{Step 2.} Contribution of distant pairs. 

		Suppose that $s_q=2q-1$. By the choice of $s_q$,
		$R^{(\mu+\delta)/2}\inf_{B_{4R}}A$ remains bounded.
		Since $A\geq\beta_q$, we must have $\beta_q=0$ and
		hence $d_q>0$. For any fixed $\var >0$, we claim that
		\be\label{eq:lift-near-hartree}
		\nu_q\{(x,y)\in\R^{2N}:\min(|x|,|y|)\leq4R,\ 
		|x-y|>\var  R\}
		\leq C_\var R^{-\delta}=o(E(R)).
		\ee
		Indeed, for any $x,z\in B_{4R}$ and $|x-y|>\var  R$,
		we have
		\[
		|z-y|\leq|z-x|+|x-y|
		\leq\Big(1+\frac{8}{\var}\Big)|x-y|.
		\]
		Using the expression for $A$ in \eqref{eq:lift-system}
		and the boundedness of its scaled infimum, we obtain
		\[
			d_q\int_{\{y\in\R^N:\,|x-y|>\var  R\}}
			\frac{U(y)^q}{|x-y|^\mu}\,\d y
			\leq C_\var \inf_{z\in B_{4R}}A(z)
			\leq C_\var  R^{-\frac{\mu+\delta}{2}}.
	\]
		On the other hand, since $|z-y|\leq8R$ for any
		$z,y\in B_{4R}$, we have
		\[
		d_q(8R)^{-\mu}\int_{B_{4R}}U(y)^q\,\d y
		\leq\inf_{z\in B_{4R}}A(z)
		\leq CR^{-\frac{\mu+\delta}{2}}.
		\]
		Since $d_q>0$, it follows that
		\[
		\int_{B_{4R}}U(y)^q\,\d y
		\leq CR^{\frac{\mu-\delta}{2}}.
		\]
		Combining this with the preceding estimate, we obtain
\[
		d_q\int_{B_{4R}}\int_{\{y\in\R^N:\,|x-y|>\var  R\}}
			\frac{U(x)^qU(y)^q}{|x-y|^\mu}\,\d y\,\d x
			\leq C_\var  R^{-\frac{\mu+\delta}{2}}
			\int_{B_{4R}}U(x)^q\,\d x\\
			\leq C_\var  R^{-\frac{\mu+\delta}{2}}
			R^{\frac{\mu-\delta}{2}}
			=C_\var  R^{-\delta}.
		\]
		By the symmetry of $\nu_q$ in $x$ and $y$ and the fact
		that $E(R)\geq E(1)>0$, we obtain
		\eqref{eq:lift-near-hartree}.
		Similarly, if $s_p=2p-1$, then $\beta_p=0$ and $d_p>0$,
		and the same argument with $B,V,p$ in place of $A,U,q$
		proves the corresponding estimate for $\nu_p$.
		
		\textbf{Step 3.} Rescaling the height variable. 

		Fix $ \Lam >0$ and take $\ell= \Lam /R^2$ along the
		subsequence chosen in Step 1. Setting $z=\ell h$, we
		deduce from Lemma \ref{lem:exist-lift} that
		\[
		\widetilde F_R(x,z):=\frac{F\Big(x,\frac{z}{\ell}\Big)}{F(x,0)}\in(0,1],
		\quad F\in\{U,V,A,B,f,g,\rho_q,\rho_p\}.
		\]
		By \eqref{eq:lift-densities}, these rescaled functions
		satisfy
		\begin{align}
			\widetilde f_R(x,z)
			=&\,e^{-z}\widetilde U_R(x,z)^{q-1}
			\widetilde A_R(x,z),\quad 
			\widetilde\rho_{q,R}(x,z)
			= e^{-z}\widetilde U_R(x,z)^q,\nonumber\\
			\widetilde g_R(x,z)
			=&\,e^{-z}\widetilde V_R(x,z)^{p-1}
			\widetilde B_R(x,z),\quad 
			\widetilde\rho_{p,R}(x,z)
			=e^{-z}\widetilde V_R(x,z)^p.
			\label{eq:height-ratios}
		\end{align}
		For any $a>0$, define
		\begin{align*}
			I_F(a):=&\,\limsup_{R\to+\infty}\frac{1}{E(R)}
			\int_{\R^N}\eta_{2R}(x)m_q(x)
			\int_0^{+\infty}e^{-z}\widetilde F_R(x,z)^a\,\d z\,\d x,
			\quad F\in\{U,A\},\\
			I_F(a):=&\,\limsup_{R\to+\infty}\frac{1}{E(R)}
			\int_{\R^N}\eta_{2R}(x)m_p(x)
			\int_0^{+\infty}e^{-z}\widetilde F_R(x,z)^a\,\d z\,\d x,
			\quad F\in\{V,B\}.
		\end{align*}
		Here the subscript $F$ specifies the corresponding function
		in the system, even if some of these functions coincide.
		Since $\widetilde F_R(x,z)\in(0,1]$, all four quantities are
		finite by the following estimate from \eqref{eq:double-radius}:
	\[
			\int_{\R^N}\eta_{2R}(x)[m_q(x)+m_p(x)]\,\d x
			\leq\max(p,q)E(4R)
			\leq CE(R).
	\]
		
		For any nonnegative measurable function $H$ on
		$[0,+\infty)$ and $t>0$, we have
		\[
		\int_0^{+\infty}(\mathcal B_tH)(z)\,\d z
		=tH(0)+\int_0^{+\infty}H(r)\,\d r.
		\]
		Indeed, by the definition of $p_j(t,z)$, we have
		\[
		\int_0^{+\infty}p_j(t,z)\,\d z=t,
		\quad \forall\, j\in\N_0.
		\]
		Thus, the term corresponding to $j=0$ contributes
		$tH(0)$, while for $j\in\N$, the corresponding gamma
		densities, after integration of the Poisson weights,
		satisfy
		\[
		\sum_{j=1}^{+\infty}
		t\frac{e^{-\frac{r}{t}}}{t}\frac{(\frac{r}{t})^{j-1}}{(j-1)!}
		=1,\quad \forall\, r>0.
		\]
		By Tonelli's theorem, the above identity follows.
		For any measurable $H:[0,+\infty)\to[0,1]$ and $a\geq1$,
		Jensen's inequality and the identity above yield
		\[
			\int_0^{+\infty}e^{-z}[(\mathcal B_tH)(z)]^a\,\d z
			\leq\int_0^{+\infty}(\mathcal B_tH^a)(z)\,\d z
			\leq t+\int_0^{+\infty}H(r)^a\,\d r.
	\]
		Since $(\mathcal B_tH)(z)\in[0,1]$ for all $z\geq0$,
		the left-hand side is at most $1$. Hence
		\be\label{eq:height-power-average}
		\int_0^{+\infty}e^{-z}[(\mathcal B_tH)(z)]^a\,\d z
		\leq\int_0^{+\infty}H(r)^a\,\d r+\min(1,t).
		\ee
		
		\textbf{Step 4.} Estimates for powers of the Newton potentials. 

		We claim that, for any $a\geq1$,
		\be\label{eq:lift-transfer}
		I_V(a)\leq\limsup_{R\to+\infty}\frac{1}{E(R)}
		\int_{\R^N}\eta_{2R}(y)m_q(y)
		\int_0^{+\infty}\widetilde f_R(y,z)^a\,\d z\,\d y.
		\ee
		Under the change of variables $z=\ell h$, the Poisson
		mean is $\kap  z/\ell$, and the rescaled exponential variables
		have mean $\ell/\kap $. Hence
		\[
		(\mathcal B_{\frac{1}{\kap }}f_y)\Big(\frac{z}{\ell}\Big)
		=f(y)(\mathcal B_{\frac{\ell}{\kap }}[\widetilde f_R(y,\cdot)])(z).
		\]
		By the equation for $V$ in \eqref{eq:propagated} and
		the definition of $\widetilde V_R$, we obtain
		\[
		\widetilde V_R(x,z)
		=\int_{\R^N}\frac{f(y)}{n|\mathbb S^{N-1}|\,|x-y|^nV(x)}
		\mathbb E_{\kap \mid x,y}^{\G}
		\Big[(\mathcal B_{\frac{\ell}{\kap }}[\widetilde f_R(y,\cdot)])(z)\Big]
		\,\d y.
		\]
		By the equation for $V$ in \eqref{eq:lift-system}, the
		weight in $y$ defines a probability measure. Applying
		Jensen's inequality with respect to $y$ and $\kap $, and
		then using Tonelli's theorem and
		\eqref{eq:height-power-average}, we obtain
		\[
		\int_0^{+\infty}e^{-z}\widetilde V_R(x,z)^a\,\d z
			\leq \int_{\R^N}
			\frac{f(y)}{n|\mathbb S^{N-1}|\,|x-y|^nV(x)}
			\Big[\int_0^{+\infty}\widetilde f_R(y,z)^a\,\d z
			+\mathbb E_{\kap \mid x,y}^{\G}\Big[\min\Big(1,\frac{\ell}{\kap }\Big)\Big]\Big]
			\,\d y.
	\]
		Multiplying the above inequality by $\eta_{2R}(x)m_p(x)$
		and integrating on $\R^N$, and noting that
		$m_p(x)=V(x)g(x)$, we obtain the measure
		\[
		\frac{g(x)f(y)}{n|\mathbb S^{N-1}|\,|x-y|^n}
		\,\d x\,\d y,
		\]
		which is precisely the measure $\Pi$ with $x$ and $y$
		interchanged.
		
		In the first term, we replace $\eta_{2R}(x)$ by
		$\eta_{2R}(y)$. By \eqref{eq:height-ratios}, we have
		\[
		\int_0^{+\infty}\widetilde f_R(y,z)^a\,\d z
		\leq\int_0^{+\infty}e^{-az}\,\d z=\frac{1}{a}.
		\]
		Thus, for any fixed $\var >0$, the resulting error
		is bounded by
		\begin{align*}
			\frac{1}{a}\int_{\R^{2N}}
			|\eta_{2R}(x)-\eta_{2R}(y)|\,\d\Pi(x,y)
			\leq\frac{C\var }{a}E(R)+o(E(R)).
		\end{align*}
		Indeed, the difference $\eta_{2R}(x)-\eta_{2R}(y)$
		vanishes when both $x$ and $y$ lie outside $B_{4R}$.
		If $|x-y|\leq\var  R$, then
		$|\eta_{2R}(x)-\eta_{2R}(y)|\leq C\var $.
		The above estimate follows by applying
		\eqref{eq:pair-balls} on the region $|x-y|\leq\var  R$
		and \eqref{eq:near-newton} on the remaining region.
		
		For the second term, we use $\min(1,\ell/\kap )\leq1$
		and apply \eqref{eq:near-newton} on the region
		$|x-y|>\var  R$. For $|x-y|\in(0,\var R]$,
		making the change of variables $r=\kap |x-y|^2/2$ in
		\eqref{eq:gaussian-law} and recalling that
		$\ell= \Lam /R^2$, we obtain
		\[
		\mathbb E_{\kap \mid x,y}^{\G}\Big[\min\Big(1,\frac{\ell}{\kap }\Big)\Big]
		\leq\frac{1}{\Ga (\frac{n}{2})}
		\int_0^{+\infty}\min\Big(1,\frac{ \Lam \var ^2}{2r}\Big)
		e^{-r}r^{\frac{n}{2}-1}\,\d r.
		\]
		For any fixed $ \Lam >0$, the right-hand side tends
		to zero as $\var \downarrow0$ by the dominated
		convergence theorem. This estimate is uniform in
		$x,y,R$ and does not require the integrability of
		$1/r$ with respect to the above probability measure
		near $r=0$.
		
		Combining these estimates with \eqref{eq:pair-balls}
		and letting first $R\to+\infty$ and then
		$\var \downarrow0$, we see that both error terms
		are $o(E(R))$. Finally, integrating with respect to
		$x$ and using \eqref{eq:marginals}, we obtain
		\eqref{eq:lift-transfer}.
		
		Similarly, for $U$, the measure on pairs is $\Pi$ with
		the original order of $x$ and $y$. Arguing as above,
		we obtain
		\[
		I_U(a)\leq\limsup_{R\to+\infty}\frac{1}{E(R)}
		\int_{\R^N}\eta_{2R}(y)m_p(y)
		\int_0^{+\infty}\widetilde g_R(y,z)^a\,\d z\,\d y.
		\]
		By \eqref{eq:height-ratios}, we have
		\[
		\widetilde f_R(y,z)^a,\widetilde g_R(y,z)^a
		\leq e^{-az}.
		\]
		Together with the estimate in Step 3, this yields
		\be\label{eq:height-power-bound}
		I_U(a)+I_V(a)\leq\frac{C}{a},\quad \forall\, a\geq1,
		\ee
		where $C>0$ is independent of $a$.
		
		\textbf{Step 5.} Estimates for powers in the Hartree integrals. 

		Suppose that $s_q=2q-1$. By Step 2, we have $\beta_q=0$
		and $d_q>0$. As in Step 4, dividing the equation for $A$
		in \eqref{eq:propagated} by $A(x)$ and rescaling the
		height variable, we obtain
		\[
		\widetilde A_R(x,z)
		=\int_{\R^N}\frac{d_qU(y)^q}{|x-y|^\mu A(x)}
		\mathbb E_{\kap \mid x,y}^{\mathcal K}
		[(\mathcal B_{\frac{\ell}{\kap }}[\widetilde\rho_{q,R}(y,\cdot)])(z)]
		\,\d y.
		\]
		Since $\beta_q=0$, the weight in $y$ has integral one.
		Multiplying this weight by $m_q(x)\,\d x$, we obtain
	\[
		A(x)U(x)^q\frac{d_qU(y)^q}{|x-y|^\mu}\frac{1}{A(x)}
			\,\d x\,\d y
			=\frac{d_qU(x)^qU(y)^q}{|x-y|^\mu}
			\,\d x\,\d y
			=\d\nu_q(x,y).
	\]
		By \eqref{eq:marginals} and $\beta_q=0$, both marginals
		of $\nu_q$ have density $m_q$. We can therefore argue
		as in Step 4, using \eqref{eq:lift-near-hartree} in
		place of \eqref{eq:near-newton} and replacing $n$ by
		$\mu$ in the gamma density. Since $\mu>0$, the same
		dominated convergence argument remains valid.
		Thus, by \eqref{eq:height-ratios}, for any $a\geq1$,
		we obtain
		\begin{align*}
			I_A(a)
			\leq&\,\limsup_{R\to+\infty}\frac{1}{E(R)}
			\int_{\R^N}\eta_{2R}(y)m_q(y)
			\int_0^{+\infty}\widetilde\rho_{q,R}(y,z)^a
			\,\d z\,\d y\\
			=&\,\limsup_{R\to+\infty}\frac{1}{E(R)}
			\int_{\R^N}\eta_{2R}(y)m_q(y)
			\int_0^{+\infty}e^{-az}\widetilde U_R(y,z)^{qa}
			\,\d z\,\d y\\
			\leq&\,I_U(qa),
		\end{align*}
		where the last inequality follows from the fact  $e^{-az}\leq e^{-z}$
		for $a\geq1$.
		
		Similarly, if $s_p=2p-1$, then $\beta_p=0$ and $d_p>0$.
		Arguing as above with $\nu_p$ in place of $\nu_q$, we obtain
		\[
			I_B(a)
			\leq\limsup_{R\to+\infty}\frac{1}{E(R)}
			\int_{\R^N}\eta_{2R}(y)m_p(y)
			\int_0^{+\infty}e^{-az}\widetilde V_R(y,z)^{pa}
			\,\d z\,\d y
			\leq  I_V(pa),\quad a\geq1.
		\]
		
		\textbf{Step 6.} Combining the two estimates. 

		We claim that
		\be\label{eq:height-power-comparison}
		I_V(a)\leq I_U(s_q a),\quad
		I_U(a)\leq I_V(s_p a),\quad a\geq1.
		\ee
		If $s_q=q-1$, the first inequality follows directly from
		\eqref{eq:lift-transfer} and the fact that
		\[
		\widetilde f_R(y,z)^a
		\leq e^{-z}\widetilde U_R(y,z)^{a(q-1)}.
		\]
		If $s_q=2q-1$, by the weighted arithmetic--geometric mean
		inequality, we have
		\begin{align*}
			\widetilde U_R(y,z)^{a(q-1)}
			\widetilde A_R(y,z)^a
			=&\,[\widetilde U_R(y,z)^{a(2q-1)}]^{\frac{q-1}{2q-1}}
			[\widetilde A_R(y,z)^{\frac{a(2q-1)}{q}}]^{\frac{q}{2q-1}}\\
			\leq&\,\frac{q-1}{2q-1}
			\widetilde U_R(y,z)^{a(2q-1)}
			+\frac{q}{2q-1}
			\widetilde A_R(y,z)^{\frac{a(2q-1)}{q}}.
		\end{align*}
		Multiplying the above inequality by $e^{-az}\leq e^{-z}$
		and using \eqref{eq:lift-transfer}, we obtain
		\[
		I_V(a)\leq\frac{q-1}{2q-1}I_U(a(2q-1))
		+\frac{q}{2q-1}I_A\Big(\frac{a(2q-1)}{q}\Big).
		\]
		Since $a(2q-1)/q\geq1$, Step 5 gives
		\[
		I_A\Big(\frac{a(2q-1)}{q}\Big)\leq I_U(a(2q-1)).
		\]
		Substituting this estimate into the preceding inequality
		yields $I_V(a)\leq I_U(a(2q-1))$, which proves the first
		inequality in \eqref{eq:height-power-comparison}.
		The second follows by interchanging $U,A,f,q$ with
		$V,B,g,p$.
		
		Since either $s_q$ or $s_p$ may be less than one, we
		choose $a>\max\{1,1/s_q,1/s_p\}$ so that $as_q>1$ and
		$as_p>1$. Applying \eqref{eq:height-power-comparison}
		twice, we obtain
		\[
		I_V(a)\leq I_U(as_q)\leq I_V(as_qs_p),\quad
		I_U(a)\leq I_V(as_p)\leq I_U(as_ps_q).
		\]
		By \eqref{eq:lift-power-product}, we have $s_qs_p>1$.
		Iterating the above inequalities and using
		\eqref{eq:height-power-bound}, we obtain, for any
		$j\in\N_0$,
	\[
			0\leq I_U(a)+I_V(a)
			\leq I_U(a(s_qs_p)^j)+I_V(a(s_qs_p)^j)
			\leq\frac{C}{a(s_qs_p)^j}\to0
			\quad\text{ as }\, j\to+\infty.
	\]
		Applying H\"older's inequality before taking the limit
		superior in the definition of $I_F$ in Step 3, and recalling
		that the corresponding measures have uniformly bounded
		total mass, we obtain
		\[
		I_U(1)+I_V(1)
		\leq C[I_U(a)^{\frac{1}{a}}+I_V(a)^{\frac{1}{a}}]=0.
		\]
		Since $p,q>1$ and all the rescaled functions are bounded
		by $1$, it follows that
		\begin{align*}
			m_q\Big(x,\frac{z}{\ell}\Big)
			=&\,m_q(x)e^{-z}\widetilde U_R(x,z)^q
			\widetilde A_R(x,z)
			\leq m_q(x)e^{-z}\widetilde U_R(x,z),\\
			m_p\Big(x,\frac{z}{\ell}\Big)
			=&\,m_p(x)e^{-z}\widetilde V_R(x,z)^p
			\widetilde B_R(x,z)
			\leq m_p(x)e^{-z}\widetilde V_R(x,z).
		\end{align*}
	
        Finally, making the change of variables $z=\ell h$
		and noting that $\eta_{2R}=1$ on $B_{2R}$, we obtain
		\[
			0\leq\limsup_{R\to+\infty}\frac{\ell}{E(R)}
			\int_{B_{2R}}\int_0^{+\infty}
			[m_q(x,h)+m_p(x,h)]\,\d h\,\d x
			\leq I_U(1)+I_V(1)=0.
		\]
		Since the subsequence in Step 1 was chosen using only
		the values of the functions at $h=0$, it is independent
		of $ \Lam $. Hence \eqref{eq:height-decay} holds along
		the same subsequence for every fixed $ \Lam >0$.
	\end{proof}

	\section{Proof of the theorem}\label{sec:proof}
	
	By Proposition \ref{prop:lower}, we have
	$\mathcal W_R-\mathcal P_R\geq cE(R)$. To derive a
	contradiction, we shall establish an upper estimate for
	$\mathcal W_R$ in terms of $\mathcal P_R$, with the exact
	coefficients $n$, $\mu/(2q)$ and $\mu/(2p)$ appearing in
	\eqref{eq:pressure-terms}.
	
	\subsection{Newton and Hartree estimates}
	
	Let $(U,V)$ be the pair given by Proposition \ref{prop:lift-reduction}
	and consider the sequence of radii in \eqref{eq:double-radius}.
	Fix $ \Lam >1$ and apply Lemma \ref{lem:exist-lift} with
	$\ell= \Lam /R^2$. By \eqref{eq:height-J}, the two Newton
	terms involve $J_\kap (f_x,g_y)$ and $J_\kap (g_x,f_y)$, respectively,
	while each Hartree term involves the same density in
	both arguments of $J_\kap $.
	
	For $L(x)=c_L|x|^{-\ga }$ and the corresponding
	densities $F$ and $G$, we define the measure
	\[
	\d\om (x,y)=\frac{c_LF(x,0)G(y,0)}{|x-y|^\ga }
	\,\d x\,\d y,\quad (x,y)\in\R^N\times\R^N.
	\]
	\begin{table}[H]
		\centering
		\caption{Kernels, densities and measures for the Newton and Hartree terms.}
		\label{tab:newton-hartree}
		\medskip
		\renewcommand{\arraystretch}{1.6}
		\begin{tabular*}{0.9\linewidth}{@{\extracolsep{\fill}}lcccccc@{}}
			\toprule
			Term & $L$ & $F$ & $G$ & $\ga $ & $c_L$ & $\om$ \\
			\midrule
			Newton & $\G$ & $f$ & $g$ & $n$
			& $\displaystyle\frac{1}{n|\mathbb S^{N-1}|}$ & $\Pi$ \\[4pt]
			Hartree in $A$ & $\mathcal K$ & $\rho_q$ & $\rho_q$ & $\mu$
			& $1$ & $\displaystyle\frac{\nu_q}{d_q}$ \\[4pt]
			Hartree in $B$ & $\mathcal K$ & $\rho_p$ & $\rho_p$ & $\mu$
			& $1$ & $\displaystyle\frac{\nu_p}{d_p}$ \\[4pt]
			\bottomrule
		\end{tabular*}
	\end{table}
	As before, the Hartree terms in $A$ and $B$ are considered
	only when $d_q>0$ and $d_p>0$, resp.

	Averaging \eqref{eq:edge} over directions leads to the same
	estimate for the Newton and Hartree terms.
	\begin{lem}\label{lem:comparison}
		For any $\var >0$, there exists $ \Lam >1$,
		independent of $R$, such that for each triple
		$(L,F,G)$ in Table~\ref{tab:newton-hartree}, we have
		\begin{align}
			&\,\iint_{\R^N\times\R^N}\int_0^{+\infty}
			e^{-\frac{\kap |x-y|^2}{2}}W_R(x)
			[J_\kap (F_x,G_y)+J_\kap (G_x,F_y)]
			\,\d\lam _L(\kap )\,\d y\,\d x\nonumber\\
			\leq&\,\ga \int_{\R^{2N}}Q_R(x,y)\,\d\om (x,y)
			+\var  E(R),
			\label{eq:edge-average}
		\end{align}
		for any radius $R$ satisfying \eqref{eq:double-radius}.
	\end{lem}
	
	\begin{proof}
		Fix a row of Table~\ref{tab:newton-hartree}.
		For $\theta\in(0,1/4)$ and $ \Lam >1$, we shall show
		that the left-hand side of \eqref{eq:edge-average}
		is bounded from above by
		\[
		\ga \int_{\R^{2N}}Q_R(x,y)\,\d\om (x,y)
		+C\theta E(R)+C_\theta \Lam ^{-\frac{1}{4}}E(R),
		\]
	where  $C$ is independent of $\theta, \Lam ,R$, while
		$C_\theta$ may depend on $\theta$ but is independent
		of $ \Lam $ and $R$. Both constants may depend on
		$U,V$ and the constants in \eqref{eq:lift-system}.
		
		\textbf{Step 1.} Choosing directions close to the radial direction.

		Since Lemma \ref{lem:edge} gives an estimate along a fixed
		direction $\mathbf{e}$, while $Q_R$ in \eqref{eq:cutoff-pairs}
		is associated with the radial cut-off function $\eta_R$,
		we shall average the estimates over directions $\mathbf{e}$
		close to $x/|x|$.
		
		Choose a nonnegative function
		$\chi\in C_c^\infty((0,1))$ with $\chi\not\equiv0$
		and extend it by zero to $\R$. For any
		$\mathbf{e}_0\in\mathbb S^{N-1}$, set
		\[
		b_\theta=\frac{1}{|\mathbb S^{N-1}|}
		\int_{\mathbb S^{N-1}}
		\chi\Big(\frac{|\mathbf{e}-\mathbf{e}_0|^2}{\theta^2}\Big)\,\d S(\mathbf{e}).
		\]
		By rotational invariance, $b_\theta>0$ is independent
		of the choice of $\mathbf{e}_0$. For any $\mathbf{e}\in\mathbb S^{N-1}$,
		define
		\[
		\phi_{R,\theta,\mathbf{e}}(x)=
		\frac{W_R(x)}{b_\theta}
		\chi\Big(\frac{1}{\theta^2}\Big|\mathbf{e}-\frac{x}{|x|}\Big|^2\Big)
		\quad\text{for }x\neq0,
		\]
		and set $\phi_{R,\theta,\mathbf{e}}(0)=0$.
		Taking $\mathbf{e}_0=x/|x|$ for $x\neq0$ in the definition of
		$b_\theta$, and noting that $W_R(0)=0$, we obtain
		\be\label{eq:direction-average}
		\frac{1}{|\mathbb S^{N-1}|}\int_{\mathbb S^{N-1}}
		\phi_{R,\theta,\mathbf{e}}(x)\,\d S(\mathbf{e})=W_R(x),
		\quad x\in\R^N.
		\ee
		By the definition of $\phi_{R,\theta,\mathbf{e}}$, we have
		$|x|\in[R,2R]$ and $|\mathbf{e}-x/|x||\leq\theta$ whenever
		$\phi_{R,\theta,\mathbf{e}}(x)\neq0$. Rescaling $x$ by $R$, we obtain
		\be\label{eq:direction-derivatives}
		\|\nabla^j \phi_{R,\theta,\mathbf{e}}\|_{L^\infty(\R^N)}
		\leq C_\theta R^{-j},\quad \forall\,j=0,1,2,
		\ee
		where $C_\theta$ is independent of $R$ and $\mathbf{e}$.
		
		Fix $\mathbf{e}=(e_1,\ldots,e_N)\in\mathbb S^{N-1}$. Replacing $W_R$ by
		$\phi_{R,\theta,\mathbf{e}}$ on the left-hand side of
		\eqref{eq:edge-average} and interchanging $x$ and $y$
		in the second term, we obtain
		\be\label{eq:two-cutoffs}
			\iint_{\R^N\times\R^N}\int_0^{+\infty}
			e^{-\frac{\kap |x-y|^2}{2}}
			[\phi_{R,\theta,\mathbf{e}}(x)J_\kap (F_x,G_y)
			+\phi_{R,\theta,\mathbf{e}}(y)J_\kap (G_y,F_x)]
			\,\d\lam _L(\kap )\,\d x\,\d y.
		\ee
		Since $\phi_{R,\theta,\mathbf{e}}$ is supported in $\overline{B_{2R}}$, only
		pairs $(x,y)$ with $\min(|x|,|y|)\leq2R$ contribute to
		the above integral. By the definition of $\om $ and
		\eqref{eq:pair-balls}, we have
		\be\label{eq:pair-mass}
		\int_{\substack{(x,y)\in\R^{2N}\\
				\min(|x|,|y|)\leq2R}}\d\om (x,y)\leq CE(R).
		\ee
		Recall that the measures $\nu_q/d_q$ and $\nu_p/d_p$
		are considered only when $d_q>0$ and $d_p>0$, respectively.
		Combining \eqref{eq:pair-mass} with \eqref{eq:gamma-moments},
		we obtain
		\be\label{eq:pair-moments}
		\int_{\substack{(x,y)\in\R^{2N}\\\min(|x|,|y|)\leq2R}}
		\mathbb E_{\kap \mid x,y}^{L}[(\kap |x-y|^2)^b]
		\,\d\om (x,y)
		\leq CE(R),\quad b\in\Big\{0,\frac{1}{2},1,\frac{3}{2}\Big\}.
		\ee
		Note that all three measures assign zero mass to the
		diagonal $\{(x,y)\in\R^{2N}:x=y\}$.
		
		\textbf{Step 2.} Replacing the second cutoff.

		We split the integral with respect to $\kap $ at
		\[
		\kap _0=\frac{\sqrt{ \Lam }}{R^2},
		\quad\frac{\kap _0}{\ell}=\frac{1}{\kap _0R^2}= \Lam ^{-\frac{1}{2}}.
		\]
		First consider the case $\kap \in(0,\kap _0)$. Since
		$F(x,h)\leq e^{-\ell h}F(x,0)$, by
		\eqref{eq:height-derivative} and \eqref{eq:height-pair},
		we have
		\[
			J_\kap (F_x,G_y)
			\leq \kap  F(x,0)G(y,0)\int_0^{+\infty}e^{-\ell h}\,\d h
			= \frac{\kap }{\ell}F(x,0)G(y,0)
			\leq  \Lam ^{-\frac{1}{2}}F(x,0)G(y,0).
	\]
		The same estimate holds for $J_\kap (G_y,F_x)$. Noting that
		\[
		\int_0^{\kap _0}e^{-\frac{\kap |x-y|^2}{2}}\,\d\lam _L(\kap )
		\leq L(x-y),
		\]
		we deduce from \eqref{eq:direction-derivatives} and
		\eqref{eq:pair-mass} that the contribution to
		\eqref{eq:two-cutoffs} from $\kap \in(0,\kap _0)$ is bounded by
		$C_\theta \Lam ^{-1/2}E(R)$.
		
		For $\kap \geq \kap _0$, by the definition of $\kap _0$, we have
		\be\label{eq:gauss-distance}
		\frac{|x-y|}{R}
		=\frac{\sqrt{\kap |x-y|^2}}{\sqrt{\kap }R}
		\leq \Lam ^{-\frac{1}{4}}\sqrt{\kap |x-y|^2},
		\quad\frac{1}{\kap  R^2}\leq \Lam ^{-\frac{1}{2}}.
		\ee
		By \eqref{eq:direction-derivatives}, we have
		\[
		|\phi_{R,\theta,\mathbf{e}}(y)-\phi_{R,\theta,\mathbf{e}}(x)|
		\leq C_\theta\frac{|x-y|}{R}.
		\]
		Thus, for $\kap \geq \kap _0$, replacing $\phi_{R,\theta,\mathbf{e}}(y)$
		by $\phi_{R,\theta,\mathbf{e}}(x)$ in \eqref{eq:two-cutoffs}, we
		deduce from \eqref{eq:J-bound}, \eqref{eq:gauss-distance}
		and \eqref{eq:pair-moments} that the resulting error
		is bounded by
		\begin{align*}
			&\,C_\theta\int_{\substack{(x,y)\in\R^{2N}\\
					\min(|x|,|y|)\leq2R}}
			\mathbb E_{\kap \mid x,y}^{L}
			\Big[\mathbf{1}_{\{\kap \geq \kap _0\}}\frac{|x-y|}{R}\Big]
			\,\d\om (x,y)\\
			\leq&\,C_\theta \Lam ^{-\frac{1}{4}}
			\int_{\substack{(x,y)\in\R^{2N}\\
					\min(|x|,|y|)\leq2R}}
			\mathbb E_{\kap \mid x,y}^{L}[(\kap |x-y|^2)^{\frac{1}{2}}]
			\,\d\om (x,y)\\
			\leq&\,C_\theta \Lam ^{-\frac{1}{4}}E(R).
		\end{align*}
		Combining this estimate with the preceding estimate for
		$\kap \in(0,\kap _0)$, and recalling that $ \Lam >1$, we conclude
		that \eqref{eq:two-cutoffs} is bounded from above by
		\be\label{eq:same-cutoff}
		\iint_{\R^N\times\R^N}\int_{\kap _0}^{+\infty}
		e^{-\frac{\kap |x-y|^2}{2}}\phi_{R,\theta,\mathbf{e}}(x)
		[J_\kap (F_x,G_y)+J_\kap (G_y,F_x)]
		\,\d\lam _L(\kap )\,\d x\,\d y
		+C_\theta \Lam ^{-\frac{1}{4}}E(R).
		\ee
		
		\textbf{Step 3.} Averaging over directions. 

		In \eqref{eq:same-cutoff}, we use the orthogonal decomposition
		\[
		x=x'+s\mathbf{e},\quad y=y'+s'\mathbf{e},\quad
		(x',y')\in \mathbf{e}^\perp\times \mathbf{e}^\perp,\quad (s,s')\in\R^2.
		\]
		Since $|x-y|^2=|x'-y'|^2+(s-s')^2$, we have
		$\d x\,\d y=\d s\,\d s'\,\d x'\,\d y'$ and
		\[
		e^{-\frac{\kap |x-y|^2}{2}}
		=e^{-\frac{\kap |x'-y'|^2}{2}}e^{-\frac{\kap (s-s')^2}{2}}.
		\]
		For any fixed $x',y'\in \mathbf{e}^\perp$ and $\kap \geq \kap _0$,
		it follows from Lemma \ref{lem:exist-lift} that
		Lemma \ref{lem:edge} applies to the functions
		$F(x'+s\mathbf{e},h_1)$ and $G(y'+s'\mathbf{e},h_2)$.
		Taking $\phi(s)=\phi_{R,\theta,\mathbf{e}}(x'+s\mathbf{e})$ and noting that
		$s-s'=(x-y)\cdot \mathbf{e}$, we compute the derivatives of $\phi$
		appearing in \eqref{eq:edge}:
		\begin{align*}
			\phi'(s)=&\,\sum_{i=1}^N e_i(\pa _i \phi_{R,\theta,\mathbf{e}})(x)
			=\pa _{\mathbf{e}} \phi_{R,\theta,\mathbf{e}}(x),\\
			\phi''(s)=&\,\sum_{i=1}^N\sum_{j=1}^N
			e_i e_j(\pa _i\pa _j \phi_{R,\theta,\mathbf{e}})(x)
			=\pa _{\mathbf{e}}^2 \phi_{R,\theta,\mathbf{e}}(x).
		\end{align*}
		Multiplying \eqref{eq:edge} by $e^{-\kap |x'-y'|^2/2}$
		and integrating with respect to $x',y'$ and $\kap \geq \kap _0$,
		we return to the original coordinates $x,y$ and obtain
		the following upper bound for the integral in
		\eqref{eq:same-cutoff}:
		\begin{align*}
			&\,\int_{\R^{2N}}\mathbb E_{\kap \mid x,y}^{L}
			\Big[\mathbf{1}_{\{\kap \geq \kap _0\}}\kap ((x-y)\cdot \mathbf{e})^2
			\phi_{R,\theta,\mathbf{e}}(x)\Big]\,\d\om (x,y)\\
			&\,+2\int_{\R^{2N}}\mathbb E_{\kap \mid x,y}^{L}
			\Big[\mathbf{1}_{\{\kap \geq \kap _0\}}|(x-y)\cdot \mathbf{e}|
			|\pa _{\mathbf{e}} \phi_{R,\theta,\mathbf{e}}(x)|\Big]\,\d\om (x,y)\\
			&\,+\int_{\R^{2N}}\mathbb E_{\kap \mid x,y}^{L}
			\Big[\mathbf{1}_{\{\kap \geq \kap _0\}}\kap ^{-1}
			|\pa _{\mathbf{e}}^2 \phi_{R,\theta,\mathbf{e}}(x)|\Big]\,\d\om (x,y).
		\end{align*}
		By \eqref{eq:direction-derivatives} and
		\eqref{eq:gauss-distance}, for $\kap \geq \kap _0$, we have
		\begin{align*}
			|(x-y)\cdot \mathbf{e}|\,|\pa _{\mathbf{e}} \phi_{R,\theta,\mathbf{e}}(x)|
			\leq&\,C_\theta\frac{|x-y|}{R}
			\leq C_\theta \Lam ^{-\frac{1}{4}}(\kap |x-y|^2)^{\frac{1}{2}},\\
			\kap ^{-1}|\pa _{\mathbf{e}}^2\phi_{R,\theta,\mathbf{e}}(x)|
			\leq&\,\frac{C_\theta}{\kap  R^2}
			\leq C_\theta \Lam ^{-\frac{1}{2}}.
		\end{align*}
		Since both derivatives vanish for $|x|>2R$, applying
		\eqref{eq:pair-moments} with $b=1/2$ and $b=0$,
		respectively, we conclude that the sum of the two error
		terms is bounded by $C_\theta \Lam ^{-1/4}E(R)$,
		uniformly in $\mathbf{e}$.
		
		For $x\neq y$, set $\xi=(x-y)/|x-y|$. Recalling that
		$|\mathbf{e}-x/|x||\leq\theta$ on the support of $\phi_{R,\theta,\mathbf{e}}$,
		we have
		\begin{align*}
			\Big|(\xi\cdot \mathbf{e})^2-\Big(\xi\cdot\frac{x}{|x|}\Big)^2\Big|
			\leq&\,\Big|\xi\cdot\Big(\mathbf{e}-\frac{x}{|x|}\Big)\Big|
			\Big|\xi\cdot\Big(\mathbf{e}+\frac{x}{|x|}\Big)\Big|
			\leq 2\theta.
		\end{align*}
		Averaging over $\mathbf{e}\in\mathbb S^{N-1}$ and using
		\eqref{eq:direction-average}, we obtain
		\[
		\frac{1}{|\mathbb S^{N-1}|}\int_{\mathbb S^{N-1}}
		\phi_{R,\theta,\mathbf{e}}(x)(\xi\cdot \mathbf{e})^2\,\d S(\mathbf{e})
		\leq W_R(x)\Big(\xi\cdot\frac{x}{|x|}\Big)^2
		+2\theta W_R(x),\quad  \forall\, x\neq0.
		\]
		Note that the angular error now involves $W_R$ rather than
		$\phi_{R,\theta,\mathbf{e}}$. Thus, by \eqref{eq:pair-moments}, we have
\[
			2\theta\|W_R\|_{L^\infty(\R^N)}
			\int_{\substack{(x,y)\in\R^{2N}\\|x|\leq2R}}
			\mathbb E_{\kap \mid x,y}^{L}[\kap |x-y|^2]\,\d\om (x,y)\\
			\leq C\theta E(R),
	\]
		where $C$ is independent of $\theta$.
		Finally, averaging \eqref{eq:two-cutoffs} over
		$\mathbf{e}\in\mathbb S^{N-1}$ and using
		\eqref{eq:direction-average}, we prove the left-hand
		side of \eqref{eq:edge-average}.
		
		\textbf{Step 4.} Comparing with $Q_R(x,y)$. 

		It remains to estimate the radial term
		\be\label{eq:radial-term}
		\int_{\substack{(x,y)\in\R^{2N}\\|x|\in[R,2R]}}
		\mathbb E_{\kap \mid x,y}^{L}
		[\mathbf{1}_{\{\kap \geq \kap _0\}}\kap |x-y|^2]
		W_R(x)\Big(\frac{(x-y)\cdot x}{|x-y|\,|x|}\Big)^2
		\,\d\om (x,y).
		\ee
		To this end, we first show that for $|x|\in[R,2R]$
		and $x\neq y$,
		\be\label{eq:cutoff-taylor}
		\Big|W_R(x)\Big(\frac{(x-y)\cdot x}{|x-y|\,|x|}\Big)^2
		-Q_R(x,y)\Big|\leq C\frac{|x-y|}{R}.
		\ee
		
		Write $d=x-y=(d_1,\ldots,d_N)$. By the radial symmetry
		of $\eta_R$ and the definition of $W_R$, we have
		\[
		\nabla\eta_R(x)=-W_R(x)\frac{x}{|x|^2},\quad \forall\, x\neq0.
		\]
		 We first consider the case $|d|\in(0,R]$. Since
		$\|\nabla^2\eta_R\|_{L^\infty(\R^N)}\leq C/R^2$,
		Taylor's formula yields
		\begin{align*}
			\eta_R(x)-\eta_R(y)
			=&\,\sum_{i=1}^N d_i(\pa _i\eta_R)(x)
			-\sum_{i=1}^N\sum_{j=1}^N d_i d_j
			\int_0^1(1-t)(\pa _i\pa _j\eta_R)(x-td)\,\d t\\
			=&\,-W_R(x)\frac{x\cdot d}{|x|^2}
			+O\Big(\frac{|d|^2}{R^2}\Big).
		\end{align*}
		Substituting the above identity and
		$|x|^2-|y|^2=2x\cdot d-|d|^2$ into
		\eqref{eq:cutoff-pairs}, we obtain
		\begin{align*}
			Q_R(x,y)
			=&\,\Big(W_R(x)\frac{x\cdot d}{|x|^2}
			+O\Big(\frac{|d|^2}{R^2}\Big)\Big)
			\Big(\frac{x\cdot d}{|d|^2}-\frac{1}{2}\Big)\\
			=&\,W_R(x)\frac{(x\cdot d)^2}{|x|^2|d|^2}
			-W_R(x)\frac{x\cdot d}{2|x|^2}
			+O\Big(\frac{|d|^2}{R^2}
			\Big(\frac{|x|}{|d|}+1\Big)\Big).
		\end{align*}
		Since $|d|\in(0,R]$ and $|x|\in[R,2R]$, the last two terms are
		bounded in absolute value by $C|d|/R$. If $|d|>R$,
		then \eqref{eq:cutoff-taylor} follows from the uniform
		boundedness of $W_R$ and $Q_R$ and the fact that
		$|d|/R>1$. This proves \eqref{eq:cutoff-taylor}.
		
		For $\kap \geq \kap _0$, by \eqref{eq:gauss-distance}, we have
		\[
		\kap |x-y|^2\frac{|x-y|}{R}
		\leq \Lam ^{-\frac{1}{4}}(\kap |x-y|^2)^{\frac{3}{2}}.
		\]
		Applying \eqref{eq:pair-moments} with $b=3/2$, we see
		that the error arising from replacing the radial factor
		in \eqref{eq:radial-term} by $Q_R(x,y)$ is bounded by
		$C \Lam ^{-1/4}E(R)$. Since $Q_R\geq0$, we may extend
		the remaining integral to all $x,y\in\R^N$ and $\kap >0$.
		By \eqref{eq:gamma-moments} with $b=1$, we obtain
		\[
		\int_{\R^{2N}}\mathbb E_{\kap \mid x,y}^{L}[\kap |x-y|^2]
		Q_R(x,y)\,\d\om (x,y)
		=\ga \int_{\R^{2N}}Q_R(x,y)\,\d\om (x,y).
		\]
		
		Combining the estimates in Steps 2--4 and taking the
		largest constants over the rows of Table~\ref{tab:newton-hartree},
		we see that the total error is bounded by
		\[
		(C\theta+C_\theta \Lam ^{-\frac{1}{4}})E(R).
		\]
		We first choose $\theta$ sufficiently small such that
		$C\theta\leq\var /2$, and then choose $ \Lam $
		sufficiently large such that
		$C_\theta \Lam ^{-1/4}\leq\var /2$.
		Since both choices are independent of $R$, we obtain
		\eqref{eq:edge-average}.
	\end{proof}

	\subsection{Upper estimate for the boundary terms}

	Combining \eqref{eq:height-decay} and \eqref{eq:edge-average},
	we obtain an upper estimate for $\mathcal W_R-\mathcal P_R$. 

	\begin{lem}\label{lem:upper-estimate}
		Let $(u,v)$ be a nonzero nonnegative classical solution
		of \eqref{maineq}, and let $(U,V)$ be the bounded pair
		given by Proposition \ref{prop:lift-reduction}.
		Then, along the sequence of radii in Lemma \ref{lem:decay},
		we have
		\be\label{eq:closing}
		\limsup_{R\to+\infty}
		\frac{\mathcal W_R-\mathcal P_R}{E(R)}\leq0.
		\ee
	\end{lem}
	
	\begin{proof}
		We estimate the boundary terms in \eqref{eq:pressure-terms}
		by using the extended system constructed in
		Lemma \ref{lem:exist-lift}.
		
		\textbf{Step 1.} Splitting the boundary integral. 

		Fix $\var >0$ and choose $ \Lam $ as in
		Lemma \ref{lem:comparison}. Set $\ell= \Lam /R^2$.
		Multiplying \eqref{eq:row} and \eqref{eq:row2} by
		$W_R(x)/q$ and $W_R(x)/p$, respectively, and integrating
		the sum over $\R^N$, we deduce from
		\eqref{eq:pressure-terms} that
		\begin{align}
			\mathcal W_R
			=&\,\ell\int_{\R^N}W_R(x)\int_0^{+\infty}
			\Big(\frac{m_q(x,h)}{q}+\frac{m_p(x,h)}{p}\Big)
			\,\d h\,\d x\nonumber\\
			&\,+\int_{\R^N}W_R(x)\int_0^{+\infty}
			f(x,h)[-\pa _h U(x,h)]\,\d h\,\d x\nonumber\\
			&\,+\int_{\R^N}W_R(x)\int_0^{+\infty}
			g(x,h)[-\pa _h V(x,h)]\,\d h\,\d x\nonumber\\
			&\,+\frac{1}{q}\int_{\R^N}W_R(x)\int_0^{+\infty}
			\rho_q(x,h)[-\pa _h A(x,h)]\,\d h\,\d x\nonumber\\
			&\,+\frac{1}{p}\int_{\R^N}W_R(x)\int_0^{+\infty}
			\rho_p(x,h)[-\pa _h B(x,h)]\,\d h\,\d x.
			\label{eq:boundary-split}
		\end{align}
		Since $W_R(x)\in[0,C]$ and $W_R=0$ outside $B_{2R}$,
		it follows from \eqref{eq:height-decay} that the first
		term on the right-hand side of \eqref{eq:boundary-split}
		is $o(E(R))$ for the fixed $ \Lam $.
		
		\textbf{Step 2.} Estimating the four derivative terms. 

		By \eqref{eq:propagated} and \eqref{eq:height-J}, the sum
		of the two Newton terms in \eqref{eq:boundary-split}
		is exactly the left-hand side of \eqref{eq:edge-average}
		with $(L,F,G)=(\G,f,g)$. Applying
		Lemma \ref{lem:comparison}, we see that their sum
		is bounded by
		\[
		n\int_{\R^{2N}}Q_R(x,y)\,\d\Pi(x,y)+\var  E(R).
		\]
		
		Suppose that $d_q>0$. Applying Lemma \ref{lem:comparison}
		with $(L,F,G)=(\mathcal K,\rho_q,\rho_q)$, we see that
		the two terms on the left-hand side of
		\eqref{eq:edge-average} are equal.
		Since $\beta_q$ is constant, only the integral term in
		the equation for $A$ in \eqref{eq:propagated} contributes
		to $\pa _h A$. Hence, by \eqref{eq:height-J} and
		\eqref{eq:edge-average} with $\om =\nu_q/d_q$, we have
		\begin{align*}
			&\,\frac{1}{q}\int_{\R^N}W_R(x)\int_0^{+\infty}
			\rho_q(x,h)[-\pa _h A(x,h)]\,\d h\,\d x\\
			\leq&\,\frac{d_q}{2q}
			\Big(\frac{\mu}{d_q}\int_{\R^{2N}}Q_R(x,y)\,\d\nu_q(x,y)
			+\var  E(R)\Big)\\
			=&\,\frac{\mu}{2q}\int_{\R^{2N}}Q_R(x,y)\,\d\nu_q(x,y)
			+\frac{d_q}{2q}\var  E(R).
		\end{align*}
		If $d_q=0$, then $\pa _h A=0$ and $\nu_q=0$,
		so the above estimate also holds.
		Arguing similarly for the Hartree term involving $B$,
		we obtain
		\[
		\frac{1}{p}\int_{\R^N}W_R(x)\int_0^{+\infty}
		\rho_p(x,h)[-\pa _h B(x,h)]\,\d h\,\d x
		\leq\frac{\mu}{2p}\int_{\R^{2N}}Q_R(x,y)\,\d\nu_p(x,y)
		+\frac{d_p}{2p}\var  E(R).
		\]
		\textbf{Step 3.} Taking the limit. 

		Combining the estimates in Steps 1 and 2 and recalling
		the definition of $\mathcal P_R$ in \eqref{eq:pressure-terms},
		we deduce from \eqref{eq:boundary-split} that
		\[
		\frac{\mathcal W_R-\mathcal P_R}{E(R)}
		\leq\Big(1+\frac{d_q}{2q}+\frac{d_p}{2p}\Big)\var +o(1).
		\]
		For fixed $ \Lam $, letting $R\to+\infty$ yields
		\[
		\limsup_{R\to+\infty}
		\frac{\mathcal W_R-\mathcal P_R}{E(R)}
		\leq\Big(1+\frac{d_q}{2q}+\frac{d_p}{2p}\Big)\var .
		\]
		Since the sequence of radii and the quotient on the
		left-hand side are independent of $\var $, letting
		$\var \downarrow0$, we obtain \eqref{eq:closing}.
	\end{proof}
	
	\subsection{Completion of the proof}

	We now ready to complete the proof of Theorem \ref{thm:main}.

	\begin{proof}[Proof of Theorem \ref{thm:main}]
		Suppose, by contradiction, that \eqref{maineq} admits
		a nonzero nonnegative classical solution.
		By Proposition \ref{prop:lower}, there exists $c>0$
		such that
		\[
		\mathcal W_R-\mathcal P_R\geq cE(R)
		\]
		for all sufficiently large $R$ in the subsequence of Lemma \ref{lem:decay}.
		On the other hand, Lemma \ref{lem:upper-estimate} yields
		\[
		\limsup_{R\to+\infty}
		\frac{\mathcal W_R-\mathcal P_R}{E(R)}\leq0.
		\]
		Since $c>0$ and $E(R)>0$, the above two estimates
		contradict each other. Hence \eqref{maineq} admits
		no nonzero nonnegative classical solution.
	\end{proof}

\medskip

		\noindent\textbf{Acknowledgments.}
	 Y. Guo is partially supported by the National Natural Science Foundation of China (No. 12271283) and National Key
R \& D Program (2023YFA1010002).	Z. Tang is partially supported by the National Natural Science Foundation
		of China (Grant Nos.~12471099 and 12271223).
		H. Wang is partially supported by the China Postdoctoral Science Foundation
		(Grant No. 2026M793418).

\medskip

	\noindent\textbf{Data availability.} No datasets were generated or analysed in this study.
	
	\medskip
	\noindent\textbf{Conflict of interest.} The corresponding author declares no conflict of interest on behalf of all authors.
	
	\medskip
	\noindent\textbf{AI declaration.} The authors used OpenAI models to explore proof strategies,
	check calculations, and revise the exposition. The authors take responsibility for the final manuscript.

\end{document}